\documentclass[reqno]{amsart}
\usepackage{hyperref}
\usepackage{amsmath}
\usepackage{amsfonts}
\usepackage{comment}
\usepackage[normalem]{ulem}
\usepackage{amssymb}
\usepackage{mathrsfs}
\usepackage{graphicx}
\usepackage{bm}
\usepackage{tikz}
\usetikzlibrary{calc}
\usepackage{xcolor}
\usepackage{a4wide}

\usetikzlibrary{arrows.meta}
\usepackage{amsthm}

\usepackage{float}
\usepackage{enumitem}
\usepackage[english]{babel}
\usepackage[font=footnotesize, labelfont=bf]{ caption}
\usepackage{ esint }

\newcommand{\eps}{\varepsilon}
\newcommand{\e}{\varepsilon}

\newcommand{\ie}{;{ \it i.e.}, }

\theoremstyle{plain}
\begingroup
\newtheorem{theorem}{Theorem}[section]
\newtheorem{lemma}[theorem]{Lemma}

\newtheorem{remark}[theorem]{Remark}
\newtheorem{proposition}[theorem]{Proposition}
\newtheorem{corollary}[theorem]{Corollary}

\endgroup

\newenvironment{step}[1]{\underline{Step #1}.}{}

\theoremstyle{definition}
\begingroup
\newtheorem{definition}[theorem]{Definition}
\endgroup

\renewcommand{\tilde}{\widetilde}

\DeclareMathOperator{\dist}{dist}

\numberwithin{equation}{section}
\newcommand{\N}{\mathbb{N}}
\newcommand{\Z}{\mathbb{Z}}
\newcommand{\F}{\mathcal{F}}

\newcommand{\R}{\mathbb{R}}

\newcommand{\I}{\mathcal{I}}
\renewcommand{\S}{\mathbb{S}}
\renewcommand{\L}{\mathcal{L}}
\let\dblacuteaccent\H 
\renewcommand{\H}{\mathcal{H}}
\newcommand{\K}{\mathcal{K}}

\newcommand{\ds}{\displaystyle}

\let\o=\omega

\begin{document}

\title[Homogenisation of droplets in liquid-liquid phase transitions]{Homogenisation of droplets in liquid-liquid \\
phase transitions}

\author[A. Garroni]{Adriana Garroni}
\address[Adriana Garroni]{Department of Mathematics ``G. Castelnuovo'', Sapienza University of Rome, Piazzale A. Moro 2, Roma 00185, Italy}
\email{garroni@mat.uniroma1.it
}

\author[K. Zemas]{Konstantinos Zemas}
\address[Konstantinos Zemas]{Institute for Applied Mathematics, University of Bonn, Endenicher Allee 60, Bonn 53115, Germany}
\email{zemas@iam.uni-bonn.de}

\author[C. I. Zeppieri]{Caterina Ida Zeppieri}
\address[Caterina Ida Zeppieri]{Applied Mathematics M\"unster, University of M\"unster\\
	Einsteinstrasse 62, 48149 M\"unster, Germany}
\email{caterina.zeppieri@uni-muenster.de}

\begin{abstract}
We rigorously derive, by means of $\Gamma$-convergence, a sharp-interface model for the coexistence of several liquid phases in a container with randomly distributed droplets in which one of the phases is prescribed. Starting from a diffuse-interface model of Modica--Mortola type, we show that, at a critical scaling and under very broad assumptions on the droplet configuration, which is modelled by a stationary marked point process, a random {bulk term} of capacitary type appears in the limit for each of the other phases.
\end{abstract}

\subjclass[2020]{49J45, 49J55, 60G55, 74Q05, 76T99}
\keywords{Phase transitions, Modica--Mortola functional, $\Gamma$-convergence, stochastic homogenisation, marked point processes, capacity, perforated domains}

\maketitle

\section{Introduction}\label{sec:introduction}

In most physical situations, phase separation in fluids does not take place in a perfectly homogeneous environment. Binary mixtures, for instance, often contain small solid impurities that preferentially attract one of the two components (\textit{selective wetting}). Similarly, in heterogeneous nucleation the new phase typically forms at defects or seeds rather than uniformly in the bulk, and in porous or disordered media one of the phases may remain trapped in pores and cavities. We refer to \cite{Berthier-Brakke, Loth} for the physical background and for applications ranging from chemical engineering and microfluidics to industrial and medical processes. What these situations have in common is the presence of many small, fixed heterogeneities that pin one of the phases, thus producing small pinned droplets. In this paper we study, within the gradient theory of liquid-liquid phase transitions, the macroscopic effect of a large number of small droplets of a prescribed phase that are randomly distributed in a container and may form clusters.

\begin{figure}[ht]
\begin{center}
\includegraphics[width=\textwidth]{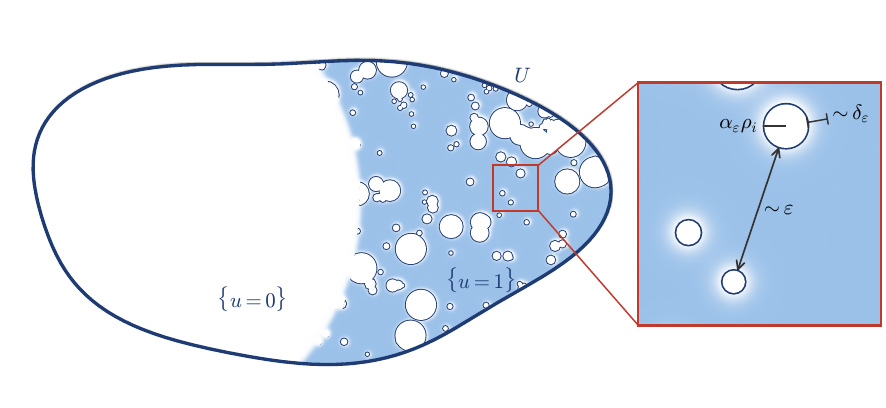}
\end{center}
\caption{A container $U$ with two phases separated by a diffuse interface, and randomly distributed droplets in which the phase $u=0$ is prescribed. The centres of the droplets are the points of a homogeneous Poisson point process. The radii are i.i.d.\ random variables with a (truncated) Pareto distribution, independent of the centres.}
\label{fig:domain}
\end{figure}

To describe our model, let $U\subset\R^n$, $n\geq2$, be a bounded open set (the container), and let $W\colon\R\to[0,+\infty)$ be a continuous double-well potential with $\{W=0\}=\{0,1\}$ and linear growth at infinity. In the van der Waals--Cahn--Hilliard theory \cite{Gurtin-Matano, Modica}, the equilibrium configurations of the fluid are described by an order parameter $u\colon U\to\R$ minimising the Modica--Mortola energy
\begin{equation*}
E_\delta(u)=\int_U\Big(\frac{W(u)}{\delta}+\delta|\nabla u|^2\Big)\,\mathrm dx\,,\qquad u\in H^1(U)\,,
\end{equation*}
where $\delta>0$ is proportional to the thickness of the diffuse interfaces. By the classical result of Modica and Mortola \cite{Modica-Mortola, Modica}, as $\delta\to0$ the functionals $E_\delta$ $\Gamma$-converge in $L^1(U)$ to the sharp-interface energy
\begin{equation*}
E(u)=\sigma_W\,\mathcal H^{n-1}(\partial^*\{u=1\}\cap U)\,,\quad u\in BV(U;\{0,1\})\,,\qquad \sigma_W:=2\int_0^1\sqrt{W(s)}\,\mathrm ds\,.
\end{equation*}
We now want to inject microscopic droplets of the phase $\{u=0\}$ into the container (see Figure \ref{fig:domain}); to this end we introduce two further scales: $\eps$, which measures the average distance between two droplets, and $\alpha_\eps \ll \eps$, which is the typical scale of the droplet radii. Then, we model each droplet as an open random ball $B_{\alpha_\eps\rho_i}(\eps x_i)$, where
$(x_i)_{i\in\N} \subset \R^n$ are generated by a homogeneous Poisson point process of intensity $\lambda>0$ and $(\rho_i)_{i\in\N}\subset(0,+\infty)$ are i.i.d.\ random variables, independent of the centres. The random droplet set is then defined as
\begin{equation}\label{intro:droplet_set}
D_\eps=\bigcup_{\eps x_i\in U} B_{\alpha_\eps\rho_i}(\eps x_i)\,;
\end{equation}
with this choice $\lambda^{-1/n}\eps$ is the typical distance between neighbouring droplets and $\alpha_\eps\mathbb E[\rho_i]$ is their average radius. We stress, however, that the radii may be \emph{unbounded} random variables and that \emph{no minimal distance} between the droplets is imposed. Thus, as $\eps\to0$, there are almost surely clusters of droplets, containing any prescribed number of them, whose mutual distances are much smaller than $\eps$ (cf.\ \cite{Giunti-Hofer-Velasquez, Sca_Zem_Zep,Fra_Mat_Cat} and, for the underlying percolation phenomena, \cite{Grimmett, Meester-Roy}). 

Pinning the phase $\{u=0\}$ in the droplets leads to the random functionals defined as
\begin{equation*}
\mathcal F_\eps(u)=\int_U\Big(\frac{W(u)}{\delta_\eps}+\delta_\eps|\nabla u|^2\Big)\,\mathrm dx\,,\quad u\in H^1(U)\,,\ u=0\ \text{a.e.\ in }U\cap D_\eps
\end{equation*}
(and $\mathcal F_\eps(u)=+\infty$ otherwise in $L^1(U)$). Our model thus involves three intertwined length scales: the distance $\eps$ between the droplets, their size $\alpha_\eps\ll\eps$, and the interface thickness $\delta_\eps$. We are interested in the sharp-interface limit of $\mathcal F_\eps$ in the regime in which the droplets, although of vanishing total volume, have a macroscopic energetic effect.

The following simple scaling argument can be used to identify such a regime. Consider a single droplet $B_{\alpha_\eps\rho}$, centred at the origin, surrounded by a region of size $\eps$ in which $u$ passes from $0$ to (approximately) $1$, and set $v(y):=u(\alpha_\eps y)$. Then,
\begin{equation}\label{eq:scaling_argument}
\int_{B_\eps\setminus B_{\alpha_\eps\rho}}\Big(\frac{W(u)}{\delta_\eps}+\delta_\eps|\nabla u|^2\Big)\,\mathrm dx
=\frac{\alpha_\eps^n}{\delta_\eps}\int_{B_{R_\eps}\setminus B_\rho}W(v)\,\mathrm dy+\alpha_\eps^{n-2}\delta_\eps\int_{B_{R_\eps}\setminus B_\rho}|\nabla v|^2\,\mathrm dy\,,
\end{equation}
where $R_\eps:=\eps/\alpha_\eps\to+\infty$.
Since the number of droplets in $U$ is approximately  $\lambda\eps^{-n}\mathcal L^n(U)$, an order-one total contribution requires both coefficients in \eqref{eq:scaling_argument} to be of order $\eps^n$, which yields the \emph{critical scaling}
\begin{equation}\label{eq:intro_critical_scaling}
\alpha_\eps=\delta_\eps=\eps^{\frac{n}{n-1}}\,,
\end{equation}
cf.\ Remark \ref{rem:choice_of_scal}. In this regime, both the potential and the Dirichlet terms contribute, and the energy of a single isolated droplet is asymptotically bounded from below by $\eps^n\,\mathrm{Cap}_W(B_\rho)$, where
\begin{equation}\label{def:capacity_intro}
\begin{split}
\mathrm{Cap}_W(B_\rho)=\inf\bigg\{\int_{\R^n}\big(W(v)+|\nabla v|^2\big)\,\mathrm dx\colon\ v\in \dot H^1(\R^n),\ v=0\text{ in }B_\rho,\ d_W\circ v\in L^{\frac n{n-1}}(\R^n)\bigg\}
\end{split}
\end{equation}
is what we call the \emph{Modica--Mortola capacity} (or $W$-capacity) of $B_\rho$. In \eqref{def:capacity_intro} the condition at infinity is prescribed in terms of the geodesic distance from the well $1$ induced by $W$, namely
\begin{equation*}
d_W(z)=2\left|\int_z^1\sqrt{W(s)}\,\mathrm ds\right|\,.
\end{equation*}
This is dictated by the so-called \emph{Modica--Mortola trick} (cf.\ Proposition \ref{prop:standard_MM_trick}) and by the scale invariance of the Sobolev inequality in $W^{1,1}$, and it allows us to treat every dimension $n\geq2$ (see Remark \ref{rem:boundary_conditions}). We show that the infimum in \eqref{def:capacity_intro} is attained (Proposition \ref{rem:cap_pot}), by a radial profile (Lemma \ref{lem:functional_under_trunc} and Remark \ref{rem:existence_radial_profile}), that $\rho\mapsto\mathrm{Cap}_W(B_\rho)$ is continuous (Proposition \ref{prop:cont_cap}), and that it behaves like $\rho^{n-1}$, since
\begin{equation}\label{intro:cap-scaling}
\mathrm{Cap}_W(B_\rho)\geq c_0\rho^{n-1}\quad\text{for every }\rho>0\,,\qquad \mathrm{Cap}_W(B_\rho)\leq c_1\rho^{n-1}\quad\text{for every }\rho\geq1\,;
\end{equation}
see Proposition \ref{cap_scaling}.

The growth of order $\rho^{n-1}$ of $\mathrm{Cap}_W(B_\rho)$, which is also responsible for the critical exponent $\frac{n}{n-1}$ in \eqref{eq:intro_critical_scaling}, is the same as that of the $1$-capacity of the ball, $\mathrm {Cap}_1(B_\rho)=\mathcal H^{n-1}(\partial B_\rho)$. This is due to the fact that the Modica--Mortola energy provides a diffuse approximation of the perimeter, so that the cost of passing from the phase prescribed in a droplet to the other phase is governed by the area of a transition layer enclosing the droplet. More precisely, it can be seen that
\begin{equation*}
\mathrm{Cap}_W(B_\rho)\geq\sigma_W\,\mathrm {Cap}_1(B_\rho) \ \text{ for every } \rho>0\,,
\end{equation*}
with asymptotic equality as $\rho\to+\infty$ (see Remark \ref{rem:sharp_capacity_asymptotics}). The $1$-capacity appears for the same reason in the work of Focardi and Gelli \cite{Focardi-Gelli} on obstacle problems for Mumford--Shah type functionals in periodically perforated domains. There, optimal configurations near the perforations are fully fractured, so that the energy reduces to the perimeter of the level sets of $u$; as a consequence, a capacitary term proportional to the $1$-capacity of the reference hole appears in the limit if and only if the radius of the perforations is of order $\eps^{\frac{n}{n-1}}$, independently of the growth exponent of the bulk energy. In our setting, however, the droplets and the diffuse interfaces live on the same scale, $\alpha_\eps=\delta_\eps$, so that the transition around a droplet is not sharp at the scale of the droplet itself. This is why the relevant notion is the $W$-capacity, which, unlike the $1$-capacity, is not positively homogeneous in $\rho$ and depends on the form of $W$, rather than on $\sigma_W$ alone.

Summing the single-droplet contributions and using Wald's formula suggests that the droplets produce, almost surely, the bulk energy
\begin{equation*}
\lambda\,\mathbb E[\mathrm{Cap}_W(B_{\rho_i})]\,\mathcal L^n(\{u=1\})\,,
\end{equation*}
which,  in view of \eqref{intro:cap-scaling}, is finite if and only if
\begin{equation}\label{intro:moment}
\mathbb E[\rho_i^{n-1}]<+\infty\,.
\end{equation}
Then, one of the difficulties of the analysis is to show that \eqref{intro:moment} suffices to ensure that the clusters, although present, involve an asymptotically negligible fraction of the droplets and carry a negligible part of their total volume and capacity, so that homogenisation still takes place.

In our main result, Theorem \ref{main_thm}, we prove that for a droplet set as in \eqref{intro:droplet_set} under the moment condition \eqref{intro:moment}, almost surely, the functionals $\mathcal F_\eps$ $\Gamma$-converge in $L^1(U)$ to the deterministic functional
\begin{equation}\label{eq:example_deterministic}
\mathcal F_0(u)=\sigma_W\,\mathcal H^{n-1}(\partial^*\{u=1\}\cap U)+C_W\,\mathcal L^n(\{u=1\})\,,\quad u\in BV(U;\{0,1\})\,,
\end{equation}
with $C_W=\lambda\,\mathbb E[\mathrm{Cap}_W(B_{\rho_i})]$.
Hence, the pinned droplets do not change the surface tension, but create an effective bulk term penalising the phase which is not prescribed in the droplets.
The bulk term in \eqref{eq:example_deterministic} has a simple geometric interpretation. From the point of view of the interfaces, it plays the role of a volume constraint: it can be read as a Lagrange multiplier term $C_W\,\mathcal L^n(\{u=1\})$, with a multiplier that is not determined by a prescribed volume but is fixed by the droplets through the capacity. As in the case of volume-constrained problems, its effect is a change in the curvature of the interfaces. If, for instance, the trace of $u$ is prescribed on $\partial U$, then, at least formally, the interfaces of critical points change from minimal surfaces, thus solving $H=0$, to surfaces of constant mean curvature $H=-C_W/\sigma_W$, where $H$ is computed with respect to the unit normal pointing out of $\{u=1\}$. In other words, the interfaces bend so as to reduce the volume of the phase which is not prescribed in the droplets.

Theorem \ref{main_thm} is in fact more general than outlined above. Namely, in this paper we consider multi-well potentials $W$ with wells $0=:a_0<a_1<\dots<a_k$, as in Baldo \cite{Baldo} (see \ref{W1}--\ref{W2}), and droplets of the phase $a_0=0$ whose centres and radii are generated by a \emph{stationary} marked point process, satisfying the conditional moment condition
\begin{equation*}
\mathbb E\Big[\sum_{x_i\in Q}\rho_i^{n-1}\,\Big|\,\mathscr T\Big]<+\infty\quad\text{a.s.,}
\end{equation*}
where $Q$ is a unit cube and $\mathscr T$ is the $\sigma$-algebra of shift-invariant events (see \ref{H1}--\ref{H4}).  Then, in this more general setting the limit energy is given by
\begin{equation*}
\mathcal F_0(u)=\sum_{0\leq\ell<m\leq k}\sigma_{\ell m}\,\mathcal H^{n-1}\big(\partial^*\{u=a_\ell\}\cap\partial^*\{u=a_m\}\cap U\big)+\sum_{\ell=1}^kc_\ell\,\mathcal L^n(\{u=a_\ell\})
\end{equation*}
for $u\in BV(U;\{a_0,\dots,a_k\})$,
where $\sigma_{\ell m}$ are the surface tensions of \cite{Baldo} (cf.\ \eqref{eq:min_ij_cost}), and the coefficients $c_\ell$ are given by
\begin{equation}\label{intro:c_ell}
c_\ell=\mathbb E\Big[\sum_{x_i\in Q}\mathrm{Cap}_W(B_{\rho_i},\R^n;a_\ell)\,\Big|\,\mathscr T\Big]\,,\qquad \ell=1,\dots,k\,.
\end{equation}
Here $\mathrm{Cap}_W(B_\rho,\R^n;a_\ell)$ is the $W$-capacity of $B_\rho$ relative to the well $a_\ell$, which is defined as in \eqref{def:capacity_intro}, with the well $1$ replaced by $a_\ell$ (see Definition \ref{def:W-capacity}). In general, the coefficients $c_\ell$ are random variables; if the marked point process is ergodic, they are deterministic and the conditional expectation in \eqref{intro:c_ell} reduces to an expectation.

The proof of Theorem \ref{main_thm} combines three main building blocks. The first one concerns the asymptotic geometry of the droplet set. Given $L\in\N$, we select the \emph{good} droplets $B_{\alpha_\eps\rho_i}(\eps x_i)$, \textit{i.e.}, those whose centres are at mutual distance at least $2\eps/L$, with $\rho_i$ bounded by $L$, and which are not too close to $\partial U$; the corresponding balls $B_{\eps/L}(\eps x_i)$ are pairwise disjoint and contain the droplets (see Section \ref{subsec:indices}). Following the simplified approach of \cite[Section 4.1]{Fra_Mat_Cat}, which avoids the covering argument of \cite[Lemma 4.2]{Giunti-Hofer-Velasquez} (see also \cite[Lemma 5.1]{Sca_Zem_Zep}), the selection depends only on the deterministic truncation parameter $L$, and separated centres are extracted through a deterministic thinning of the marked point process, which preserves stationarity (see Section \ref{sec:thinning}). The Ergodic Theorem for marked point processes (Theorem \ref{thm:ergodic_thm}) can then be applied directly to the thinned processes (Corollary \ref{thm:thinned_ergodic_thm}). In contrast to \cite{Fra_Mat_Cat}, where the intensity of the thinned process is computed by means of Palm distributions in the ergodic case, here we only assume stationarity, and we show that the conditional intensities of the thinned processes converge to that of the original process as $L\to\infty$ (Lemma \ref{lem:thinned_conditional_intensities}). We then show that the moment condition implies that the remaining droplets, including all clusters, have asymptotically negligible cardinality, volume, and capacity as $\eps\to0$ and $L\to\infty$ (Lemma \ref{lem_recovering_capacity} and Remark \ref{rem:limit_theorems_for_subsets}). The second building block is an ergodic theorem for marked point processes, which yields the convergence of the stochastic Riemann sums \begin{equation*}
\eps^n\sum_{i}\mathrm{Cap}_W(B_{\rho_i},\R^n;a_\ell)\,,
\end{equation*}
(Theorem \ref{thm:ergodic_thm} and Remark \ref{rem:ergodic for domains}), also when restricted to the good droplets (Remark \ref{rem:limit_theorems_for_subsets}). The third building block is a capacitary lower bound (Lemma \ref{lem:capacitary lower bound}): the Modica--Mortola energy in a large ball invading $\R^n$ of a function which vanishes in $B_\rho$ and is close to $a_\ell$ on average is asymptotically larger than $\mathrm{Cap}_W(B_\rho,\R^n;a_\ell)$. This lemma is the analogue in our setting of \cite[Lemma 14]{Gar_Mue_05} and \cite[Lemma 22]{Gar_Mue_06}.

With these ingredients at hand, the $\Gamma$-liminf inequality (Proposition \ref{prop:Gamma_liminf}) is proven by a blow-up argument in which the surface and the bulk parts of the limit energy are recovered separately. For the $\Gamma$-limsup inequality (Proposition \ref{prop:Gamma_limsup}) we start from the recovery sequences of \cite{Baldo} for polyhedral partitions. We modify the latter by inserting rescaled capacitary profiles in the balls around the good droplets far from the interfaces, whose energy is controlled by Lemma \ref{eq:auxiliary_reconstruction_of_capacity}, and use a cut-off of width $\alpha_\eps$ around the remaining droplets (Lemma \ref{lem:mildly_good_no_capacity_contribution}), whose energetic cost vanishes by the estimates of Section \ref{sec: probabilistic_building_blocks}.

Our problem is closely related to the homogenisation of Dirichlet problems in perforated domains, which has a long history starting from the seminal works of Marchenko and Khruslov \cite{Marchenko_Khruslov, Marchenko_Khruslov2}, Cioranescu and Murat \cite{Cionarescu_strange}, and Papanicolaou and Varadhan \cite{Papa}; see also \cite{Casado-Diaz-Garroni-2, DalMaso-Defranceschi, DalMaso-Garroni, Ansini-Braides} and, for obstacle problems for free-discontinuity energies in periodically perforated domains, \cite{Focardi-Gelli}. In the random setting, analogous results were first obtained under the assumption of a minimal separation between the perforations \cite{Caffarelli_Mellet, Casado-Diaz, Casado-Diaz2, Focardi}, which rules out clusters. This limitation was removed by Giunti, H\"ofer and Vel\'azquez \cite{Giunti-Hofer-Velasquez}, who obtained a stochastic counterpart of \cite{Cionarescu_strange} for the Poisson equation in dimension $n\geq3$. In \cite{Giunti-Hofer-Velasquez} the set of holes is modelled by balls whose centres and radii are generated by a stationary and ergodic marked point process with short-range correlations (formulated as a quantitative strong mixing condition), under the moment condition on the radii dictated by the scaling of the harmonic capacity. In this setting, clusters of holes occur with probability one, and the key point is to show that they carry an asymptotically negligible capacity. Afterwards, the Giunti, H\"ofer, and Vel\'azquez framework has been used for quantitative estimates \cite{Giunti} and for the Stokes equations \cite{Giunti-Hofer-1, Giunti-Hofer-2}, and a nonlinear counterpart of \cite{Giunti-Hofer-Velasquez} was obtained through a purely variational approach by Scardia, Zemas, and Zeppieri in \cite{Sca_Zem_Zep}. The short-range correlation assumption was then removed for the Neumann sieve problem \cite{Mert} and for nonlocal, nonlinear obstacle problems \cite{Fra_Mat_Cat}, where only stationarity and ergodicity of the marked point process are required. As in \cite{Fra_Mat_Cat}, we impose no correlation assumption; moreover, we do not assume ergodicity, so that the capacitary coefficients of the limit energy are random variables.

The interaction between a singularly perturbed multi-well energy and a pinning condition was first studied by Garroni and M\"uller \cite{Gar_Mue_05, Gar_Mue_06} for the phase-field model of dislocations of Koslowski, Cuiti\~no and Ortiz \cite{Cuitino-Koslowski-Ortiz}. There, the slip $u$ on a slip plane minimises a periodic Peierls potential $\eps^{-1}\int\mathrm{dist}^2(u,\Z)$ plus a nonlocal $H^{1/2}$-type elastic energy, subject to $u=0$ on $N_\eps$ small disks modelling obstacles. In the dilute regime the limit is purely capacitary \cite{Gar_Mue_05}, while in the critical regime $N_\eps\approx|\log\eps|/\eps$ a line-tension energy on the jump set and a bulk dislocation-capacity term appear simultaneously \cite{Gar_Mue_06}, which is the analogue of the structure of our limit energy. In \cite{Gar_Mue_05, Gar_Mue_06} the obstacles are assumed to be well separated and uniformly distributed; our analysis shows how such assumptions can be replaced by a stochastic framework allowing for clusters. The extension of our methods to the dislocation models will be the subject of future work.

The paper is organised as follows: in Section \ref{sec:preliminaries} we fix the notation and recall the background on marked point processes. In Section \ref{sec:model_result} we introduce the model and state the main result, Theorem \ref{main_thm}. Section \ref{sec: analytic_building_blocks} is devoted to the properties of the $W$-capacity of balls, and Section \ref{sec: probabilistic_building_blocks} to the asymptotic random geometry of the droplet set. The $\Gamma$-liminf and $\Gamma$-limsup inequalities are proven in Sections \ref{sec:Gamma_liminf} and \ref{sec:Gamma_limsup}, respectively. Finally, in Appendix \ref{app:general_W_capacity} we define the $W$-capacity of general sets and show that it is a Choquet capacity (Proposition \ref{prop:W_capacity_Choq}).

\section{Notation and preliminaries}\label{sec:preliminaries}
In this section we fix the notation used throughout the paper and recall the material on marked point processes on which our probabilistic setting is based.

\subsection{Notation}\label{subsec:notation}
Throughout the paper $n\geq 2$ denotes the space dimension. We set $\N:=\{1,2,\ldots\}$, $\N_0:=\N\cup\{0\}$, and $\R^+:=(0,+\infty)$. The scalar product of $a,b\in\R^n$ is denoted by $a\cdot b$.

\smallskip
\noindent\emph{Sets and measures.} For $A\subset\R^n$ we denote by $\chi_A$ its characteristic function, by $\#A$ its cardinality, and for $s>0$ by
\begin{equation*}
(A)_s:=\{x\in\R^n\colon \dist(x,A)<s\}
\end{equation*}
its open $s$-neighbourhood. For $x\in\R^n$ and $\rho>0$, $B_\rho(x)$ is the open ball of radius $\rho$ centred at $x$, and $B_\rho:=B_\rho(0)$. Moreover,
\begin{equation*}
Q_\rho(x):=x+\rho\,\big(-\tfrac12,\tfrac12\big)^n\,,\qquad Q:=Q_1(0)\,,
\end{equation*}
and, given $\nu\in\S^{n-1}$, $Q^\nu_\rho(x)$ denotes the open cube centred at $x$, with side length $\rho$ and one face orthogonal to $\nu$. We denote by $\mathcal L^n$ the Lebesgue measure, by $\mathcal H^{n-1}$ the $(n-1)$-dimensional Hausdorff measure, and set $\beta_n:=\mathcal L^n(B_1)$. If $A$ is a Borel set with $0<\mathcal L^n(A)<+\infty$, we write $\fint_A f\,\mathrm dx:=\mathcal L^n(A)^{-1}\int_Af\,\mathrm dx$. For an open set $V\subset\R^n$ (or $V=\R^n\times\R^+$), $\mathscr B(V)$ is the Borel $\sigma$-algebra of $V$.

\smallskip
\noindent\emph{Function spaces.} $C^0_c(\R^n)$ is the space of continuous functions with compact support in $\R^n$. For $U\subset\R^n$ open we use the standard Sobolev spaces $H^1(U)$, $H^1_{\mathrm{loc}}(U)$ and $W^{1,1}(U)$, and we set $1^*:=\frac{n}{n-1}$. For the space $BV$ of functions of bounded variation and for sets of finite perimeter we follow \cite{Ambrosio-Fusco-Pallara:2000}. In particular, for $u\in BV(U)$ we denote by $Du$ its distributional gradient, by $J_u$ its jump set, by $\nu_u$ the measure-theoretic normal to $J_u$, and by $u^\pm$ the one-sided traces of $u$ on $J_u$; for a set $E$ of finite perimeter in $U$, $\partial^*E$ is its reduced boundary. Given a finite set $\mathcal K\subset\R$, $BV(U;\mathcal K)$ is the set of $u\in BV(U)$ with $u(x)\in\mathcal K$ for $\mathcal L^n$-a.e.\ $x\in U$.

\smallskip
\noindent\emph{Limits and constants.} Limits with respect to the parameter $\eps>0$ are always understood along an arbitrary sequence $(\eps_j)$ of real positive numbers strictly decreasing to zero; in particular, $\Gamma$-convergence of a family $(\mathcal F_\eps)_{\eps>0}$ means $\Gamma$-convergence of $(\mathcal F_{\eps_j})$ for every such sequence.  We write $A\lesssim B$ if $A\leq c\,B$ for a constant $c>0$ depending only on $n$ and $W$ (or on the quantities indicated as subscripts); the value of such constants may change from line to line.

\smallskip
\noindent\emph{Probability.} $(\Omega,\mathscr F,\mathbb P)$ denotes a probability space and $\mathbb E[X]$ the expectation of a random variable $X$. Given a sub-$\sigma$-algebra $\mathscr H\subset\mathscr F$ and a random variable $X$ which is either nonnegative or integrable, $\mathbb E[X|\mathscr H]$ is its conditional expectation, \textit{i.e.}, the ($\mathbb P$-a.s.\ unique) $\mathscr H$-measurable random variable such that
\begin{equation*}
\int_{H}\mathbb{E}[X|\mathscr{H}]\,\mathrm{d}\mathbb{P}=\int_{H}X\,\mathrm{d}\mathbb{P}\qquad \text{for every } H\in \mathscr{H}\,;
\end{equation*}
for nonnegative $X$ the conditional expectation may take the value $+\infty$. Random objects are usually evaluated at a fixed realisation $\omega\in\Omega$; when no ambiguity arises we omit the dependence on $\omega$ of the points, of the marks, and of the (random) index sets, which are always denoted by calligraphic letters. All almost sure statements in this paper involve only countably many events of full probability, typically indexed by natural or rational parameters; the corresponding countable intersections, which still have full probability, will be taken without further notice.

\subsection{Marked point processes}\label{sec:mpp}
In this subsection we collect the main definitions and properties concerning \textit{marked point processes} (in short \textit{m.p.p.}). For a comprehensive treatment we refer the reader to the monographs \cite{Daley-Vere-JonesI, Daley-Vere-JonesII}.

\subsubsection{Basic definitions}\label{subsec:def_mpp}
Intuitively a m.p.p. on $\R^n$ with marks in $\R^+$ is a random collection of points in $\R^n$, each endowed with a random characteristic, a so-called \textit{mark}. Throughout this paper, the marks will always be $\R^+$-valued random variables.

We now rigorously introduce the notion of m.p.p.\ To this end,
let $\mathcal N$ be the space of integer-valued Borel measures $\mu$ on
$\R^n\times\R^+$ such that
\[
\mu(K\times\R^+)<+\infty
\qquad\text{for every compact set }K\subset\R^n.
\]
For $\mu\in\mathcal N$, define its ground measure by
\[
\mu_g(A):=\mu(A\times\R^+),
\qquad A\in\mathscr B(\R^n).
\]
We write $\mu \in \widehat{\mathcal{N}}$ if and only if $\mu_g$ is a simple counting measure on $\mathscr{B}(\R^n)$\ie if
\begin{equation}\label{eq:simple_counting_measure}
\mu_g(\{x\}) \in \{0,1\} \; \text{for every } x \in \R^n\,.
\end{equation}
We endow $\mathcal N$ with the $\sigma$-algebra $\mathscr B(\mathcal N)$ generated by the evaluation maps $\mu\mapsto\mu(B)$, where $B$ ranges over the bounded Borel subsets of $\R^n\times\R^+$; this is the Borel $\sigma$-algebra of the so-called $w^\#$-topology on $\mathcal N$ (cf.\ \cite[Section 9.1]{Daley-Vere-JonesII}).

Let $(\Omega,\mathscr{F},\mathbb{P})$ be a probability space. A m.p.p. on $\R^n$ with marks in $\R^+$ is a measurable map
$N\colon (\Omega,\mathscr{F})\to (\mathcal{N},\mathscr{B}(\mathcal{N}))$ such that $\mathbb{P}(\{\omega\in \Omega\colon N^\omega \in \widehat{\mathcal{N}}\})=1$.
Correspondingly, $N_g$ denotes the so-called \textit{ground process} associated with $N$. Hence, by definition of $N$, for $\mathbb{P}$-a.e. $\omega\in \Omega$, $N_g^\omega$ is a simple counting measure on $\mathscr{B}(\R^n)$ in the sense of \eqref{eq:simple_counting_measure}.

The \textit{probability law} of $N$ is defined as the \textit{push-forward measure}
\begin{equation*}
\mathbb{P}_{N}:=\mathbb{P} \circ N^{-1}
\end{equation*}
on $\mathscr{B}(\mathcal{N})$.
As it will be made clear in Remark \ref{rmk: N is a sum of dirac deltas}, the above definition of $N$ formalises the intuition that a marked point process on $\R^n$ with marks in $\R^+$ corresponds to a random collection of points $(x_i)_{i\in \N}\subset\R^n$, each carrying a corresponding mark $\rho_i \in \R^+$. This viewpoint naturally gives rise to the notion of a \textit{shift operator} on $\mathcal N$, defined by shifting the point locations by a fixed vector.
Namely, for any $y \in \R^n$ and $B \in \mathscr{B}(\R^n \times \R^+)$, we define
\begin{equation*}
S'_yB:=\{(x+y,\rho): (x,\rho) \in B\}\,,
\end{equation*}
clearly, $S'_yB \in \mathscr{B}(\R^n \times \R^+)$. Then, on $\mathcal N$ we can define the \textit{shift operator} $S_y: \mathcal{N} \to \mathcal{N}$ as
\begin{equation*}
(S_y N)(B):= N(S'_yB)\,, \text{ for every } N\in \mathcal{N}\,,\ B \in \mathscr{B}(\R^n \times \R^+)\,.
\end{equation*}
Therefore, $E\in \mathscr{B}(\mathcal{N})$ is called \textit{shift-invariant} if
\begin{equation*}
S_y E=E\, \ \ \text{for every } y\in \R^n\,,
\end{equation*}
and we denote by $\mathscr{T}_\mathcal{N}\subset \mathscr{B}(\mathcal{N})$ the sub-$\sigma$-algebra of shift-invariant sets\ie
\[
\mathscr{T}_\mathcal{N}:=\{E\in\mathscr{B}(\mathcal{N}) \colon  S_y E=E\; \text{for every } y\in \R^n\}.
\]
Moreover, set
\begin{equation}\label{eq:I_invar}
\mathscr{T}:=N^{-1}(\mathscr{T}_\mathcal{N})\,;
\end{equation}
it is immediate to check that $\mathscr{T}$ is a sub-$\sigma$-algebra of $\mathscr{F}$.

We are now ready to give the following definition.
\begin{definition}\label{def:stationarity} Let $N\colon (\Omega,\mathscr{F},\mathbb{P})\to (\mathcal{N},\mathscr{B}(\mathcal{N}))$ be a m.p.p. on $\R^n$ with marks in $\R^+$, then
\begin{itemize}
\item[$\rm{(i)}$] $N$ is \textit{stationary} (with respect to $(S_y)_{y\in \R^n}$) if
\[
\mathbb P_N\circ S_y^{-1}=\mathbb P_N
\qquad\text{for every }y\in\R^n.
\]
\item[$\rm{(ii)}$] $N$ is \textit{ergodic} if it is stationary and for every $E\in \mathscr{T}_\mathcal{N}$, there holds
\begin{equation*}
\mathbb{P}_N(E)\in \{0,1\}\,,
\end{equation*}
or, equivalently, $\mathscr T_{\mathcal N}$ is $\mathbb P_N$-trivial.
\end{itemize}
\end{definition}

Next we recall the notion of intensity of a m.p.p., for which we refer the reader to \cite[Chapter 9.5]{Daley-Vere-JonesII}.

\begin{definition}\label{def:finite intensity}
Let $N$ be a m.p.p.\ on $\R^n$ with marks in $\R^+$ and $N_g$ the associated ground process. The \textit{intensity or expectation measures} of $N$ and $N_g$ are defined, respectively, as the deterministic measures $M$ and $M_{g}$ given by
\begin{equation*}
\begin{split}
M(B) &:= \mathbb{E}[N(B)] \quad \text{for every} \; B\in \mathscr{B}(\R^n\times\R^+)\,,
\\[2pt]
M_g(A) &:= \mathbb{E}[N_g(A)] \quad \text{for every} \; A \in \mathscr{B}(\R^n)\,.
\end{split}
\end{equation*}
If $M$ (respectively $M_g$) is boundedly finite, we say that $N$ (respectively $N_g$) has \textit{finite intensity}.
\end{definition}
Let $N$ be stationary and assume that $N$ and $N_g$ have finite intensity. Assume moreover that $m_g:=\mathbb{E}[N_g(Q)]>0$, then \cite[Lemma A2.7.II]{Daley-Vere-JonesI} (see also the comments before \cite[Lemma 12.2.III]{Daley-Vere-JonesII}) yields the following factorisation
\begin{equation*}
M= m_g \mathcal{L}^n \otimes \pi\,,
\end{equation*}
where $\pi$ is a \textit{probability measure} on $(\R^+, \mathscr{B}(\R^+))$. The constant $m_g$ is the average number of points of $N_g$ lying in a unit cube and is usually referred to as the \textit{intensity of the ground process}.

Hereafter throughout this section we are going to assume that $N$ and $N_g$ have finite intensity and that $m_g>0$.

\begin{remark}\label{rmk: N is a sum of dirac deltas}
\normalfont	Let $N \in \mathcal{N}$. By \cite[Proposition 9.1.III (ii)]{Daley-Vere-JonesII}, there exist an at most countable index set $I$,  pairwise distinct
points $(x_i,\rho_i)_{i \in I} \subset \R^n \times \R^+$, with  $\#\big((x_i,\rho_i)_{i\in I}\cap B\big)<+\infty$ for every bounded $B\in\mathscr{B}(\R^n \times \R^+)$, and multiplicities $(k_i)_{i \in I} \subset \N$, such that
\[N = \sum_{i\in I} k_i \delta_{(x_i,\rho_i)}\,.\]
If additionally $N \in \widehat{\mathcal{N}}$, then by \eqref{eq:simple_counting_measure} we have $k_i=1$ for every $i\in I$ and
$x_i\neq x_j$ whenever $i\neq j$.
Therefore,
\begin{equation}\label{eq:m.p.p.repres}
N = \sum_{i\in I} \delta_{(x_i,\rho_i)}\,.
\end{equation}
\end{remark}

\subsubsection{Campbell's theorems and Palm distributions}\label{subsec:Campbell_Palm}
In this subsection we recall two versions of the Campbell Theorem and the definition of Palm distribution.

The next result can be found in \cite[Paragraphs 13.1 $\&$ 13.2]{Daley-Vere-JonesII}.

\begin{theorem}[Campbell's Theorem]\label{thm:Campbell}
Let $N$ be a m.p.p. on $\R^n$ with marks in $\R^+$. Assume that $N$ is stationary and of finite intensity. Let $g:\R^n\times \R^+\to [0,+\infty]$ be a Borel function  and set
\begin{equation}\label{eq:G_N_def}
G_N
:=
\int_{\R^n\times\R^+}
g(x,\rho)\,\mathrm dN(x,\rho)
=
\sum_{i\in I}
g(x_i,\rho_i).
\end{equation}
Then, we have
\begin{equation*}
\mathbb{E}[G_{N}]=\int_{\R^n\times \R^+} g(x,\rho)\,\mathrm{d}M(x,\rho)=m_g\int_{\R^+}\int_{\R^n} g(x,\rho)\,\mathrm{d}\L^n(x)\,\mathrm{d}\pi(\rho)\,.	\end{equation*}
\end{theorem}

\begin{lemma}[{\cite[Lemma 12.2.III]{Daley-Vere-JonesII}}]\label{lem:repres_cond}
Let $N$ be a m.p.p. on $\R^n$ with marks in $\R^+$. Assume that $N$ is stationary and of finite intensity. Let $g:\R^n\times \R^+\to [0,+\infty]$ be a Borel function, $G_N$ be as in \eqref{eq:G_N_def}, and $\mathscr{T} \subset \mathscr{F}$ be as in \eqref{eq:I_invar}. Then, there exists a $\mathscr{T}$-measurable map $\xi$ with values in the set of finite measures on $(\R^+,\mathscr{B}(\R^+))$, such that
\begin{equation*}
\mathbb{E}[G_{N}|\mathscr{T}](\omega)=\int_{\R^+}\int_{\R^n}g(x,\rho)\,\mathrm{d}\L^n(x)\,\mathrm{d}\xi^\omega(\rho)\, \ \ \mathrm{for }\ \mathbb{P}\text{-a.e.} \ \omega\in \Omega\,.
\end{equation*}
In the ergodic case, $\xi = m_g \pi$ almost surely.
\end{lemma}

We now recall the notion of \textit{Palm distributions} for a stationary m.p.p., which are introduced via a refined version of Theorem \ref{thm:Campbell}, cf. \cite[Theorem 13.2.III]{Daley-Vere-JonesII}.

\begin{theorem}[Refined Campbell's Theorem]\label{thm: refined Campbell theorem} Let $N$ be a m.p.p. on $\R^n$ with marks in $\R^+$. Assume that $N$ is stationary and of finite intensity. Then, there exists a family $\{\mathcal{P}_{(0,\rho)}\}_{\rho \in \R^+}$ of probability measures on $(\mathcal{N},\mathscr{B}(\mathcal{N}))$, called Palm distributions associated to $N$, such that
\begin{equation}\label{eq: Palm}
\mathbb E\left[
 \int_{\R^n\times\R^+}f(x,\rho,N)\,\mathrm{d}{N}(x,\rho)
 \right]=
\int_{\R^n\times\R^+}
 \left(
 \int_{\mathcal N}
 f(x,\rho,S_{-x}\mu)\,
 \mathrm{d}\mathcal P_{(0,\rho)}(\mu)
 \right)
 \mathrm{d} M(x,\rho),
\end{equation}
for every nonnegative $\mathscr{B}(\R^n) \otimes \mathscr{B}(\R^+) \otimes \mathscr{B}(\mathcal{N})$-measurable function $f$.
\end{theorem}
We notice that, for every
$A\in\mathscr B(\R^n)$ with
$0<\mathcal L^n(A)<+\infty$,
$I\in\mathscr B(\R^+)$, and
$E\in\mathscr B(\mathcal N)$, choosing
\[
f(x,\rho,\mu)
:=
\chi_A(x)\chi_I(\rho)\chi_E(S_x\mu)
\]
in \eqref{eq: Palm}, we obtain
\begin{align}
\mathbb E\left[
 \int_{A\times I}
 \chi_E(S_xN)\,\mathrm dN(x,\rho)
 \right] &=
\int_{A\times I}
 \left(
 \int_{\mathcal N}
 \chi_E(\mu)\,
 \mathrm d\mathcal P_{(0,\rho)}(\mu)
 \right)
 \mathrm dM(x,\rho)
\nonumber\\
&=
m_g\mathcal L^n(A)
\int_I
 \mathcal P_{(0,\rho)}(E)\,
 \mathrm d\pi(\rho),
\label{eq:Palm_mark_averaged}
\end{align}
since by the group property of the shifts $S_x(S_{-x}\mu)=\mu.$

\subsubsection{Ergodic Theorems}\label{subsec:ergodic_theorems}
In this subsection we recall the statement of an ergodic theorem for m.p.p. which is useful for our purposes and for which we refer the reader to \cite[Theorem 12.2.IV]{Daley-Vere-JonesII}.
\begin{theorem}[Ergodic Theorem]\label{thm:ergodic_thm}
Let $N$ be a m.p.p. on $\R^n$ with marks in $\R^+$. Assume that $N$ is stationary and of finite intensity. Then, the following statements hold:
\begin{itemize}
\item[\rm{(i)}] There exists $\Omega'\in\mathscr{F}$ with $\mathbb{P}(\Omega')=1$ such that for every $\o\in \Omega'$,
\begin{equation*}
\lim_{\eps\to 0}\,\eps^n\sum_{i=1}^\infty f(\eps x_i^\omega)=\xi^\omega(\R^+)\int_{\R^n}f(x)\,\mathrm{d}x\,,
\end{equation*}
for every $f\in C^0_c(\R^n)$.
\smallskip
\item[\rm{(ii)}]
Let $h\colon\R^+\to\R$ be a Borel function satisfying
\begin{equation}\label{eq:conditional_integrability_h}
\int_{\R^+}|h(\rho)|\,\mathrm d\xi^\omega(\rho)
<+\infty
\qquad\text{for }\, \mathbb P\text{-a.e. }\omega\in\Omega,
\end{equation}
where $\xi$ is the random measure whose existence is established by Lemma \ref{lem:repres_cond}.
Then there exists $\Omega_h\in\mathscr F$, with
$\mathbb P(\Omega_h)=1$, such that, for every
$\omega\in\Omega_h$ and every $f\in C^0_c(\R^n)$,
\begin{equation*}
\lim_{\eps\to0}
\eps^n\sum_i
f(\eps x_i^\omega)h(\rho_i^\omega)
=
\left(
\int_{\R^+}h(\rho)\,\mathrm d\xi^\omega(\rho)
\right)
\int_{\R^n}f(x)\,\mathrm dx.
\end{equation*}
\end{itemize}
\end{theorem}

The following remark is in order.

\begin{remark}\label{rem:ergodic for domains}
\normalfont
Let $h\colon\R^+\to\R$ be a Borel function satisfying \eqref{eq:conditional_integrability_h},
then there exists $\Omega_h\in\mathscr F$, with
$\mathbb P(\Omega_h)=1$, such that, for every
$\omega\in\Omega_h$ and every bounded open set $U\subset\R^n$ with
$\mathcal L^n(\partial U)=0$ (in particular, every bounded Lipschitz domain), one has
\begin{equation}\label{eq:2nd_ergodic_thm}
\lim_{\eps\to0}
\eps^n
\sum_{\eps x_i^\omega\in U}
h(\rho_i^\omega)
=
\left(
\int_{\R^+}h(\rho)\,\mathrm d\xi^\omega(\rho)
\right)
\mathcal L^n(U).
\end{equation}
Indeed, consider first the case $h\geq0$ and define the positive
Radon measures
\[
\mu_{\eps,h}^\omega
:=
\eps^n\sum_{i=1}^{\infty}
h(\rho_i^\omega)\delta_{\eps x_i^\omega}.
\]
By Theorem \ref{thm:ergodic_thm}(ii), for every
$\omega\in\Omega_h$,
\[
\mu_{\eps,h}^\omega
\stackrel{*}{\rightharpoonup}
\left(
\int_{\R^+}h(\rho)\,\mathrm d\xi^\omega(\rho)
\right)\mathcal L^n
\qquad\text{vaguely in }\R^n.
\]
Since $\mathcal L^n(\partial U)=0$, the Portmanteau Theorem for vague convergence of positive Radon
measures yields
\[
\lim_{\eps\to0}\mu_{\eps,h}^\omega(U)
=
\left(
\int_{\R^+}h(\rho)\,\mathrm d\xi^\omega(\rho)
\right)\mathcal L^n(U),
\]
which is precisely \eqref{eq:2nd_ergodic_thm}.

For a general signed function $h$ satisfying
\eqref{eq:conditional_integrability_h}, we apply the preceding argument separately
to
\[
h^+:=\max\{h,0\}
\qquad\text{and}\qquad
h^-:=\max\{-h,0\}.
\]
Intersecting the corresponding full-probability sets and using
$h=h^+-h^-$ gives \eqref{eq:2nd_ergodic_thm}.

If, in addition, $N$ is ergodic, then $\xi$ is deterministic and
$\xi=m_g\pi$.
Therefore, \eqref{eq:2nd_ergodic_thm} reduces to
\[
\lim_{\eps\to0}
\eps^n
\sum_{\eps x_i^\omega\in U}
h(\rho_i^\omega)
=
m_g
\left(
\int_{\R^+}h(\rho)\,\mathrm d\pi(\rho)
\right)
\mathcal L^n(U)
\]
for $\mathbb P$-a.e.\ $\omega\in\Omega$.
\end{remark}

\subsubsection{Thinning of a marked point process} \label{sec:thinning}
A general stationary m.p.p.\ need not have a positive minimal distance between its points. In order to extract well-separated subconfigurations we use the following deterministic thinning procedure. For $\delta>0$ let
\begin{equation*}
Y_\delta:=\left\{\mu\in\mathcal N\colon \mu(B_\delta\times\R^+)=1\right\}\in\mathscr B(\mathcal N)\,,
\end{equation*}
and for $\mu\in\mathcal N$ define the $\delta$-thinning $\Theta_\delta(\mu)\in\mathcal N$ of $\mu$ by
\begin{equation*}
\Theta_\delta(\mu)(B):=\int_{\R^n\times\R^+}\chi_B(x,\rho)\,\chi_{Y_\delta}(S_x\mu)\,\mathrm d\mu(x,\rho)\,,\qquad B\in\mathscr B(\R^n\times\R^+)\,.
\end{equation*}
The map $\Theta_\delta\colon(\mathcal N,\mathscr B(\mathcal N))\to(\mathcal N,\mathscr B(\mathcal N))$ is measurable. If $\mu=\sum_{i\in\mathcal I}\delta_{(x_i,\rho_i)}\in\widehat{\mathcal N}$, with $\mathcal I$ an at most countable index set, then, since $B_\delta$ is open, $\chi_{Y_\delta}(S_{x_i}\mu)=1$ if and only if $|x_i-x_j|\geq\delta$ for every $j\neq i$; therefore
\begin{equation*}
\Theta_\delta(\mu)=\sum_{i\in\mathcal I_\delta}\delta_{(x_i,\rho_i)}\,,\qquad
\mathcal I_\delta:=\Big\{i\in\mathcal I\colon \inf_{j\in\mathcal I\setminus\{i\}}|x_i-x_j|\geq\delta\Big\}\,,
\end{equation*}
with the convention $\inf\emptyset=+\infty$. In other words, $\Theta_\delta$ removes all the points having another point at distance less than $\delta$, and keeps the remaining points together with their marks. This is the thinning used in \cite[Section 2.3.4]{Fra_Mat_Cat}; for a homogeneous Poisson point process, $\Theta_\delta(N)$ is Mat\'ern's first hard-core process \cite{Matern}.

Given a m.p.p.\ $N$, its $\delta$-thinning is the m.p.p.
\begin{equation*}
N^\delta:=\Theta_\delta(N)=\sum_{i\in\mathcal I_\delta}\delta_{(x_i,\rho_i)}\,.
\end{equation*}
Since $\mathcal I_\delta\subset\mathcal I_{\delta'}$ for $0<\delta'\leq\delta$, we have
\begin{equation}\label{eq:thinning_monotone}
N^\delta\leq N^{\delta'}\leq N\qquad\text{for }0<\delta'\leq\delta\,;
\end{equation}
in particular, $N^\delta$ has finite intensity whenever $N$ has. Moreover, the thinning commutes with the shifts, namely
\begin{equation}\label{eq:thinning_equivariance}
\Theta_\delta(S_y\mu)=S_y\Theta_\delta(\mu)\qquad\text{for every }y\in\R^n\text{ and }\mu\in\mathcal N\,.
\end{equation}
Consequently, if $N$ is stationary, then so is $N^\delta$; if $N$ is ergodic, then so is $N^\delta$, since \eqref{eq:thinning_equivariance} implies that $\Theta_\delta^{-1}(E)\in\mathscr T_{\mathcal N}$ for every $E\in\mathscr T_{\mathcal N}$, whence $\mathbb P_{N^\delta}(E)=\mathbb P_N(\Theta_\delta^{-1}(E))\in\{0,1\}$.

Hence, if $N$ is stationary and has finite intensity, all the results of Sections \ref{subsec:Campbell_Palm} and \ref{subsec:ergodic_theorems} apply to $N^\delta$. We denote by
\[
\mathscr T^\delta:=(N^\delta)^{-1}(\mathscr T_{\mathcal N})
\]
the corresponding invariant $\sigma$-algebra and by $\xi_\delta$ the $\mathscr T^\delta$-measurable random finite measure on $\R^+$ given by Lemma \ref{lem:repres_cond} applied to $N^\delta$. In particular, Lemma \ref{lem:repres_cond} with $g:=\chi_{Q\times\R^+}$ gives
\[
\xi(\R^+)=\mathbb E[N_g(Q)|\mathscr T]\,,\qquad \xi_\delta(\R^+)=\mathbb E[N^\delta_g(Q)|\mathscr T^\delta]\qquad\mathbb P\text{-a.s.}
\]

\begin{corollary}\label{thm:thinned_ergodic_thm}
Let $N$ be a stationary m.p.p.\ on $\R^n$ with marks in $\R^+$ and finite intensity. Then there exists $\Omega_*\in\mathscr F$ with $\mathbb P(\Omega_*)=1$ such that for every $\omega\in\Omega_*$, every $L\in\N$, every $f\in C^0_c(\R^n)$, and every bounded open set $V\subset\R^n$ with $\mathcal L^n(\partial V)=0$,
\begin{equation}\label{eq:thinned_ergodic_ground}
\lim_{\eps\to0}\eps^n\sum_{i\in\mathcal I_{2/L}^\omega}f(\eps x_i^\omega)=\xi_{2/L}^\omega(\R^+)\int_{\R^n}f(x)\,\mathrm dx\,,
\quad
\lim_{\eps\to0}\eps^n\#\{i\in\mathcal I_{2/L}^\omega\colon \eps x^\omega_i\in V\}=\xi_{2/L}^\omega(\R^+)\,\mathcal L^n(V)\,.
\end{equation}
\end{corollary}

\begin{proof}
For every $L\in\N$ the process $N^{2/L}$ is stationary and has finite intensity. Hence Theorem \ref{thm:ergodic_thm}(i) and Remark \ref{rem:ergodic for domains} with $h\equiv1$ (which satisfies \eqref{eq:conditional_integrability_h}, since $\xi_{2/L}$ is a finite measure), both applied to $N^{2/L}$, provide a set $\Omega_L\in\mathscr F$ of full probability on which \eqref{eq:thinned_ergodic_ground} holds. It then suffices to set $\Omega_*:=\bigcap_{L\in\N}\Omega_L$.
\end{proof}

We now show that the conditional intensities of the thinned processes recover the one of $N$ as $L\to\infty$; this also holds in the nonergodic case.

\begin{lemma}[Convergence of the conditional ground intensities]\label{lem:thinned_conditional_intensities}
Let $N$ be a stationary m.p.p.\ on $\R^n$ with marks in $\R^+$ and finite intensity. Then there exists $\Omega_0\in\mathscr F$ with $\mathbb P(\Omega_0)=1$ such that, for every $\omega\in\Omega_0$,
\[
0\leq\xi_{2/L}^\omega(\R^+)\leq\xi_{2/(L+1)}^\omega(\R^+)\leq\xi^\omega(\R^+)\quad\text{for every }L\in\N\,,
\quad\text{and}\quad
\lim_{L\to\infty}\xi_{2/L}^\omega(\R^+)=\xi^\omega(\R^+)\,.
\]
\end{lemma}
\begin{proof}
Choose $f_0\in C^0_c(\R^n)$ with $f_0\geq0$ and $\int_{\R^n}f_0\,\mathrm dx=1$. By Theorem~\ref{thm:ergodic_thm} and Corollary~\ref{thm:thinned_ergodic_thm}, the corresponding ergodic limits for $N$ and $N^{2/L}$ hold on a common set of probability one, simultaneously for every $L\in\N$. Since, by \eqref{eq:thinning_monotone},
\[
N^{2/L}\leq N^{2/(L+1)}\leq N\,,
\]
passing to the limit as $\eps\downarrow 0$ and using the first identity in \eqref{eq:thinned_ergodic_ground} gives
\[
0\leq\xi_{2/L}^\omega(\R^+)\leq\xi_{2/(L+1)}^\omega(\R^+)\leq\xi^\omega(\R^+)
\]
on this set. Thus, there exists a random variable $Z$ such that
\[
\xi_{2/L}^\omega(\R^+)\uparrow Z(\omega)  \text{ as } L\to \infty\,, \quad \text{where } Z(\omega)\leq\xi^\omega(\R^+)\,.
\]
By simplicity and local finiteness of the ground configuration, every point is retained by the $2/L$-thinning for all sufficiently large $L$. Hence,
\[
N_g^{2/L}(Q)\uparrow N_g(Q)\qquad\mathbb P\text{-a.s.}
\]
The above observation, together with the conditional Campbell formula provided by Lemma \ref{lem:repres_cond} and monotone convergence, yields
\[
\mathbb E[Z]=\lim_{L\to\infty}\mathbb E[\xi_{2/L}(\R^+)]=\lim_{L\to\infty}\mathbb E[N_g^{2/L}(Q)]=\mathbb E[N_g(Q)]=\mathbb E[\xi(\R^+)]<+\infty\,.
\]
Since $0\leq Z\leq\xi(\R^+)$ and the expectations agree, $Z=\xi(\R^+)$ almost surely.
\end{proof}

\begin{remark}[The ergodic case]\label{rmk:ergodic_conditional_intensities_thinning}
\normalfont
If $N$ is ergodic, then so is $N^\delta$ for every $\delta>0$, and the measures $\xi$ and $\xi_\delta$ are deterministic. More precisely, $\xi=m_g\pi$ by Lemma \ref{lem:repres_cond}, while \eqref{eq:Palm_mark_averaged} with $A=Q$ and $E=Y_\delta$ gives
\[
\xi_\delta=m_g\,q_\delta\,\pi\,,\qquad q_\delta(\rho):=\mathcal P_{(0,\rho)}(Y_\delta)\,.
\]
For $\pi$-a.e.\ $\rho$, the Palm distribution $\mathcal P_{(0,\rho)}$ is concentrated on simple, locally finite configurations having a point at the origin; hence $\chi_{Y_\delta}\uparrow1$ $\mathcal P_{(0,\rho)}$-a.e.\ as $\delta\downarrow0$, and $q_\delta(\rho)\uparrow1$ by monotone convergence. Consequently,
\[
|\xi-\xi_\delta|(\R^+)=m_g\int_{\R^+}\bigl(1-q_\delta(\rho)\bigr)\,\mathrm d\pi(\rho)\longrightarrow0\qquad\text{as }\delta\downarrow0\,,
\]
so that in the ergodic case the convergence in Lemma~\ref{lem:thinned_conditional_intensities} holds along the whole family $\delta\downarrow0$; cf.\ \cite[(2.21)--(2.22)]{Fra_Mat_Cat}.
\end{remark}

\section{Statement of the main result}\label{sec:model_result}
In this section, we introduce the functionals under consideration and present our main result.
\subsection{Setup and assumptions}
We consider a \emph{multi-well} potential $W\colon \R\to [0,+\infty)$ such that
\begin{enumerate}[label=($\textrm{W}$\arabic*)]
\item \label{W1} $W\in C^0(\R)$ and $\{W=0\}=\{a_0, a_1,\dots,a_k\}=:\K_W$, with  $0=:a_0<a_1<\dots<a_k$, for $k\in \N$;

\smallskip

\item \label{W2} there exist $C>0$ and $T>0$ such that $W(t)\geq C|t|$ for every $t \in \R$ with $|t|\geq T$.
\end{enumerate}

\medskip

Let $d_\ell:\R\to [0,+\infty)$ be the function defined as
\begin{equation*}
d_\ell(\zeta):=d_W(a_\ell, \zeta)\,,
\end{equation*}
where for every $\zeta_1,\zeta_2\in \R$ we have
\begin{equation}\label{eq:W_distance}
d_W(\zeta_1,\zeta_2):=2\,\bigg|\int_{\zeta_1}^{\zeta_2}\sqrt{W(s)}\,\mathrm{d}s\bigg|\,.
\end{equation}
We recall the following classical result which will be of particular use in the sequel. For a proof we refer the reader to \cite[Proposition 2.1]{Baldo}.

\begin{proposition}\label{prop:standard_MM_trick}
Let $W$ satisfy \ref{W1}--\ref{W2}, and let $U\subset\R^n$ be open. Then the following statements hold true.
\begin{enumerate}[label=(\roman*)]
\item For every $\ell\in\{0,\ldots,k\}$ we have
\begin{equation*}
|d_\ell(s)-d_\ell(t)|\leq d_W(s,t)
\qquad\text{for every }s,t\in\R,
\end{equation*}
and $d_\ell$ is locally Lipschitz with respect to the Euclidean
distance.
\smallskip
\item If $v\in H^1_{\mathrm{loc}}(U)\cap L^\infty_{\mathrm{loc}}(U)$,
then $d_\ell\circ v\in W^{1,1}_{\mathrm{loc}}(U)$ and
\[
|\nabla(d_\ell\circ v)|
\leq 2\sqrt{W(v)}\,|\nabla v|
\qquad\text{a.e.\ in }U\,.
\]
In particular, if $\mathcal L^n(U)<+\infty$ and
$v\in H^1(U)\cap L^\infty(U)$, then
$d_\ell\circ v\in W^{1,1}(U)$ and
\begin{equation}\label{eq:MM_bound}
\int_U|\nabla(d_\ell\circ v)|\,\mathrm dx
\leq
2\int_U\sqrt{W(v)}\,|\nabla v|\,\mathrm dx\,.
\end{equation}
\end{enumerate}
\end{proposition}

We now introduce a notion of nonlinear capacity which we call the Modica--Mortola or $W$-capacity. In Definition \ref{def:W-capacity} below we are going to preliminarily introduce it for a ball (relative to $\R^n$) since this will be the key limiting object emerging in the $\Gamma$-convergence result, Theorem \ref{main_thm}. The definition of $W$-capacity for general subsets of $\R^n$, together with its main properties, is postponed to Appendix \ref{app:general_W_capacity}.

\begin{definition}[$W$-capacity of a ball]\label{def:W-capacity}
Let $W$ satisfy \ref{W1}--\ref{W2}. For every $\rho>0$ and $\ell\in\{1,\dots,k\}$ we define the $W$-capacity of $B_\rho$ in $\R^n$ at the potential well $a_\ell$ as
\begin{equation}\label{eq:cap_r_a}
\mathrm{Cap}_W(B_{\rho}, \R^n; a_\ell):=\inf_{v\in \mathcal{A}(\rho,a_\ell)}\int_{\R^n}\big(W(v)+|\nabla v|^2\big)\,\mathrm{d}x\,,
\end{equation}
where
\begin{equation}\label{eq:admiss_competitors_n_geq_3}
\mathcal A(\rho,a_\ell)
:=
\left\{
v\in H^1_{\mathrm{loc}}(\R^n):
\nabla v\in L^2(\R^n;\R^n), \;
v=0\; \text{a.e.\ in }B_\rho, \;
d_\ell\circ v\in L^{1^*}(\R^n)
\right\},
\end{equation}
with $1^*:=\frac{n}{n-1}$.
\end{definition}

We notice that \eqref{eq:cap_r_a} is well-defined also for $\ell=0$. However, since $a_0=0$ is a potential well, we clearly have
$\mathrm{Cap}_W(B_\rho,\R^n; a_0)=0$ for every $\rho>0$.

We also observe that the minimisation in \eqref{eq:cap_r_a} can be carried out over bounded functions whose image belongs to $[0, a_\ell]$. Indeed if $v \in \mathcal A(\rho,a_\ell)$, then the function defined as
\begin{equation}\label{eq:v-trunc}
\tilde v := \min\{\max\{v,0\}, a_\ell\}
\end{equation}
satisfies both $\tilde v \in [0, a_\ell]$ and $d_\ell\circ \tilde v \leq d_\ell\circ v$ a.e. in $\R^n$. Moreover, we have $\tilde v \in \mathcal A(\rho,a_\ell)$ and
\[
\int_{\R^n}\big(W(\tilde v)+|\nabla \tilde v|^2\big)\,\mathrm{d}x\leq \int_{\R^n}\big(W(v)+|\nabla v|^2\big)\,\mathrm{d}x\,.
\]

\begin{remark}[Boundary condition at infinity]\label{rem:boundary_conditions}
\normalfont In the definition of the class of admissible competitors $\mathcal{A}(\rho,a_\ell)$ (cf.\ \eqref{eq:admiss_competitors_n_geq_3}) the boundary condition at infinity is prescribed by requiring that $d_\ell\circ v\in L^{1^*}(\R^n)$.
We notice that this choice is suggested by the so-called Modica--Mortola trick combined with \eqref{eq:MM_bound}
and by the scaling invariant nature of the homogeneous $W^{1,1}(\R^n)$-Sobolev Inequality.
We also observe that the alternative choice
\[
v-a_\ell \in L^{2^*}(\R^n) \quad \text{with} \quad 2^*:=\frac{2n}{n-2},
\]
would enforce the restriction $n>2$ on the space dimension, which is, however, not necessary for our main result, as will be apparent from the analysis.

Moreover, we observe that the infimum in \eqref{eq:cap_r_a}-\eqref{eq:admiss_competitors_n_geq_3} is attained, as shown in Proposition \ref{rem:cap_pot}.
\end{remark}

\begin{remark}[Continuity property of the capacity]\label{rem:cont_cap}
\normalfont Let $\ell\in \{1,\ldots, k\}$; we observe that the nonlinear capacitary function $\rho\mapsto \varphi(\rho,a_\ell)$ defined as
\begin{equation}\label{def:phi}
\varphi(\rho,a_\ell):=\mathrm{Cap}_W(B_\rho,\R^n;a_\ell)
\end{equation}
is continuous (see Proposition \ref{prop:cont_cap}).
\end{remark}

Now let $N$ be a m.p.p. on $\R^n$ with marks in $\R^+$. As already observed (cf.\ \eqref{eq:m.p.p.repres}), $N$ can be written as a random counting measure of the form
\[
N=\sum_{i=1}^\infty \delta_{(x_i,\rho_i)}\,,
\]
for some $\R^n$-valued random variables $(x_i)_{i\in \N}$ and $\R^+$-valued random variables $(\rho_i)_{i\in \N}$.

We then assume that $N$ satisfies the following hypotheses:
\begin{enumerate}[label=(H\arabic*)]
\item \label{H1} $N$ is stationary\,;
\item \label{H2} $N$ and $N_g$ have finite intensity\,;
\item \label{H3} $m_g:=\mathbb E[N_g(Q)]>0$\,;
\item \label{H4} the marks $(\rho_i)_{i\in \N}$ satisfy the moment condition
\begin{equation}\label{eq:sharp-mc}
\mathbb E\bigg[\sum_{x_i \in Q} {\rho^{n-1}_i}\Big| \mathscr{T}\bigg]<+\infty \quad \text{$\mathbb P$-a.e. in $\Omega$}\,.
\end{equation}
\end{enumerate}

\begin{remark}[On the assumptions on $N$]\label{rem:assumptions}
\normalfont Assumption \ref{H1} provides the translation-invariant probabilistic
framework used in our homogenisation argument. In particular, it
allows us to obtain effective
coefficients that are independent of the spatial variable.

Moreover, in view of Lemma \ref{lem:repres_cond}, assumptions \ref{H1}--\ref{H2} ensure that \ref{H4} can be equivalently rewritten as
\[
\int_0^{+\infty} \rho^{n-1}\,\mathrm{d}\xi^\omega(\rho)<+\infty\,,
\]
for $\mathbb P$-a.e. $\omega \in \Omega$.
We also remark here that the moment condition \eqref{eq:sharp-mc} implies that
\[
 \mathbb E\bigg[\sum_{x_i \in Q}\varphi(\rho_i, a_\ell)\Big | \mathscr{T}\bigg]<+\infty \quad \text{$\mathbb P$-a.e. in $\Omega$},
\]
as we are going to show in Section \ref{sec: analytic_building_blocks} below (cf.\ Proposition \ref{cap_scaling} and Remark \ref{rem:why_this_rho_scaling_enough}).

Finally, assumption \ref{H3} guarantees that the ground process $N_g$ is nontrivial.
\end{remark}

\subsection{The functionals}
Let $\e>0$ and let $U\subset \R^n$ be open, bounded, and Lipschitz. For simplicity we will also assume $U$ to be star-shaped with respect to the origin, so that the sets $(\eps^{-1}U)_{\eps>0}$ form a nested sequence.

Given a m.p.p. $N$ as above, we define the random set of droplets
\begin{equation}\label{eq:droplet_set}
D_\eps:=\bigcup_{i\in \I_\eps(U)} \overline B_{\alpha_\eps \rho_i}(\eps x_i)\,,
\end{equation}
where
\begin{equation}\label{eq:random_index_sets}
\I_{\eps}(U):=\{i\in \N\colon \eps x_i\in U\}\,
\end{equation}
and
\begin{equation}\label{eq:alpha_eps}
\alpha_{\eps}:=\eps^{\frac{n}{n-1}}\,.
\end{equation}
For every $\omega \in \Omega$ we consider the functionals $\mathcal{F}^\omega_\eps\colon L^1(U)\longrightarrow [0,+\infty]$ defined as
\begin{equation}\label{eq:random_Modica_Mortola_perf}
\mathcal{F}^\omega_\eps(u):=\begin{cases}
\ds \frac{1}{\delta_\eps}\int_{U}W(u)\,\mathrm{d}x+\delta_\eps\int_U |\nabla u|^2\,\mathrm{d}x\,&\ \text{if } u\in H^{1}(U) \ \text{with } u=0\, \text{ a.e. in ${U\cap D^\omega_\eps}$},\\[7pt]
+\infty\,& \ \text{otherwise in } L^1(U)\,,
\end{cases}
\end{equation}
where $W$ satisfies \ref{W1}--\ref{W2} and $\delta_\eps>0$ is the infinitesimal sequence given by
\begin{equation}\label{eq:delta_eps_def}
\delta_{\eps}:=\eps^{\frac{n}{n-1}}\,.
\end{equation}
In the following remark we motivate the choice of the parameters $\alpha_\e$ and $\delta_\e$ as in \eqref{eq:alpha_eps} and \eqref{eq:delta_eps_def}, respectively.

\begin{remark}[Heuristics for the scalings]\label{rem:choice_of_scal}
\normalfont
We now explain heuristically the critical scaling that yields a
nontrivial capacitary contribution involving both the potential and
the Dirichlet terms. For this discussion, we temporarily regard
$\alpha_\eps$ and $\delta_\eps$ as independent positive parameters,
with $\alpha_\eps \ll \eps$.

Fix $x_0\in\R^n$, $\rho>0$, and $\ell\in\{1,\ldots,k\}$.
For $\eps>0$ sufficiently small, consider a function
$v\in H^1(B_\eps(\eps x_0))$ satisfying
\[
v=0
\quad \text{a.e.\ in }
B_{\alpha_\eps\rho}(\eps x_0),
\qquad
v=a_\ell
\quad\text{on }\partial B_\eps(\eps x_0)
\]
in the trace sense. Set
\[
R_\eps:=\frac{\eps}{\alpha_\eps}
\qquad\text{and}\qquad
\zeta(y):=v(\eps x_0+\alpha_\eps y)\,;
\]
then $R_\eps\to+\infty$ as $\eps \to 0$ and
\[
\zeta=0
\quad\text{a.e.\ in }B_\rho\,,
\qquad
\zeta=a_\ell
\quad\text{on }\partial B_{R_\eps}
\]
in the trace sense.
Setting
\[
A_\eps
:=
B_\eps(\eps x_0)
\setminus\overline B_{\alpha_\eps\rho}(\eps x_0)\,,
\]
the change of variables $x=\eps x_0+\alpha_\eps y$ gives
\begin{align}\label{eq:scaling_1}
&\frac1{\delta_\eps}\int_{A_\eps}W(v)\,\mathrm dx
+\delta_\eps\int_{A_\eps}|\nabla v|^2\,\mathrm dx
\nonumber\\
&\qquad =
\frac{\alpha_\eps^n}{\delta_\eps}
\int_{B_{R_\eps}\setminus\overline B_\rho}
W(\zeta)\,\mathrm dy
+
\alpha_\eps^{n-2}\delta_\eps
\int_{B_{R_\eps}\setminus\overline B_\rho}
|\nabla\zeta|^2\,\mathrm dy\,.
\end{align}
We observe that under the spatial scaling $x_i\mapsto\eps x_i$, assumptions \ref{H1}--\ref{H2} imply that the expected number of centres
falling in a bounded region $U$ is
\[
\mathbb E\bigl[N_g(\eps^{-1}U)\bigr]
=
m_g\eps^{-n}\mathcal L^n(U)\,.
\]
This suggests that an order-one cumulative energy contribution should
correspond to a single-droplet energy of order $\eps^n$.
To retain both terms in the rescaled capacitary problem, we therefore
require the two coefficients in \eqref{eq:scaling_1} to be of this
order; that is,
\[
\frac{\alpha_\eps^n}{\delta_\eps}\sim\eps^n,
\qquad
\alpha_\eps^{n-2}\delta_\eps\sim\eps^n\,.
\]
Combining these relations yields
\[
\alpha_\eps\sim\eps^{\frac{n}{n-1}},
\qquad
\delta_\eps\sim\alpha_\eps\,.
\]
Hence, if we choose the normalisation
\[
\frac{\alpha_\eps^n}{\delta_\eps}
=
\alpha_\eps^{n-2}\delta_\eps
=
\eps^n\,,
\]
we get
\[
\alpha_\eps=\delta_\eps
=\eps^{\frac{n}{n-1}}.
\]
With this choice, \eqref{eq:scaling_1} becomes
\[
\eps^n
\int_{B_{R_\eps}\setminus\overline B_\rho}
\bigl(W(\zeta)+|\nabla\zeta|^2\bigr)\,\mathrm dy\,.
\]
Thus, recalling that $R_\eps\to+\infty$, the rescaled single-droplet problem has precisely the energy
density used in the definition of
$\mathrm{Cap}_W(B_\rho,\R^n;a_\ell)$.

Clearly, the description in terms of an isolated droplet surrounded
by a region of size $\eps$ is only heuristic. A general stationary
marked point process need not have a uniform positive separation between its centres, so the corresponding neighbourhoods need not
be disjoint. The thinning procedure introduced in Section \ref{sec:thinning} provides
separated subconfigurations on which suitable disjoint
neighbourhoods can be constructed. The remaining geometric
difficulties, including those associated with large marks, must be
controlled separately in the rigorous proof.
\end{remark}

\subsection{The main result}
We are now in the position to state the main result of this paper which is an almost sure $\Gamma$-convergence result for the random functionals $\mathcal F_\e$.

\begin{theorem}[$\Gamma$-convergence]\label{main_thm}
Let $n\geq2$, let $W$ satisfy \ref{W1}--\ref{W2}, and let
$U\subset\R^n$ be a bounded Lipschitz domain, star-shaped with respect
to the origin.

Let $N$ be a m.p.p. on $\R^n$ with marks in $\R^+$ satisfying \ref{H1}--\ref{H4}.
Let $\F_\eps$ be the random functionals as in \eqref{eq:random_Modica_Mortola_perf}. Then, there exists $\Omega' \in \mathscr{F}$ with $\mathbb P(\Omega')=1$ such that for every $\omega\in \Omega'$ the functionals $\mathcal{F}_{\eps}^\omega$ $\Gamma$-converge with respect to the strong $L^1(U)$-topology to $\F^{\omega}_0:L^{1}(U)\longrightarrow [0,+\infty]$ defined as
\begin{equation}\label{eq:limit_functionals}
\F^\omega_0(u):=\begin{cases} \ds \sum_{0\leq \ell<m\leq k}\sigma_{\ell m}\mathcal{H}^{n-1}(\Sigma_{\ell m}(u))+\sum_{\ell=1}^k c_\ell (\omega)\,\L^n(\{u=a_\ell\})\,,& \text{if} \; u\in BV(U;\mathcal{K}_W)
\cr\cr
+ \infty & \text{otherwise in } L^{1}(U)\,.
\end{cases}
\end{equation}
In \eqref{eq:limit_functionals} $\sigma_{\ell m }$ are the positive constants given by
\begin{equation}\label{eq:min_ij_cost}
\sigma_{\ell m }:=2\int_{a_\ell}^{a_m}\sqrt{W(s)}\,\mathrm{d}s\,,
\end{equation}
and $\Sigma_{\ell m}(u)$ are the $(n-1)$-rectifiable sets defined as
\begin{equation*}
\Sigma_{\ell m}(u):=\partial^*\{u=a_\ell\}\cap\partial^*\{u=a_m\}\cap U\,,
\end{equation*}
for every $0\leq \ell<m\leq k$. For each $\ell=1,\dots,k$, $c_\ell$ is the random coefficient defined as
\begin{equation}\label{def:c_l_thm}
c_\ell(\omega):=
\mathbb E\bigg[
\sum_{x_i\in Q}\varphi(\rho_i,a_\ell)
\bigg|\mathscr T
\bigg](\omega)
=
\int_{\mathbb R^+}\varphi(\rho,a_\ell)\,\mathrm{d}\xi^\omega(\rho)\,,
\end{equation}
where $\varphi$ is as in \eqref{def:phi}.  If, additionally, $N$ is ergodic, then $c_\ell$ is deterministic and given by
\[
c_\ell
=
\mathbb E\bigg[
\sum_{x_i\in Q}\varphi(\rho_i,a_\ell)
\bigg]
=
m_g\int_{\mathbb R^+}\varphi(\rho,a_\ell)\,\mathrm{d}\pi(\rho)\,.
\]
\end{theorem}

\section{Properties of the \texorpdfstring{$W$}{W}-capacity}\label{sec: analytic_building_blocks}
In this section, we study the $W$-capacity of balls, both relative
to $\R^n$ (see Definition \ref{def:W-capacity}) and relative to larger concentric balls. These are the
only configurations needed in the proof of the main
$\Gamma$-convergence result, Theorem \ref{main_thm}. In particular, we establish a radial
characterisation of the corresponding minimisation problems and
derive the properties and estimates used in the subsequent analysis.

The extension of the $W$-capacity to general sets, together with
its capacitary properties, is presented separately in
Appendix~\ref{app:general_W_capacity}, for completeness. This separation allows us to
keep the present section focused on the variational problems
relevant to the homogenisation argument, while providing a general
framework for the terminology and notation adopted throughout
the paper.

Recall $\mathrm{Cap}_W(B_\rho,\R^n;a_\ell)$ introduced in
Definition~\ref{def:W-capacity}. Moreover, for $0<r<R<+\infty$, we define
\begin{multline}\label{eq:relative_scalar_W_capacity}
\mathrm{Cap}_W(B_r,B_R;a_\ell)
:=
\inf\bigg\{
\int_{\R^n}\bigl(W(v)+|\nabla v|^2\bigr)\,\mathrm dx:
v\in H^1_{\mathrm{loc}}(\R^n),\
\nabla v\in L^2(\R^n;\R^n),
\\
v=0\, \ \text{a.e.\ in }B_r,\
v=a_\ell\ \text{a.e.\ in }\R^n\setminus B_R
\bigg\}.
\end{multline}
For $R=+\infty$ we set $B_{+\infty}:=\R^n$, so that $\mathrm{Cap}_W(B_r,B_{+\infty};a_\ell)=\mathrm{Cap}_W(B_r,\R^n;a_\ell)$ is as in \eqref{eq:cap_r_a}.

\medskip

We start by proving the existence of a capacitary potential.

\begin{proposition}[Existence of a capacitary potential]\label{rem:cap_pot}
Let $\ell\in\{1,\ldots,k\}$ and $0<\rho<R\leq+\infty$. Then $\mathrm{Cap}_W(B_\rho,B_R;a_\ell)<+\infty$, and the minimisation problem defining $\mathrm{Cap}_W(B_\rho,B_R;a_\ell)$ has a solution with values in $[0,a_\ell]$.
\end{proposition}
\begin{proof}
We first observe that the infimum is finite. Indeed, setting $\bar R:=\min\{R,\rho+1\}$, the Lipschitz function
\[
v_0(x):=a_\ell\min\Big\{\frac{(|x|-\rho)^+}{\bar R-\rho},1\Big\}
\]
vanishes in $B_\rho$, is equal to $a_\ell$ outside $B_{\bar R}\subset B_R$, and has finite energy; moreover, if $R=+\infty$, then $d_\ell\circ v_0=0$ outside $B_{\rho+1}$, so that $d_\ell\circ v_0\in L^{1^*}(\R^n)$. Hence $v_0$ is admissible in both cases.

Let now $(v_j)_{j\in\N}$ be a minimising sequence, namely
\begin{equation}\label{min-seq-cap}
\lim_{j\to \infty} \int_{\R^n}\big(W(v_j)+|\nabla v_j|^2\big)\,\mathrm{d}x = \mathrm{Cap}_W(B_\rho,B_R; a_\ell)<+\infty\,.
\end{equation}
Replacing $v_j$ with its truncation \eqref{eq:v-trunc} preserves all the constraints (and, if $R=+\infty$, the condition at infinity, since $d_\ell\circ\tilde v_j\leq d_\ell\circ v_j$) and does not increase the energy. Therefore we may assume that $0\leq v_j\leq a_\ell$ for every $j\in\N$, so that
\begin{equation*}
\sup_{j\in \N}\, \Big(\|v_j\|_{L^\infty(\R^n)}+\|\nabla v_j\|_{L^{2}(\R^n)}\Big)<+\infty\,.
\end{equation*}
Hence $(v_j)$ is bounded in $H^1(B_r)$ for every $r>0$ and, by Rellich's Theorem and a diagonal argument, there exists $\hat v\in H^1_{\rm loc}(\R^n)$ with $0\leq\hat v\leq a_\ell$ such that, up to subsequences,
$v_j\rightharpoonup \hat v$ weakly in $H^1(B_r)$ for every $r>0$, and $v_j\to\hat v$ a.e.\ in $\R^n$. The a.e.\ convergence gives $\hat v= 0$ a.e.\ in $B_\rho$ and, if $R<+\infty$, $\hat v=a_\ell$ a.e.\ in $\R^n\setminus B_R$. Moreover, by Fatou's Lemma, the continuity of $W$, and the weak lower semicontinuity of the Dirichlet energy on every ball $B_r$, letting $r\to+\infty$ we obtain $\nabla\hat v\in L^2(\R^n;\R^n)$ and
\begin{equation}\label{lsc}
\int_{\R^n}(W(\hat v)+|\nabla \hat v|^2)\,\mathrm{d}x\leq \liminf_{j\to\infty} \int_{\R^n}(W(v_j)+|\nabla v_j|^2)\,\mathrm{d}x=\mathrm{Cap}_W(B_\rho,B_R; a_\ell)\,.
\end{equation}
If $R<+\infty$, then $\hat v$ is admissible, and \eqref{lsc} proves the claim.

If $R=+\infty$, it remains to show that $d_\ell \circ \hat v\in L^{1^{*}}(\R^n)$. By Proposition \ref{prop:standard_MM_trick}, $\nabla(d_\ell\circ v_j)\in L^1(\R^n;\R^n)$; since also $d_\ell\circ v_j\in L^{1^*}(\R^n)$, the homogeneous Sobolev Inequality, the chain rule, and \eqref{eq:MM_bound} give
\begin{align*}
\|d_\ell\circ v_j\|_{L^{1^*}(\R^n)}
&\leq
C_n\|\nabla(d_\ell\circ v_j)\|_{L^1(\R^n)}
\leq 2C_n \int_{\R^n} \sqrt{W(v_j)}|\nabla v_j|\,\mathrm{d}x
\\
&\leq
C_n\int_{\R^n}
\bigl(W(v_j)+|\nabla v_j|^2\bigr)\,\mathrm dx\,,
\end{align*}
where $C_n>0$ is a dimensional constant. By \eqref{min-seq-cap} the right-hand side is bounded uniformly in $j$. Since $v_j\to\hat v$ a.e.\ and $d_\ell$ is continuous, Fatou's Lemma
yields
\[
\int_{\R^n}|d_\ell\circ \hat v|^{1^*}\,\mathrm dx
\leq
\liminf_{j\to\infty}
\int_{\R^n}|d_\ell\circ v_j|^{1^*}\,\mathrm dx<+\infty\,.
\]
Thus $\hat v\in\mathcal A(\rho,a_\ell)$, and \eqref{lsc} concludes the proof.
\end{proof}

Below we prove a one-dimensional characterisation of $\mathrm{Cap}_W(B_r,B_R;a_\ell)$.

\begin{lemma}\label{lem:functional_under_trunc}
Let $\ell\in\{1,\ldots,k\}$ and $0<r<R\leq+\infty$. For $R<+\infty$ we set
\begin{equation*}
\mathcal A_{r,R}(a_\ell)
:=
\left\{
g\in H^1(r,R)\colon
g'\geq0\ \text{a.e.},\
g(r)=0,\
g(R)=a_\ell
\right\},
\end{equation*}
while for $R=+\infty$ we set
\begin{multline*}
\mathcal A_{r,\infty}(a_\ell)
:=
\bigg\{
g\in H^1_{\rm loc}(r,+\infty)\colon
g'\geq0\ \text{a.e.},\; g(r)=0,
\\
\int_r^{+\infty} |g'(t)|^2t^{n-1}\,\mathrm dt<+\infty, \quad
\int_r^{+\infty}
\big (d_\ell(g(t))\big)^{1^*}t^{n-1}\,\mathrm dt<+\infty
\bigg\},
\end{multline*}
where the boundary condition $g(r)=0$ is meant pointwise, since $g\in H^1(r,T)$ for every $T>r$. Then the following statements hold:
\begin{enumerate}[label=\normalfont{(\roman*)}]
\item among the minimisers of $\mathrm{Cap}_W(B_r,B_R;a_\ell)$, whose existence is guaranteed by Proposition \ref{rem:cap_pot}, there exists one of the form $u(x)=g(|x|)$, with $g\in\mathcal A_{r,R}(a_\ell)$ taking values in $[0,a_\ell]$;
\item there holds
\begin{equation}\label{eq:minimizers_radial_profile}
\mathrm{Cap}_W(B_r,B_R;a_\ell)
=
n\beta_n
\min_{g\in\mathcal A_{r,R}(a_\ell)}
\int_r^R
\bigl(W(g(t))+|g'(t)|^2\bigr)t^{n-1}\,\mathrm dt\,.
\end{equation}
\end{enumerate}
\end{lemma}

\begin{proof}
Let $u$ be a minimiser for $\mathrm{Cap}_W(B_r,B_R;a_\ell)$, which exists by Proposition \ref{rem:cap_pot}; by truncation, we may assume that $0\leq u\leq a_\ell$.
Define
\[
v:=a_\ell-u,
\qquad
W_\ell(s):=W(a_\ell-s)\,,
\]
and
\[
D_\ell(s)
:=
d_{W_\ell}(0,s)
=
2\left|\int_0^s\sqrt{W(a_\ell-\tau)}\,\mathrm d\tau\right|;
\]
then
\[
0\leq v\leq a_\ell,
\qquad
v=a_\ell\quad\text{a.e.\ in }B_r\,,
\]
moreover
\[
W_\ell(v)=W(u)\,,
\qquad
|\nabla v|=|\nabla u|\,,
\qquad
D_\ell(v)=d_\ell(u)\,.
\]
If $R<+\infty$, then $v=0$ a.e.\ in $\R^n\setminus B_R$, while
if $R=+\infty$, then $D_\ell(v)\in L^{1^*}(\R^n)$.

We now consider the symmetric decreasing rearrangement of $v$. To this end, we first check that this is well-defined and then that it preserves the constraints
of the transformed minimisation problem.

\medskip
\noindent
\emph{Finiteness of the positive superlevel sets.}
If $R<+\infty$, we have
\[
\mathcal L^n(\{v>t\})\leq\mathcal L^n(B_R)<+\infty
\qquad\text{for every }t>0\,,
\]
since $v=0$ a.e.\ outside $B_R$.

Suppose now that $R=+\infty$. Since $D_\ell$ is nondecreasing on $[0,a_\ell]$ and
$W$ vanishes only at finitely many points, we have
\[
D_\ell(t)>0
\qquad\text{for every }t\in(0,a_\ell]\,.
\]
Consequently, for every $t\in(0,a_\ell)$,
\[
D_\ell(v(x))^{1^*}\geq D_\ell(t)^{1^*}
\qquad\text{for a.e.\ }x\in\{v>t\}\,,
\]
and therefore
\[
D_\ell(t)^{1^*}\mathcal L^n(\{v>t\})
\leq
\int_{\R^n}D_\ell(v)^{1^*}\,\mathrm dx
<+\infty\,.
\]
On the other hand, for $t\geq a_\ell$, this superlevel set has measure zero.
Thus, in both cases $R<+\infty$ and $R=+\infty$, every positive
superlevel set of $v$ has finite measure.

\medskip
\noindent
\emph{Definition of the rearrangement and boundedness.}
We may therefore consider the symmetric decreasing rearrangement
$v^*$ of $v$. This is a nonnegative, radially nonincreasing
function such that, for every $t>0$, the set $\{v^*>t\}$ is,
up to a null set, a ball centred at the origin satisfying
\begin{equation}\label{eq:equimeasurability_rearrangement}
\mathcal L^n(\{v^*>t\})
=
\mathcal L^n(\{v>t\})\,.
\end{equation}
In particular, $v$ and $v^*$ are equimeasurable.
Since $v\leq a_\ell$ a.e., \eqref{eq:equimeasurability_rearrangement}
also implies
\[
0\leq v^*\leq a_\ell
\quad\text{a.e.\ in }\R^n\,.
\]

\medskip
\noindent
\emph{Preservation of the constraint in $B_r$.}
Since $v=a_\ell$ a.e.\ in $B_r$, for every $t\in(0,a_\ell)$
we have
\[
\mathcal L^n(\{v>t\})\geq\mathcal L^n(B_r)\,.
\]
Since the set $\{v^*>t\}$ is a ball centred at the origin,  by \eqref{eq:equimeasurability_rearrangement} it contains $B_r$ up to a null set, thus $v^*>t$ a.e. in $B_r$, for every $t\in (0,a_\ell)$. Hence, $v^*\geq a_\ell$
a.e. in $B_r$, which combined with the upper bound on $v^*$
yields $v^*=a_\ell$ a.e. in $B_r$, as claimed.

\medskip
\noindent
\emph{Preservation of the constraint outside $B_R$.}
If $R<+\infty$, then, for every $t>0$,
\[
\mathcal L^n(\{v^*>t\})
=
\mathcal L^n(\{v>t\})
\leq\mathcal L^n(B_R)\,.
\]
Arguing exactly as above we conclude that $v^*=0$ a.e. in $\R^n\setminus B_R.$

If $R=+\infty$, we use the following consequence of
equimeasurability: for every nonnegative Borel function
$F\colon[0,a_\ell]\to[0,+\infty]$ with $F(0)=0$,
\[
\int_{\R^n}F(v^*)\,\mathrm dx
=
\int_{\R^n}F(v)\,\mathrm dx\,.
\]
Applying this identity to $F(s):=D_\ell(s)^{1^*}$ gives
\[
\int_{\R^n}D_\ell(v^*)^{1^*}\,\mathrm dx
=
\int_{\R^n}D_\ell(v)^{1^*}\,\mathrm dx
<+\infty\,,
\]
hence the condition at infinity is preserved as well.

\medskip

For $R<+\infty$ we observe that $v\in H^1(\R^n)$, thus we can appeal to the P\'olya--Szeg\dblacuteaccent{o} Inequality \cite{Polya-Szego} to deduce that
\begin{equation*}
\int_{\R^n}|\nabla v^*|^2\,\mathrm dx
\leq
\int_{\R^n}|\nabla v|^2\,\mathrm dx\,.
\end{equation*}
We now justify the use of the P\'olya--Szeg\dblacuteaccent{o} Inequality when
$R=+\infty$, since in this case $v$ need not belong to
$L^2(\R^n)$. To this end, for $0<\eta<a_\ell$, define
\[
v_\eta:=(v-\eta)_+\,.
\]
Since every positive superlevel set of $v$ has finite measure
and $0\leq v\leq a_\ell$, we have
\[
\int_{\R^n}|v_\eta|^2\,\mathrm dx
\leq
a_\ell^2\mathcal L^n(\{v>\eta\})
<+\infty\,.
\]
Moreover,
\[
\nabla v_\eta
=
\chi_{\{v>\eta\}}\nabla v
\qquad\text{a.e.\ in }\R^n\,,
\]
so that
\[
\int_{\R^n}|\nabla v_\eta|^2\,\mathrm dx
\leq
\int_{\R^n}|\nabla v|^2\,\mathrm dx\,.
\]
Consequently, $v_\eta\in H^1(\R^n)$, and the standard
P\'olya--Szeg\dblacuteaccent{o} inequality applies to it leading to
\begin{equation}\label{eq:PS-v_eta}
\int_{\R^n}|\nabla(v_\eta)^*|^2\,\mathrm dx
\leq
\int_{\R^n}|\nabla v_\eta|^2\,\mathrm dx
\leq
\int_{\R^n}|\nabla v|^2\,\mathrm dx\,.
\end{equation}
Clearly, rearrangement commutes with this truncation\ie $(v_\eta)^*=(v^*-\eta)_+$
a.e.\ in $\R^n$. Since moreover,
\[
0\leq v^*-(v_\eta)^*\leq\eta
\qquad\text{a.e.\ in }\R^n,
\]
we have
\[
(v_\eta)^*\to v^*
\quad\text{strongly in }L^2(B_s)
\quad\text{for every }s>0\,
\]
as $\eta\downarrow0$. Thus, in view of \eqref{eq:PS-v_eta} for every fixed $s>0$, the sequence $(v_\eta)^*$ is
bounded in $H^1(B_s)$. Therefore, weak compactness and the strong
$L^2(B_s)$-convergence imply that $v^*\in H^1(B_s)$.
By weak lower semicontinuity and \eqref{eq:PS-v_eta},
\[
\int_{B_s}|\nabla v^*|^2\,\mathrm dx
\leq
\liminf_{\eta\downarrow0}
\int_{B_s}|\nabla(v_\eta)^*|^2\,\mathrm dx
\leq
\int_{\R^n}|\nabla v|^2\,\mathrm dx\,.
\]
Since $s>0$ is arbitrary, we have
$v^*\in H^1_{\mathrm{loc}}(\R^n)$.
Letting $s\to+\infty$, we obtain
\[
\int_{\R^n}|\nabla v^*|^2\,\mathrm dx
\leq
\int_{\R^n}|\nabla v|^2\,\mathrm dx\,,
\]
as claimed.

Since moreover $W_\ell$ is nonnegative and continuous, with $W_\ell(0)=0$,
equimeasurability also gives
\begin{equation*}
\int_{\R^n}W_\ell(v^*)\,\mathrm dx
=
\int_{\R^n}W_\ell(v)\,\mathrm dx\,.
\end{equation*}
Consequently, the function
\[
u^*:=a_\ell-v^*
\]
is admissible for $\mathrm{Cap}_W(B_r,B_R;a_\ell)$ with energy
no greater than that of $u$; hence $u^*$ is a minimiser.

Now set
\[
v^*(x)=f(|x|),
\qquad
g(t):=a_\ell-f(t)\,.
\]
The function $f$ is nonincreasing, so $g$ is nondecreasing.
The boundary conditions, the gradient bound, and the condition at
infinity established above show that
$g\in\mathcal A_{r,R}(a_\ell)$.
Moreover, using polar coordinates, we obtain
\[
\mathrm{Cap}_W(B_r,B_R;a_\ell)
=
n\beta_n
\int_r^R
\bigl(W(g(t))+|g'(t)|^2\bigr)t^{n-1}\,\mathrm dt\,.
\]
Conversely, let $g\in\mathcal A_{r,R}(a_\ell)$.
If $R<+\infty$, define
\[
u_g(x):=
\begin{cases}
0\,,& |x|\leq r\,,\\
g(|x|)\,,& r<|x|<R\,,\\
a_\ell\,,& |x|\geq R\,.
\end{cases}
\]
If $R=+\infty$, define
\[
u_g(x):=
\begin{cases}
0\,,& |x|\leq r\,,\\
g(|x|)\,,& |x|>r\,.
\end{cases}
\]
In both cases, the defining conditions on $g$ imply that $u_g$
is admissible for $\mathrm{Cap}_W(B_r,B_R;a_\ell)$.
Furthermore,
\[
\int_{\R^n}
\bigl(W(u_g)+|\nabla u_g|^2\bigr)\,\mathrm dx
=
n\beta_n
\int_r^R
\bigl(W(g(t))+|g'(t)|^2\bigr)t^{n-1}\,\mathrm dt\,;
\]
this identity remains valid if the potential-energy integral is
infinite, since both integrands are nonnegative.
This proves \eqref{eq:minimizers_radial_profile} and hence the claim.
\end{proof}

\begin{remark}[Existence of a minimising radial profile]
\label{rem:existence_radial_profile}
\normalfont
In view of Lemma \ref{lem:functional_under_trunc}, for every $\rho>0$ and every $\ell\in\{1,\ldots,k\}$, there exists
a profile $g_{\rho,\ell}\in\mathcal A_{\rho,\infty}(a_\ell)$ such that
\begin{equation}\label{eq:whole_space_minimizing_profile}
\varphi(\rho,a_\ell)
=
n\beta_n\int_\rho^\infty
\bigl(W(g_{\rho,\ell}(t))+|g_{\rho,\ell}'(t)|^2\bigr)
t^{n-1}\,\mathrm dt\,.
\end{equation}
The profile can be represented by a continuous, nondecreasing
function on $[\rho,\infty)$ satisfying
\begin{equation}\label{eq:profile_prop}
g_{\rho,\ell}(\rho)=0\,,
\qquad
0\leq g_{\rho,\ell}\leq a_\ell\,,
\qquad
\lim_{t\to+\infty}g_{\rho,\ell}(t)=a_\ell\,.
\end{equation}
Indeed, the first two properties in \eqref{eq:profile_prop} are clear from Lemma \ref{lem:functional_under_trunc}, while for the third one we can argue as follows. By the monotonicity and boundedness of $g_{\rho,\ell}$, we observe that
\[
L:=\lim_{t\to+\infty}g_{\rho,\ell}(t)
\]
exists in $[0,a_\ell]$. If $L<a_\ell$, then
\[
d_\ell(g_{\rho,\ell}(t))\geq d_\ell(L)>0
\quad\text{for every }t\geq\rho\,,
\]
contradicting
\[
\int_\rho^\infty
[d_\ell(g_{\rho,\ell}(t))]^{1^*}t^{n-1}\,\mathrm dt<+\infty\,.
\]
Hence, $L=a_\ell$.
\end{remark}

Let $\ell\in \{1,\ldots, k\}$; the next proposition shows that the map $\rho\mapsto \varphi(\rho,a_\ell)$
is continuous.

\begin{proposition}\label{prop:cont_cap}
Let $\ell\in\{1,\ldots,k\}$ and let $\varphi(\cdot,a_\ell)$ be as in \eqref{def:phi}. Then, for every $0<\rho_1<\rho_2$, there holds
\begin{equation}\label{eq:rho_cont_of_cap}
\varphi(\rho_1,a_\ell)\leq \varphi(\rho_2,a_\ell)\leq \Big(\frac{\rho_2}{\rho_1}\Big)^n\varphi(\rho_1,a_\ell)\,.
\end{equation}
In particular, the map $\rho\mapsto\varphi(\rho,a_\ell)$ is nondecreasing and continuous on $(0,+\infty)$.
\end{proposition}
\begin{proof}
The leftmost inequality in \eqref{eq:rho_cont_of_cap} follows from the inclusion $\mathcal A(\rho_2,a_\ell)\subset\mathcal A(\rho_1,a_\ell)$, cf.\ \eqref{eq:admiss_competitors_n_geq_3}.

The rightmost inequality can be obtained by the following elementary scaling argument. By Proposition \ref{rem:cap_pot}, there exists a minimiser $v_1$ of the problem defining $\varphi(\rho_1,a_\ell)$; set
\[
v_2(x):=v_1\Big(\frac{\rho_1}{\rho_2} x\Big)\,,\qquad x\in\R^n\,.
\]
Then $v_2\in H^1_{\rm loc}(\R^n)$ and $v_2=0$ a.e.\ in $B_{\rho_2}$. Moreover, the change of variables $x=\frac{\rho_2}{\rho_1} y$ gives
\[
\int_{\R^n}|\nabla v_2|^2\,\mathrm dx=\Big(\frac{\rho_2}{\rho_1}\Big)^{n-2}\int_{\R^n}|\nabla v_1|^2\,\mathrm dy\,,\qquad
\int_{\R^n}(d_\ell\circ v_2)^{1^*}\,\mathrm dx=\Big(\frac{\rho_2}{\rho_1}\Big)^{n}\int_{\R^n}(d_\ell\circ v_1)^{1^*}\,\mathrm dy\,,
\]
so that $v_2\in\mathcal A(\rho_2,a_\ell)$. Hence, using the same change of variables and $\rho_2/\rho_1>1$, we get
\begin{align*}
\varphi(\rho_2,a_\ell)&\leq \int_{\R^n}\big(W(v_2)+|\nabla  v_2|^2\big)\,\mathrm{d}x
=\Big(\frac{\rho_2}{\rho_1}\Big)^n\int_{\R^n} W(v_1)\,\mathrm{d}y+\Big(\frac{\rho_2}{\rho_1}\Big)^{n-2}\int_{\R^n}|\nabla v_1|^2\,\mathrm{d}y\\
&\leq\Big(\frac{\rho_2}{\rho_1}\Big)^n\int_{\R^n}\big(W(v_1)+|\nabla  v_1|^2\big) \,\mathrm{d}y=\Big(\frac{\rho_2}{\rho_1}\Big)^n\varphi(\rho_1,a_\ell)\,,
\end{align*}
which proves \eqref{eq:rho_cont_of_cap}.

Finally, fix $\rho>0$ and recall that $\varphi(\rho,a_\ell)<+\infty$ by Proposition \ref{rem:cap_pot}. Applying \eqref{eq:rho_cont_of_cap} with $(\rho_1,\rho_2)=(\rho,\rho')$ for $\rho'>\rho$, and with $(\rho_1,\rho_2)=(\rho',\rho)$ for $\rho'<\rho$, we obtain
\begin{gather*}
\varphi(\rho,a_\ell)\leq\varphi(\rho',a_\ell)\leq\Big(\frac{\rho'}{\rho}\Big)^n\varphi(\rho,a_\ell)\quad\text{if }\rho'>\rho\,,\\
\Big(\frac{\rho'}{\rho}\Big)^n\varphi(\rho,a_\ell)\leq\varphi(\rho',a_\ell)\leq\varphi(\rho,a_\ell)\quad\text{if }\rho'<\rho\,.
\end{gather*}
Letting $\rho'\to\rho$ gives the continuity of $\varphi(\cdot,a_\ell)$ at $\rho$.
\end{proof}

Let $\varphi$ be as in \eqref{def:phi} and define the following two auxiliary functions
\begin{equation}\label{def:maxcap_r_a}
\varphi^-(\rho):=\min_{\ell\in\{1,\dots,k\}}\varphi(\rho,a_\ell)\,, \qquad \varphi^+(\rho):=\max_{\ell\in\{1,\dots,k\}}\varphi(\rho,a_\ell)\,.
\end{equation}
Appealing to Lemma \ref{lem:functional_under_trunc},  we now establish a lower and an upper bound on $\varphi^\pm$.
These estimates show that the $W$-capacity of a ball of radius $\rho$ in $\R^n$ is comparable to $\rho^{n-1}$ for large radii. Together with its boundedness for
bounded radii, they will yield the equivalence of the moment
conditions that will be discussed in Remark~\ref{rem:why_this_rho_scaling_enough}.
\begin{proposition}\label{cap_scaling}
Let $\varphi^\pm$ be as in \eqref{def:maxcap_r_a}. Then, the following bounds hold true:
\begin{enumerate}[label=(\roman*)]
\item
There exists $c_0:=c_0(n,W)>0$ such that
\begin{equation} \label{eq:capacity_scaling_estimate}
\varphi^-(\rho)\geq c_0\rho^{n-1} \quad \text{for every }\rho>0\,.
\end{equation}
\item There exists $c_1:=c_1(n,W)>0$ such that
\begin{equation} \label{eq:capacity_scaling_estimate-ii}
\varphi^+(\rho)\leq c_1 \rho^{n-1}\, \quad \text{for every }\rho\geq 1\,.
\end{equation}

\end{enumerate}
\end{proposition}
\begin{proof}
We first prove \eqref{eq:capacity_scaling_estimate}.
Fix $\ell\in\{1,\ldots,k\}$, $\rho>0$, and
$g\in\mathcal A_{\rho,\infty}(a_\ell)$.
As in Remark \ref{rem:existence_radial_profile}, $g$ is nondecreasing, and it also satisfies
\[
g(\rho)=0\,,
\qquad
0\leq g\leq a_\ell\,,
\qquad
\lim_{t\to+\infty}g(t)=a_\ell\,.
\]

For every $T>\rho$, the Modica--Mortola trick and the
chain rule give
\begin{align*}
\int_\rho^T
\bigl(W(g(t))+|g'(t)|^2\bigr)t^{n-1}\,\mathrm dt
&\geq
\int_\rho^T
|(d_\ell\circ g)'(t)|t^{n-1}\,\mathrm dt\\
&\geq
\rho^{n-1}
\int_\rho^T|(d_\ell\circ g)'(t)|\,\mathrm dt\\
&\geq
\rho^{n-1}
\left|d_\ell(g(T))-d_\ell(g(\rho))\right|\,.
\end{align*}
Since
\[
d_\ell(g(\rho))=d_\ell(0)=\sigma_{0\ell}\,,
\qquad
d_\ell(g(T))\rightarrow 0
\quad\text{as }T\to+\infty\,,
\]
we obtain
\[
\int_\rho^\infty
\bigl(W(g(t))+|g'(t)|^2\bigr)t^{n-1}\,\mathrm dt
\geq
\sigma_{0\ell}\rho^{n-1}.
\]
Taking the infimum over
$g\in\mathcal A_{\rho,\infty}(a_\ell)$ and using
Lemma~\ref{lem:functional_under_trunc}, we conclude that
\[
\varphi(\rho,a_\ell)
\geq
n\beta_n\sigma_{0\ell}\rho^{n-1},
\]
thus \eqref{eq:capacity_scaling_estimate} holds with
\begin{equation}\label{eq:c_0_optimal}
c_0:=
n\beta_n\min_{1\leq\ell\leq k}\sigma_{0\ell}>0\,.
\end{equation}
We now prove \eqref{eq:capacity_scaling_estimate-ii}.
Fix $\ell\in\{1,\ldots,k\}$ and $\rho>0$, and define
\[
\widetilde g_\ell(t):=
\begin{cases}
a_\ell(t-\rho),&\rho\leq t\leq\rho+1\,,\\
a_\ell,&t>\rho+1\,,
\end{cases}
\]
clearly
$\widetilde g_\ell\in\mathcal A_{\rho,\infty}(a_\ell)$.
In particular, its gradient and
$d_\ell\circ\widetilde g_\ell$ vanish for $t>\rho+1$,
and its energy is finite. Let us set
\[
K_\ell:=\max_{s\in[0,a_\ell]}W(s)+a_\ell^2\,,
\]
then, by Lemma~\ref{lem:functional_under_trunc},
\begin{align*}
\varphi(\rho,a_\ell)
&\leq
n\beta_n\int_\rho^{\rho+1}
\bigl(W(\widetilde g_\ell(t))
      +|\widetilde g_\ell'(t)|^2\bigr)
t^{n-1}\,\mathrm dt\\
&\leq
n\beta_n K_\ell
\int_\rho^{\rho+1}t^{n-1}\,\mathrm dt\\
&\leq
n\beta_n K_\ell(\rho+1)^{n-1}\,.
\end{align*}
For $\rho\geq1$, this implies
\[
\varphi(\rho,a_\ell)
\leq
n\beta_n2^{n-1}K_\ell\rho^{n-1}\,.
\]
Taking the maximum over $\ell\in\{1,\ldots,k\}$ proves
\eqref{eq:capacity_scaling_estimate-ii}, with
\[
c_1:=
n\beta_n2^{n-1}
\max_{1\leq\ell\leq k}K_\ell\,.
\]
\end{proof}
\begin{remark}\label{rem:why_this_rho_scaling_enough}
\normalfont
Under \ref{H1}--\ref{H2}, Proposition~\ref{cap_scaling} implies that the moment
condition \eqref{eq:sharp-mc} is equivalent to
\begin{equation}\label{e:moment-on-cap}
\mathbb E\bigg[
\sum_{x_i\in Q}\varphi(\rho_i,a_\ell)
\,\bigg|\,\mathscr T
\bigg]
<+\infty
\qquad\mathbb P\text{-a.s.},
\end{equation}
for every $\ell\in\{1,\ldots,k\}$.
%
Indeed, Proposition~\ref{cap_scaling}(i) gives
\[
c_0\rho^{n-1}\leq\varphi(\rho,a_\ell)
\quad
\text{for every }\rho>0\,;
\]
consequently, by monotonicity of conditional expectations,
\[
c_0\,
\mathbb E\bigg[
\sum_{x_i\in Q}\rho_i^{n-1}
\,\bigg|\,\mathscr T
\bigg]
\leq
\mathbb E\bigg[
\sum_{x_i\in Q}\varphi(\rho_i,a_\ell)
\,\bigg|\,\mathscr T
\bigg].
\]
Thus \eqref{e:moment-on-cap} implies \eqref{eq:sharp-mc}.

Conversely, by monotonicity of $\varphi$ in its first argument we have
\[
\varphi^+(\rho)\leq\varphi^+(1)
\qquad\text{for }0<\rho\leq1\,.
\]
Combining this bound with
Proposition~\ref{cap_scaling}(ii), we obtain the global estimate
\[
\varphi^+(\rho)
\leq
\varphi^+(1)+c_1\rho^{n-1}
\quad\text{for every }\rho>0\,.
\]
Therefore, Lemma~\ref{lem:repres_cond} yields, for
$\mathbb P$-a.e.\ $\omega\in\Omega$,
\begin{align*}
\mathbb E\bigg[
\sum_{x_i\in Q}\varphi^+(\rho_i)
\,\bigg|\,\mathscr T
\bigg](\omega)
&=
\int_{\R^+}\varphi^+(\rho)\,
\mathrm d\xi^\omega(\rho)\\
&\leq
\varphi^+(1)\xi^\omega(\R^+)
+
c_1\int_{\R^+}\rho^{n-1}\,
\mathrm d\xi^\omega(\rho)\\
&=
\varphi^+(1)\xi^\omega(\R^+)
+
c_1\,
\mathbb E\bigg[
\sum_{x_i\in Q}\rho_i^{n-1}
\,\bigg|\,\mathscr T
\bigg](\omega)
<+\infty\,.
\end{align*}
Here we have used that $\xi^\omega$ is a finite measure almost
surely and that \eqref{eq:sharp-mc} holds.
By definition of $\varphi^+$, this proves
\eqref{e:moment-on-cap} for every $\ell\in\{1,\ldots,k\}$.
\end{remark}
For later use we also prove the following convergence result.

\begin{proposition}\label{prop:conv_capacity}
Let $\ell\in \{1,\dots,k\}$, then for every $\rho>0$ we have
\begin{equation}\label{eq:conv_capacity}
\lim_{R\to +\infty}\mathrm{Cap}_{W}(B_\rho,B_R;a_\ell)=\mathrm{Cap}_W(B_\rho,\R^n;a_\ell)=\varphi(\rho, a_\ell)\,.
\end{equation}
\end{proposition}
\begin{proof}
Fix $\rho>0$ and $\ell\in\{1,\ldots,k\}$.
By truncation, the minimisation defining
$\mathrm{Cap}_W(B_\rho,B_R;a_\ell)$ may be restricted to
competitors taking values in $[0,a_\ell]$.
Every such competitor is also admissible for
$\mathrm{Cap}_W(B_\rho,\R^n;a_\ell)$, since
$d_\ell\circ v$ is bounded and vanishes outside $B_R$.
Consequently,
\begin{equation*}
\varphi(\rho,a_\ell)
\leq
\mathrm{Cap}_W(B_\rho,B_R;a_\ell)
\quad\text{for every }R>\rho\,,
\end{equation*}
thus
\begin{equation}\label{eq:lim_cap_B_R_lower_bound}
\varphi(\rho,a_\ell)
\leq
\lim_{R\to +\infty}\mathrm{Cap}_W(B_\rho,B_R;a_\ell)\,,
\end{equation}
where we used that, by inclusion of the admissible classes of competitors, the relative
capacity is nonincreasing as a function of $R$,
thus its limit as $R\to+\infty$ exists. Therefore, it remains to prove
the reverse inequality.

Let $g:=g_{\rho,\ell}$ be a minimising profile as in
Remark~\ref{rem:existence_radial_profile}. If $g(T_0)=a_\ell$ for some $T_0>\rho$, by monotonicity
$g(t)=a_\ell$ for every $t\geq T_0$.
The corresponding radial function is then admissible for
$\mathrm{Cap}_W(B_\rho,B_R;a_\ell)$ for every $R\geq T_0$,
and the conclusion follows immediately from
\eqref{eq:lim_cap_B_R_lower_bound}.
We may therefore assume that $g(T)<a_\ell$ for every $T>\rho$; for such values of $T$ set
\[
b_T:=g(T)\,,
\quad
A_T:=a_\ell - b_T>0\,.
\]
We now construct an increasing transition from $b_T$ to $a_\ell$
on an interval with length at most $T$.
To this end, set
\[
\lambda_T:=\frac{A_T^2}{T^2}>0
\]
and define
\[
F_T(z):=
\int_{b_T}^{z}
\frac{\mathrm d\tau}{\sqrt{W(\tau)+\lambda_T}}\,,
\quad z\in[b_T,a_\ell]\,.
\]
Since $W$ is continuous and $\lambda_T>0$, the function $F_T$
is continuously differentiable with strictly positive derivative.
It therefore has a continuously differentiable inverse
\[
h_T:=F_T^{-1}\colon[0,L_T]\to[b_T,a_\ell]\,,
\qquad L_T:=F_T(a_\ell)\,.
\]
By construction, $h_T(0)=b_T$, $h_T(L_T)=a_\ell$ and $h_T$ satisfies the following ODE
\[
h_T'(s)=\sqrt{W(h_T(s))+\lambda_T} \quad\ \text{for every }s\in(0,L_T)\,.
\]
We notice, moreover, that in view of the nonnegativity of $W$, we have
\[
0<L_T
=
\int_{b_T}^{a_\ell}
\frac{\mathrm d\tau}{\sqrt{W(\tau)+\lambda_T}}
<
\frac{a_\ell-b_T}{\sqrt{\lambda_T}}
=
T\,.
\]
We now estimate the energy of this transition; by changing variables
$z=h_T(s)$ we get:
\begin{align}
\int_0^{L_T}
\bigl(W(h_T(s))+|h_T'(s)|^2\bigr)\,\mathrm ds
&=
\int_{b_T}^{a_\ell}
\frac{2W(z)+\lambda_T}{\sqrt{W(z)+\lambda_T}}\,
\mathrm dz
\nonumber\\
&\leq
2\int_{b_T}^{a_\ell}\sqrt{W(z)+\lambda_T}\,\mathrm dz
\nonumber\\
&\leq
2\int_{b_T}^{a_\ell}\sqrt{W(z)}\,\mathrm dz
+2A_T\sqrt{\lambda_T}
\nonumber\\
&=
d_\ell(b_T)+\frac{2A_T^2}{T}.
\label{eq:regularized_transition_energy}
\end{align}
Define now the one-dimensional profile $\widehat g_T$ on $[\rho,2T]$ by
\[
\widehat g_T(t):=
\begin{cases}
g(t)\,,&\rho\leq t\leq T\,,\\
h_T(t-T),&T<t<T+L_T,\\
a_\ell,&T+L_T\leq t\leq2T.
\end{cases}
\]
We notice that $\widehat g_T\in H^1(\rho,2T)$ with
$\widehat g_T(\rho)=0$, and $\widehat g_T(2T)=a_\ell$;
thus $\widehat g_T\in\mathcal A_{\rho,2T}(a_\ell).$
By Lemma~\ref{lem:functional_under_trunc},
\eqref{eq:whole_space_minimizing_profile}, and
\eqref{eq:regularized_transition_energy},
\begin{align}\nonumber
\mathrm{Cap}_W(B_\rho,B_{2T};a_\ell)
&\leq
n\beta_n
\int_\rho^{2T}
\bigl(W(\widehat g_T(t))
      +|\widehat g_T'(t)|^2\bigr)t^{n-1}\,\mathrm dt\\\nonumber
&\leq
\varphi(\rho,a_\ell)
+
n\beta_n(2T)^{n-1}
\int_0^{L_T}
\bigl(W(h_T(s))+|h_T'(s)|^2\bigr)\,\mathrm ds\\\label{eq:en_est_T-coeff}
&\leq
\varphi(\rho,a_\ell)
+
n\beta_n2^{n-1}
\left(
T^{n-1}d_\ell(b_T)
+
2T^{n-2}A_T^2
\right).
\end{align}
Therefore, to conclude it is enough to show that
\begin{equation}\label{eq:tail_estimates_capacity_exhaustion}
T^{n-1}d_\ell(b_T)\rightarrow0\,,
\quad
T^{n-2}A_T^2\rightarrow0
\quad\text{as }T\to+\infty\,.
\end{equation}
To prove the first convergence, let $q:=d_\ell\circ g$.
Then $q$ is nonnegative and nonincreasing, and
$q(t)\to0$ as $t\to+\infty$.
The chain rule and the Modica--Mortola trick yield
\[
|q'(t)|
=
2\sqrt{W(g(t))}\,g'(t)
\leq
W(g(t))+|g'(t)|^2
\quad\text{for a.e.\ }t>\rho\,,
\]
consequently,
\begin{align*}
T^{n-1}d_\ell(b_T)
&=
T^{n-1}\int_T^\infty |q'(t)|\,\mathrm dt\\
&\leq
\int_T^\infty |q'(t)|t^{n-1}\,\mathrm dt\\
&\leq
\int_T^\infty
\bigl(W(g(t))+|g'(t)|^2\bigr)t^{n-1}\,\mathrm dt
\longrightarrow0\,,
\end{align*}
as $T \to +\infty$.
To establish the second convergence in \eqref{eq:tail_estimates_capacity_exhaustion}, if $n=2$, it suffices to observe that
$A_T\to0$. If $n>2$, monotonicity and the limit of $g$ at
infinity allow to rewrite
\[
A_T=a_\ell -b_T=\int_T^\infty g'(t)\,\mathrm dt\,.
\]
By the Cauchy--Schwarz Inequality we get
\begin{align*}
A_T^2
&\leq
\left(\int_T^\infty |g'(t)|^2t^{n-1}\,\mathrm dt\right)
\left(\int_T^\infty t^{1-n}\,\mathrm dt\right)\\
&=
\frac{T^{2-n}}{n-2}
\int_T^\infty |g'(t)|^2t^{n-1}\,\mathrm dt\,,
\end{align*}
which proves the second convergence in
\eqref{eq:tail_estimates_capacity_exhaustion}.
Finally, gathering \eqref{eq:en_est_T-coeff} and \eqref{eq:tail_estimates_capacity_exhaustion} yields
\[
\limsup_{T\to+\infty}
\mathrm{Cap}_W(B_\rho,B_{2T};a_\ell)
\leq
\varphi(\rho,a_\ell)\,,
\]
and therefore
\eqref{eq:conv_capacity}.
\end{proof}
\begin{remark}[Sharp behaviour of $\varphi$ for large radii]\label{rem:sharp_capacity_asymptotics}
\normalfont
Let
\[\mathrm {Cap}_1(B_\rho):=\mathcal H^{n-1}(\partial B_\rho)=n\beta_n\rho^{n-1}\] denote the $1$-capacity of the ball $B_\rho$ (cf.\ \cite{Focardi-Gelli}). The proof of Proposition~\ref{cap_scaling}(i) shows that
\begin{equation}\label{eq:sharp_lower_bound_capacity}
\varphi(\rho,a_\ell)\geq\sigma_{0\ell}\,\mathrm {Cap}_1(B_\rho)\quad\text{for every }\rho>0\text{ and }\ell\in\{1,\dots,k\}\,,
\end{equation}
where we recall that $\sigma_{0\ell}=d_\ell(0)$. This bound is asymptotically sharp, namely
\begin{equation}\label{eq:sharp_asymptotics_capacity}
\lim_{\rho\to+\infty}\frac{\varphi(\rho,a_\ell)}{\sigma_{0\ell}\,\mathrm {Cap}_1(B_\rho)}=1\quad\text{for every }\ell\in\{1,\dots,k\}\,.
\end{equation}
Indeed, for $T>0$ let $h_T\colon[0,L_T]\to[0,a_\ell]$ be the transition constructed in the proof of Proposition~\ref{prop:conv_capacity}, with $b_T$ replaced by $0$ (so that $A_T=a_\ell$ and $\lambda_T=a_\ell^2/T^2$). Then, \[h_T(0)=0\,, \quad h_T(L_T)=a_\ell\,, \quad L_T< T\,,\]
and, by \eqref{eq:regularized_transition_energy},
\[
\int_0^{L_T}\bigl(W(h_T(s))+|h_T'(s)|^2\bigr)\,\mathrm ds\leq\sigma_{0\ell}+\frac{2a_\ell^2}{T}\,.
\]
For $\rho>0$, the function \[
g(t):=\begin{cases}
h_T(t-\rho)& \text{for } t\in[\rho,\rho+L_T]\cr
a_\ell& \text{for }t>\rho+L_T
\end{cases}
\]
belongs to $\mathcal A_{\rho,\infty}(a_\ell)$, since $d_\ell\circ g$ vanishes on $(\rho+L_T,+\infty)$. Hence, by Lemma~\ref{lem:functional_under_trunc},
\[
\varphi(\rho,a_\ell)\leq n\beta_n(\rho+T)^{n-1}\Big(\sigma_{0\ell}+\frac{2a_\ell^2}{T}\Big)\,.
\]
Dividing by $\sigma_{0\ell}\,\mathrm {Cap}_1(B_\rho)$, letting first $\rho\to+\infty$ and then $T\to+\infty$, and recalling \eqref{eq:sharp_lower_bound_capacity}, we obtain \eqref{eq:sharp_asymptotics_capacity}.

In other words, for large radii the $W$-capacity of a ball behaves like the surface tension $\sigma_{0\ell}$ times the area of the minimal surface enclosing it, in agreement with the fact that the Modica--Mortola energy is a diffuse approximation of the perimeter. In particular, the optimal value of the constant $c_0$ in \eqref{eq:capacity_scaling_estimate} is actually the one of \eqref{eq:c_0_optimal}.
\end{remark}
\section{Probabilistic building blocks}
\label{sec: probabilistic_building_blocks}

The probabilistic ingredients presented here concern the asymptotic
random geometry of the droplets. The sets of indices we use are those
introduced in \cite[Section 4.1]{Fra_Mat_Cat}, which avoid the covering
argument of \cite[Lemma 4.2]{Giunti-Hofer-Velasquez} (see also
\cite[Lemma 5.1]{Sca_Zem_Zep}). Since both the critical scaling and the
assumptions on the random configuration differ from those in
\cite{Fra_Mat_Cat} (in particular, we do not assume ergodicity), we
provide the details, following in part the exposition in
\cite[Section 4]{Fra_Mat_Cat}.

Throughout this section, we assume that $N$ satisfies
\ref{H1}--\ref{H4}. In particular,
\[
\xi^\omega(\R^+)<+\infty\,,
\qquad
\int_{\R^+}\rho^{n-1}\,\mathrm d\xi^\omega(\rho)<+\infty
\]
for $\mathbb P$-a.e.\ $\omega\in\Omega$.
We omit the dependence on $\omega$ from the points, marks, and
index sets whenever this causes no ambiguity.

\subsection{Auxiliary sets of indices}
\label{subsec:indices}

In this subsection we split the droplets with centres in a given open set into \emph{good} droplets, which are well-separated, have bounded radii, and are not too close to the boundary, and the remaining ones. The good droplets will carry the capacitary contribution in the limit, while the remaining ones will be shown to be asymptotically negligible in Section \ref{sec:capacity_in_good_and_bad}.

Given $\delta>0$, and recalling
\eqref{eq:random_index_sets} and the definition of the
$\delta$-thinned process in Subsection \ref{sec:thinning}, we set
\begin{equation*}
\mathcal I_{\eps,\delta}(V)
:=
\mathcal I_\delta\cap\mathcal I_\eps(V)
\end{equation*}
for every open Lipschitz set $V\subset U$.

For the proof of Theorem~\ref{main_thm}, it will be convenient
to distinguish several classes of droplets.
For $L\in\N$, define the set of \emph{good indices} by
\begin{equation}\label{eq:M_good_centers}
\mathcal G_{\eps,L}(V)
:=
\left\{
i\in\mathcal I_{\eps,2/L}(V):
0<\rho_i\leq L,\
\operatorname{dist}(\eps x_i,\partial V)>\frac{\eps}{L}
\right\}.
\end{equation}
The corresponding droplets will be called \emph{good droplets}.

By definition, the balls
\[
\left\{
B_{\eps/L}(\eps x_i):
i\in\mathcal G_{\eps,L}(V)
\right\}
\]
are pairwise disjoint and contained in $V$.
Moreover, since
$\alpha_\eps\ll \eps$, for every fixed $L$ and all
sufficiently small $\eps$,
\begin{equation*}
B_{\alpha_\eps(\rho_i+1)}(\eps x_i)
\subset
B_{\eps/L}(\eps x_i)
\quad
\text{for every }i\in\mathcal G_{\eps,L}(V).
\end{equation*}
Indeed, it suffices to require
\[
\alpha_\eps(L+1)<\frac{\eps}{L}.
\]
We also define the set of \emph{non-good indices} by
\begin{equation}\label{eq:not_good_indices}
\mathcal{NG}_{\eps,L}(V)
:=
\mathcal I_\eps(V)\setminus\mathcal G_{\eps,L}(V)\,.
\end{equation}
For the construction of a recovery sequence, we further introduce
the set of \emph{very good indices}:
\begin{equation}\label{def:very_good_indices}
\begin{split}
\mathcal{VG}_{\eps,L}(V)
:=
\bigg\{
i\in\mathcal G_{\eps,L}(V):\
B_{\eps/L}(\eps x_i)
\cap B_{\alpha_\eps(\rho_j+1)}(\eps x_j)
=\emptyset\
\text{for every }j\in\mathcal I_\eps(V),\ j\neq i
\bigg\}.
\end{split}
\end{equation}
Thus, the ball of radius $\eps/L$ concentric to a very good droplet does not intersect any other enlarged droplet with centre
in $V$.

Finally, define the \emph{remaining indices} by
\begin{equation}\label{def:not_very_good_indices}
\mathcal R_{\eps,L}(V)
:=
\mathcal I_\eps(V)\setminus\mathcal{VG}_{\eps,L}(V)\,.
\end{equation}
The definitions imply that
\begin{equation}\label{eq:remaining_indices_decomposition}
\mathcal R_{\eps,L}(V)=
\mathcal{NG}_{\eps,L}(V)
\cup
\bigl(
\mathcal G_{\eps,L}(V)\setminus
\mathcal{VG}_{\eps,L}(V)
\bigr)\,
\end{equation}
and
\[
\bigg(
\bigcup_{i\in\mathcal{VG}_{\eps,L}(V)}
B_{\eps/L}(\eps x_i)
\bigg)
\cap
\bigg(
\bigcup_{j\in\mathcal R_{\eps,L}(V)}
B_{\alpha_\eps(\rho_j+1)}(\eps x_j)
\bigg)
=\emptyset\,,
\]
where we note that the union in \eqref{eq:remaining_indices_decomposition} is
disjoint.

In the corresponding sets of indices, we omit the argument $V$ whenever $V=U$.

\subsection{Capacitary contributions in different sets of droplets}
\label{sec:capacity_in_good_and_bad}

We now establish the estimates on the different classes of
droplets introduced in Section \ref{subsec:indices}. Lemma \ref{lem_recovering_capacity} shows that the cardinality of the droplets with large radii, the total volume of the droplets, and the remaining droplets (both in number and with respect to the weight $\rho_i^{n-1}$) are asymptotically negligible; in Remark \ref{rem:limit_theorems_for_subsets} these estimates are then transferred to the capacitary contributions and to the ergodic limits restricted to the good droplets.

\begin{lemma}\label{lem_recovering_capacity}
There exists $\Omega_*\in\mathscr F$, with
$\mathbb P(\Omega_*)=1$, such that the following statements hold
for every $\omega\in\Omega_*$.

\begin{enumerate}[label={(\roman*)}]
\item
For every $m\in\N_0$,
\begin{equation}\label{eq:mark_tail_ergodic_limit}
\lim_{\eps\downarrow0}
\eps^n\sum_{i\in\mathcal I_\eps(U)}
\chi_{(m,\infty)}(\rho_i)\rho_i^{n-1}
=
\mathcal L^n(U)
\int_m^\infty
\rho^{n-1}\,\mathrm d\xi^\omega(\rho)\,.
\end{equation}

\item
For every family of subsets
$\mathcal J_{\eps,L}\subset\mathcal I_\eps(U)$ satisfying
\[
\lim_{L\to\infty}\limsup_{\eps\downarrow0}
\eps^n\#\mathcal J_{\eps,L}=0\,,
\]
one has
\begin{equation}\label{eq:small_sets_small_weight}
\lim_{L\to\infty}\limsup_{\eps\downarrow0}
\eps^n\sum_{i\in\mathcal J_{\eps,L}}\rho_i^{n-1}=0\,.
\end{equation}
The analogous assertion holds for families
$\mathcal J_\eps\subset\mathcal I_\eps(U)$ depending only on
$\eps$.

\item
One has
\begin{equation}\label{eq:total_droplet_volume_vanishes}
\lim_{\eps\downarrow0}
\sum_{i\in\mathcal I_\eps(U)}(\alpha_\eps\rho_i)^n=0\,.
\end{equation}
In particular,
\[
\lim_{\eps\downarrow0}\mathcal L^n(D_\eps^\omega)=0\,.
\]

\item
The remaining indices satisfy
\begin{equation}\label{eq:remaining_indices_negligible}
\lim_{L\to\infty}\limsup_{\eps\downarrow0}
\eps^n\#\mathcal R_{\eps,L}=0
\end{equation}
and
\begin{equation}\label{eq:remaining_weight_negligible}
\lim_{L\to\infty}\limsup_{\eps\downarrow0}
\eps^n\sum_{i\in\mathcal R_{\eps,L}}\rho_i^{n-1}=0\,.
\end{equation}
\end{enumerate}
\end{lemma}

\begin{proof}
We work on a common set of probability one on which the conditional
moment in \ref{H4} is finite, the conclusions of
Lemma~\ref{lem:thinned_conditional_intensities} hold, and the
ergodic limits for the ground process and all the processes
$N^{2/L}$ hold.
We further intersect this set with the countably many
full-probability sets used below.

\medskip
\noindent
\emph{Proof of (i).}
For every $m\in\N_0$, define
\[
h_m(\rho):=
\chi_{(m,\infty)}(\rho)\rho^{n-1}.
\]
By \ref{H4},
\[
\int_{\R^+}h_m(\rho)\,\mathrm d\xi^\omega(\rho)
\leq
\int_{\R^+}\rho^{n-1}\,\mathrm d\xi^\omega(\rho)
<+\infty
\qquad\mathbb P\text{-a.s.}
\]
The conditional-integrability version of
Theorem~\ref{thm:ergodic_thm}(ii), together with
Remark~\ref{rem:ergodic for domains}, therefore gives
\eqref{eq:mark_tail_ergodic_limit}.
Taking the intersection over $m\in\N_0$ yields a common set of
probability one on which these limits hold simultaneously.

\medskip
\noindent
\emph{Proof of (ii).}
Fix $\omega$ in the preceding full-probability set.
For every integer $R\geq1$,
\begin{align*}
\eps^n
\sum_{i\in\mathcal J_{\eps,L}}\rho_i^{n-1}
\leq
R^{n-1}\eps^n\#\mathcal J_{\eps,L}+
\eps^n\sum_{i\in\mathcal I_\eps(U)}
\chi_{(R,\infty)}(\rho_i)\rho_i^{n-1}\,.
\end{align*}
Taking first the limit superior as $\eps\downarrow0$ and then as $L\to\infty$, and using (i), gives
\begin{align*}
\limsup_{L\to\infty}\limsup_{\eps\downarrow0}
\eps^n\sum_{i\in\mathcal J_{\eps,L}}\rho_i^{n-1} \leq
\mathcal L^n(U)
\int_R^\infty\rho^{n-1}\,\mathrm d\xi^\omega(\rho)\,.
\end{align*}
The right-hand side tends to zero as $R\to\infty$, by
\ref{H4}. This proves \eqref{eq:small_sets_small_weight}.

The argument is deterministic once $\omega$ is fixed.
Consequently, the full-probability set does not depend on
the choice of the families $\mathcal J_{\eps,L}$.
The same argument for a family $\mathcal J_\eps$ gives
\begin{equation}\label{eq:eps_vanishing_sets_vanishing_capacity}
\eps^n\#\mathcal J_\eps\longrightarrow0
\quad\implies \quad
\eps^n\sum_{i\in\mathcal J_\eps}\rho_i^{n-1}
\rightarrow0\,.
\end{equation}

\medskip
\noindent
\emph{Proof of (iii).}
We decompose
\begin{equation*}
\mathcal I_\eps(U)
=
\mathcal I_\eps^1(U)\cup\mathcal I_\eps^2(U)\,,
\end{equation*}
where
\[
\mathcal I_\eps^1(U)
:=
\left\{
i\in\mathcal I_\eps(U):
\alpha_\eps\rho_i>\eps
\right\}\,,
\qquad
\mathcal I_\eps^2(U)
:=
\mathcal I_\eps(U)\setminus\mathcal I_\eps^1(U)\,.
\]
For $i\in\mathcal I_\eps^1(U)$, by \eqref{eq:alpha_eps} we have $\alpha_\eps^{n-1}=\eps^n$, which then implies
$1<\eps\rho_i^{n-1}$.
Thus
\begin{equation*}
\eps^n\#\mathcal I_\eps^1(U)
\leq
\eps
\bigg(
\eps^n\sum_{i\in\mathcal I_\eps(U)}\rho_i^{n-1}
\bigg)
\longrightarrow0
\end{equation*}
by (i) with $m=0$.
Using \eqref{eq:eps_vanishing_sets_vanishing_capacity}, we obtain
\[
\eps^n
\sum_{i\in\mathcal I_\eps^1(U)}\rho_i^{n-1}
\longrightarrow0\,.
\]
For nonnegative numbers $t_i$ and every $p\geq1$, one has
\[
\sum_i t_i^p\leq\bigg(\sum_i t_i\bigg)^p.
\]
Applying this inequality with $p:=n/(n-1)$ gives
\begin{align}
\sum_{i\in\mathcal I_\eps^1(U)}
(\alpha_\eps\rho_i)^n
&=
\sum_{i\in\mathcal I_\eps^1(U)}
\left(\eps^n\rho_i^{n-1}\right)^{\frac n{n-1}}
\nonumber\\
&\leq
\bigg(
\eps^n
\sum_{i\in\mathcal I_\eps^1(U)}\rho_i^{n-1}
\bigg)^{\frac n{n-1}}
\longrightarrow0\,.
\label{eq:volume_of_I_1}
\end{align}
For $i\in\mathcal I_\eps^2(U)$, we have
$\alpha_\eps\rho_i\leq\eps$; hence
\begin{equation}\label{eq:volume_of_I_2}
\sum_{i\in\mathcal I_\eps^2(U)}(\alpha_\eps\rho_i)^n
\leq
\eps
\bigg(
\eps^n\sum_{i\in\mathcal I_\eps(U)}\rho_i^{n-1}
\bigg)
\longrightarrow0\,.
\end{equation}
Combining \eqref{eq:volume_of_I_1} and
\eqref{eq:volume_of_I_2} proves
\eqref{eq:total_droplet_volume_vanishes}.
Finally,
\[
\mathcal L^n(D_\eps^\omega)
\leq
\beta_n
\sum_{i\in\mathcal I_\eps(U)}(\alpha_\eps\rho_i)^n,
\]
so the volume of $D_\eps^\omega$ tends to zero as well.

\medskip
\noindent
\emph{Proof of (iv).}
By (ii) it is enough to prove
\eqref{eq:remaining_indices_negligible}. As in the original decomposition, write
\begin{equation}\label{eq:decomposing_rest_set}
\mathcal R_{\eps,L}
=
\mathcal R_{\eps,L}^1
\cup\mathcal R_{\eps,L}^2
\cup\mathcal R_{\eps,L}^3\,,
\end{equation}
where the three sets are pairwise disjoint and
\begin{align*}
\mathcal R_{\eps,L}^1
&:=
\mathcal I_\eps(U)\setminus\mathcal I_{\eps,2/L}(U)\,,\\
\mathcal R_{\eps,L}^2
&:=
\mathcal I_{\eps,2/L}(U)\setminus\mathcal G_{\eps,L}\,,\\
\mathcal R_{\eps,L}^3
&:=
\mathcal G_{\eps,L}\setminus\mathcal{VG}_{\eps,L}\,.
\end{align*}
For the first set, the ergodic limits on the Lipschitz domain $U$
give, for every $L\in\N$,
\[
\lim_{\eps\downarrow0}
\eps^n\#\mathcal R_{\eps,L}^1
=
\mathcal L^n(U)
\left(
\xi^\omega(\R^+)-\xi_{2/L}^\omega(\R^+)
\right)\,.
\]
Consequently, Lemma~\ref{lem:thinned_conditional_intensities}
implies
\begin{equation}\label{eq:R_1_cardinality_negligible}
\lim_{L\to\infty}\limsup_{\eps\downarrow0}
\eps^n\#\mathcal R_{\eps,L}^1=0\,.
\end{equation}
For the second set, we use
\begin{equation*}
\mathcal R_{\eps,L}^2
\subset
\mathcal R_{\eps,L}^{2,1}
\cup
\mathcal R_{\eps,L}^{2,2}\,,
\end{equation*}
where
\begin{align*}
\mathcal R_{\eps,L}^{2,1}
&:=
\left\{
i\in\mathcal I_\eps(U):\rho_i>L
\right\}\,,\\
\mathcal R_{\eps,L}^{2,2}
&:=
\left\{
i\in\mathcal I_{\eps,2/L}(U):
0<\rho_i\leq L,\
\operatorname{dist}(\eps x_i,\partial U)\leq\eps/L
\right\}\,.
\end{align*}
Since $L\geq1$, part (i) yields
\begin{equation}
\limsup_{\eps\downarrow0}
\eps^n\#\mathcal R_{\eps,L}^{2,1}
\leq
\lim_{\eps\downarrow0}
\eps^n\sum_{i\in\mathcal I_\eps(U)}
\chi_{(L,\infty)}(\rho_i)\rho_i^{n-1}
=
\mathcal L^n(U)
\int_L^\infty
\rho^{n-1}\,\mathrm d\xi^\omega(\rho)\,,
\label{eq:R_2_1_negligible}
\end{equation}
where the last expression tends to zero as $L\to\infty$.

Note further that the balls
\[
\left\{
B_{\eps/L}(\eps x_i):
i\in\mathcal R_{\eps,L}^{2,2}
\right\}
\]
are pairwise disjoint, and their union is contained in
\[
(\partial U)_{2\eps/L}
:=
\left\{
x\in\R^n:
\operatorname{dist}(x,\partial U)<2\eps/L
\right\}.
\]
Since $U$ is bounded and Lipschitz,
\[
\mathcal L^n((\partial U)_s)\leq C s
\]
for all sufficiently small $s>0$. Hence, it follows that
\begin{equation}\label{eq:R_2_2_negligible}
\eps^n\#\mathcal R_{\eps,L}^{2,2}
\leq
\beta_n^{-1}L^n
\mathcal L^n((\partial U)_{2\eps/L})
\leq
C L^{n-1}\eps\,.
\end{equation}
For every fixed $L$, the right-hand side tends to zero as
$\eps\downarrow0$.
Combining \eqref{eq:R_2_1_negligible} and
\eqref{eq:R_2_2_negligible}, we obtain
\begin{equation}\label{eq:R_2_negligible}
\lim_{L\to\infty}\limsup_{\eps\downarrow0}
\eps^n\#\mathcal R_{\eps,L}^2=0.
\end{equation}
It remains to consider $\mathcal R_{\eps,L}^3$.
Fix $L\in\N$.
If $i\in\mathcal R_{\eps,L}^3$, then there exists
$j\in\mathcal I_\eps(U)$, $j\neq i$, such that
\begin{equation}\label{eq:rest_droplets_problematic_j}
B_{\eps/L}(\eps x_i)
\cap
B_{\alpha_\eps(\rho_j+1)}(\eps x_j)
\neq\emptyset\,.
\end{equation}
Since $i\in\mathcal I_{\eps,2/L}(U)$, its centre is separated
from every other centre of the original process by at least
$2\eps/L$. Therefore,
\[
\frac{2\eps}{L}
\leq
|\eps x_i-\eps x_j|
<
\frac{\eps}{L}+\alpha_\eps(\rho_j+1)\,,
\]
and hence
\[
\alpha_\eps(\rho_j+1)>\frac{\eps}{L}\,.
\]
Thus every such interfering index $j$ belongs to
\begin{equation*}
\mathcal J_{\eps,L}
:=
\left\{
j\in\mathcal I_\eps(U):
\alpha_\eps(\rho_j+1)>\eps/L
\right\}\,,
\end{equation*}
so that for every $j\in\mathcal J_{\eps,L}$ it holds,
\[
1<
\left(\frac{L\alpha_\eps}{\eps}\right)^{n-1}
(\rho_j+1)^{n-1}
=
L^{n-1}\eps(\rho_j+1)^{n-1}\,.
\]
Using
\[
(\rho+1)^{n-1}\leq
2^{n-2}(\rho^{n-1}+1),
\]
we obtain
\begin{align}
\eps^n\#\mathcal J_{\eps,L}
&\leq
2^{n-2}L^{n-1}\eps
\left(
\eps^n\sum_{i\in\mathcal I_\eps(U)}\rho_i^{n-1}
+
\eps^n\#\mathcal I_\eps(U)
\right)
\longrightarrow0
\label{eq:J_eps_1_negligible}
\end{align}
as $\eps\downarrow0$, for every fixed $L$.
Here we used part (i) with $m=0$ and the ground-process
ergodic theorem.

Moreover, \eqref{eq:rest_droplets_problematic_j} implies
\[
B_{\eps/L}(\eps x_i)
\subset
B_{2\eps/L+\alpha_\eps(\rho_j+1)}(\eps x_j)\,.
\]
Since the balls $B_{\eps/L}(\eps x_i)$ corresponding to indices in
$\mathcal R_{\eps,L}^3\subset\mathcal G_{\eps,L}$ are
pairwise disjoint, we deduce that
\begin{align}
\eps^n\#\mathcal R_{\eps,L}^3
&\leq
L^n\sum_{j\in\mathcal J_{\eps,L}}
\left(
\frac{2\eps}{L}+\alpha_\eps\rho_j+\alpha_\eps
\right)^n
\nonumber\\
&\leq
3^{n-1}\bigg(
2^n\eps^n\#\mathcal J_{\eps,L}
+
L^n\sum_{j\in\mathcal I_\eps(U)}
(\alpha_\eps\rho_j)^n
+
L^n\alpha_\eps^n\#\mathcal I_\eps(U)
\bigg)\,.
\label{eq:R_3_packing_estimate}
\end{align}
For fixed $L$, the first term in the right hand side of \eqref{eq:R_3_packing_estimate} tends to zero by
\eqref{eq:J_eps_1_negligible}, and the second by (iii).
The third also tends to zero because
\[
\alpha_\eps^n\#\mathcal I_\eps(U)
=
\alpha_\eps
\bigl(\eps^n\#\mathcal I_\eps(U)\bigr)
\longrightarrow0\,.
\]
Consequently,
\begin{equation}\label{eq:R_3_negligible}
\lim_{\eps\downarrow0}
\eps^n\#\mathcal R_{\eps,L}^3=0
\quad\text{for every }L\in\N.
\end{equation}
Combining \eqref{eq:decomposing_rest_set},
\eqref{eq:R_1_cardinality_negligible},
\eqref{eq:R_2_negligible}, and
\eqref{eq:R_3_negligible} proves
\eqref{eq:remaining_indices_negligible}.
Applying (ii) with
$\mathcal J_{\eps,L}:=\mathcal R_{\eps,L}$ then yields
\eqref{eq:remaining_weight_negligible}.
\end{proof}

\begin{remark}\label{rem:limit_theorems_for_subsets}
\normalfont
The preceding estimates also control the capacitary contributions.
Indeed, by Proposition~\ref{cap_scaling} and monotonicity of the
capacity with respect to the radius, there exists $C>0$ such that
\[
0\leq\varphi^\pm(\rho)\leq C(1+\rho^{n-1})
\quad\text{for every }\rho>0\,.
\]
Consequently, for every family
$\mathcal J_{\eps,L}\subset\mathcal I_\eps(U)$ satisfying
\[
\lim_{L\to\infty}\limsup_{\eps\downarrow0}
\eps^n\#\mathcal J_{\eps,L}=0,
\]
Lemma~\ref{lem_recovering_capacity}(ii) implies
\[
\lim_{L\to\infty}\limsup_{\eps\downarrow0}
\eps^n
\sum_{i\in\mathcal J_{\eps,L}}\varphi^\pm(\rho_i)=0\,.
\]
In particular,
\[
\lim_{L\to\infty}\limsup_{\eps\downarrow0}
\eps^n
\sum_{i\in\mathcal R_{\eps,L}}\varphi^\pm(\rho_i)=0\,.
\]

Furthermore,
\[
\int_{\R^+}\varphi^\pm(\rho)\,
\mathrm d\xi^\omega(\rho)<+\infty
\qquad\mathbb P\text{-a.s.}
\]
Thus, the conditional-integrability version of the ergodic theorem
also applies to the weights $\varphi^\pm$ and
$\chi_{(m,\infty)}\varphi^\pm$, for every $m\in\N_0$.
After intersecting with the corresponding countably many
full-probability sets, we obtain
\[
\lim_{\eps\downarrow0}
\eps^n\sum_{i\in\mathcal I_\eps(U)}
\chi_{(m,\infty)}(\rho_i)\varphi^\pm(\rho_i)
=
\mathcal L^n(U)
\int_m^\infty\varphi^\pm(\rho)\,\mathrm d\xi^\omega(\rho)
\]
simultaneously for every $m\in\N_0$.

The conclusions also extend to open Lipschitz sets $V\subset U$.
The ergodic limits can be chosen to hold simultaneously for all
such $V$: they follow from vague convergence of the corresponding
positive measures and
$\mathcal L^n(\partial V)=0$.
The remaining estimates are then deterministic on the same
full-probability set.

For the geometric assertion concerning
$\mathcal R_{\eps,L}(V)$, the boundary-layer estimate is applied
to $\partial V$. In the estimate of
$\mathcal G_{\eps,L}(V)\setminus\mathcal{VG}_{\eps,L}(V)$,
the interfering indices still range over $\mathcal I_\eps(U)$,
as prescribed by \eqref{def:very_good_indices}.
The estimate \eqref{eq:R_3_packing_estimate} remains
valid with the left-hand side restricted to centres in $V$
and the right-hand side estimated using all centres in $U$.
Hence
\[
\lim_{L\to\infty}\limsup_{\eps\downarrow0}
\eps^n\#\mathcal R_{\eps,L}(V)=0\,,
\]
and
\[
\lim_{L\to\infty}\limsup_{\eps\downarrow0}
\eps^n
\sum_{i\in\mathcal R_{\eps,L}(V)}
\varphi^\pm(\rho_i)=0\,.
\]
\end{remark}

Finally, for later use in Section \ref{sec:Gamma_limsup}, we also need the following upper bound for stochastic sums of relative capacities.
\begin{lemma}[Upper bound for the capacitary term]\label{eq:auxiliary_reconstruction_of_capacity}
Let $\ell\in\{1,\dots,k\}$, $L\in\N$, and let $V\subset U$ be open with $\mathcal L^n(\partial V)=0$. Then, for every family $\mathcal J_\eps\subset\{i\in\mathcal I_\eps(V)\colon \rho_i\leq L\}$ we have
\begin{equation}\label{eq:r_cube_capacity}
\limsup_{\eps\downarrow0}\,\eps^n\sum_{i\in \mathcal{J}_\eps}\mathrm{Cap}_{W}(B_{\rho_i}, B_{R_{\eps,L}};a_{\ell})\leq c_\ell\,\mathcal L^n(V)\,,
\end{equation}
where $R_{\eps,L}:=\frac{\eps}{L\alpha_\eps}$ and $c_\ell$ is as in \eqref{def:c_l_thm}.
\end{lemma}

\begin{proof}
Fix $R\in\N$ with $R>L+1$ and set
\begin{equation}\label{eq:h_rho}
h_{L,R,\ell}(\rho):=\mathrm{Cap}_{W}(B_{\rho\wedge L}, B_{R};a_{\ell})\,,\qquad \rho\in\R^+\,.
\end{equation}
The relative capacity is nonincreasing with respect to the outer radius, by inclusion of the admissible classes. Hence, if $\eps$ is so small that $R_{\eps,L}>R$, then for every $i\in\mathcal J_\eps$, since $\rho_i=\rho_i\wedge L$,
\begin{equation}\label{eq:Riemann_sum_capacity_upper_1}
\eps^n\sum_{i\in \mathcal{J}_\eps}\mathrm{Cap}_{W}(B_{\rho_i}, B_{R_{\eps,L}};a_{\ell})\leq \eps^n\sum_{i\in \mathcal{I}_{\eps}(V)}h_{L,R,\ell}(\rho_i)\,.
\end{equation}
The function $h_{L,R,\ell}$ is nonnegative, Borel (being nondecreasing), and bounded: indeed, by the choice of $R$ we clearly have $R\geq(\rho\wedge L)+1$ and hence, the competitor used in the proof of Proposition \ref{cap_scaling}(ii) gives \[h_{L,R,\ell}(\rho)\leq n\beta_nK_\ell(L+1)^{n-1}\,.\]
Since $\xi$ is a finite measure, Remark \ref{rem:ergodic for domains} applies to $h_{L,R,\ell}$, and \eqref{eq:Riemann_sum_capacity_upper_1} yields
\[\limsup_{\eps\downarrow0}\,\eps^n\sum_{i\in \mathcal{J}_\eps}\mathrm{Cap}_{W}(B_{\rho_i}, B_{R_{\eps,L}};a_{\ell})\leq \mathcal L^n(V)\int_{\R^+}h_{L,R,\ell}(\rho)\,\mathrm d\xi(\rho)\,.
\]
By Proposition \ref{prop:conv_capacity}, $h_{L,R,\ell}(\rho)\to\varphi(\rho\wedge L,a_\ell)$ as $R\to\infty$, so that, by dominated convergence and the monotonicity of $\varphi(\cdot,a_\ell)$,
\[\lim_{R\to\infty}\int_{\R^+}h_{L,R,\ell}\,\mathrm d\xi=\int_{\R^+}\varphi(\rho\wedge L,a_\ell)\,\mathrm d\xi(\rho)\leq c_\ell\,,
\]
which proves \eqref{eq:r_cube_capacity}.
\end{proof}

\medskip

\section{Compactness and \texorpdfstring{$\Gamma$}{Γ}-liminf inequality}\label{sec:Gamma_liminf}
This section is devoted to the lower bound in Theorem \ref{main_thm}. We first state the compactness property for sequences with equibounded energy, whose proof we omit, being exactly as in \cite{Baldo}, taking into account also Lemma \ref{lem_recovering_capacity}(iii).
\begin{proposition}[Compactness]\label{prop:compactness}
In the setting of Section \ref{sec:model_result}, for $\mathbb{P}$-a.e.\ $\omega\in \Omega$ the following holds: if $(u_\eps)_{\eps>0}\subset L^1(U)$ is such that
\begin{equation*}
\sup_{\eps>0} \mathcal{F}_\eps^\omega(u_\eps)<+\infty\,,
\end{equation*}
then there exist a subsequence (not relabelled) and $u\in BV(U;\mathcal{K}_W)$ such that $u_\eps\to u$ strongly in $L^1(U)$.
\end{proposition}

The main technical ingredient for the proof of the $\Gamma$-liminf inequality, which is based on a blow-up argument, is the following lemma. It is a variant of \cite[Lemma 14]{Gar_Mue_05} and \cite[Lemma 22]{Gar_Mue_06}, adapted to our setting.

\begin{lemma}\label{lem:capacitary lower bound}
Let $\ell\in\{1,\dots,k\}$, $0<s<S<+\infty$, and let $(R_\eps)_{\eps>0}\subset\R^+$ satisfy
\[\lim_{\eps\downarrow 0}R_\eps=+\infty\,.\] For $\eps>0$ with $R_\eps>S$ and $\eta>0$, let $\mathcal V_{\eps,\eta}$ be the set of pairs $(\rho,v)$ with $\rho\in[s,S]$ and $v\in H^1(B_{R_\eps})$ such that
\begin{align}\label{eq:hyp_cap_lower_bound}
{\rm(i)}\quad v=0\ \text{ a.e.\ in } B_{\rho}\,,\qquad\qquad
{\rm(ii)}\quad \fint_{B_{R_\eps}}d_\ell\circ v\,\mathrm{d}x\leq \eta\,.
\end{align}
Setting
\begin{equation*}
\sigma(\eps,\eta):=\sup_{(\rho,v)\in\mathcal V_{\eps,\eta}}\big(\varphi(\rho,a_\ell)-\mathcal{L}_\eps(v)\big)^+\,,\qquad \mathcal{L}_\eps(v):=\int_{B_{R_\eps}}\big(W(v)+|\nabla v|^2\big)\,\mathrm{d}x\,,
\end{equation*}
we have
\begin{equation}\label{eq:G_eps_def}
\lim_{\eta\downarrow 0}\limsup_{\eps\downarrow 0}\sigma(\eps,\eta)= 0\,.
\end{equation}
\end{lemma}

\begin{proof}
We argue by contradiction. Assume that there exist $\gamma>0$, sequences $\eps_j\downarrow 0$, $\eta_j\downarrow0$, and $(\rho_j,v_j)\in\mathcal V_{\eps_j,\eta_j}$ such that, setting $R_j:=R_{\eps_j}$,
\begin{equation}\label{eq:capacity_contradiction}
\mathcal{L}_{\eps_j}(v_j)\leq \varphi(\rho_j,a_\ell)-\gamma\quad \text{for every } j\in \N\,.
\end{equation}
Without loss of generality we assume that $0\leq v_j\leq a_\ell$.

Moreover, up to a subsequence, $\rho_j\to\rho_*\in[s,S]$, and, by \eqref{eq:capacity_contradiction} and the monotonicity of $\varphi(\cdot,a_\ell)$,
\begin{equation}\label{eq:uniform_Sobolev_bound}
\sup_{j\in \N}\int_{B_{R_j}}|\nabla v_j|^2\,\mathrm{d}x\leq \varphi(S,a_\ell)\,.
\end{equation}
Set $f_j:=d_\ell\circ v_j$. By Proposition \ref{prop:standard_MM_trick}, $f_j\in W^{1,1}(B_{R_j})$ and
\[
\int_{B_{R_j}}|\nabla f_j|\,\mathrm dx\leq 2\int_{B_{R_j}}\sqrt{W(v_j)}\,|\nabla v_j|\,\mathrm dx\leq \mathcal L_{\eps_j}(v_j)\leq\varphi(S,a_\ell)\,.
\]
The Sobolev--Poincar\'e Inequality in $W^{1,1}$ on balls, whose constant $c_n>0$ is scale invariant, then gives
\begin{equation*}
\Big\|f_j-\fint_{B_{R_j}}f_j\,\mathrm dx\Big\|_{L^{1^*}(B_{R_j})}\leq c_n\|\nabla f_j\|_{L^1(B_{R_j})}\leq c_n\,\varphi(S,a_\ell)\,.
\end{equation*}
Consequently, by \eqref{eq:hyp_cap_lower_bound}(ii), for every $r>0$ and every $j$ such that $R_j>r$,
\begin{equation}\label{eq:local_L1star_bound}
\|f_j\|_{L^{1^*}(B_r)}\leq c_n\,\varphi(S,a_\ell)+\eta_j\,\mathcal L^n(B_r)^{\frac{n-1}{n}}\,.
\end{equation}
By \eqref{eq:uniform_Sobolev_bound} and a diagonal argument, there exists $v_\ast\in H^1_{\rm loc}(\R^n)$ with $\nabla v_\ast\in L^2(\R^n;\R^n)$ and $0\leq v_\ast\leq a_\ell$ such that, up to a further subsequence,
\begin{equation}\label{eq:local_Rellich}
v_j\rightharpoonup v_\ast \ \text{ weakly in } H^1(B_r)\ \text{ for every } r>0\,,\qquad v_j\to v_\ast\ \ \mathcal L^n\text{-a.e.\ in }\R^n\,.
\end{equation}
If $\rho'<\rho_*$, then $\rho_j>\rho'$ for $j$ large, so that $v_j=0$ a.e.\ in $B_{\rho'}$; hence
\begin{equation}\label{eq:tilde_v_0_in_B_ro}
v_\ast=0 \ \ \text{a.e.\ in } B_{\rho_*}\,.
\end{equation}
Since $d_\ell$ is continuous, Fatou's Lemma and \eqref{eq:local_L1star_bound} yield \[\|d_\ell\circ v_\ast\|_{L^{1^*}(B_r)}\leq c_n\varphi(S,a_\ell)\ \text{ for every }r>0\,,\]
so that
\begin{equation}\label{eq:tilde_v_admissible}
d_\ell\circ v_\ast\in L^{1^*}(\R^n)\,.
\end{equation}
By \eqref{eq:tilde_v_0_in_B_ro} and \eqref{eq:tilde_v_admissible}, $v_\ast\in \mathcal{A}(\rho_*,a_\ell)$, cf.\ \eqref{eq:admiss_competitors_n_geq_3}, hence
\begin{equation}\label{eq:capacity_tilde_u}
\varphi(\rho_*,a_\ell)\leq \int_{\R^n}\big(W(v_\ast)+|\nabla v_\ast|^2\big)\,\mathrm{d}x\,.
\end{equation}
On the other hand, for every $r>0$, by \eqref{eq:local_Rellich}, Fatou's Lemma, the weak lower semicontinuity of the Dirichlet energy, \eqref{eq:capacity_contradiction}, and the continuity of $\varphi(\cdot,a_\ell)$ (cf.\ Remark \ref{rem:cont_cap}), we obtain
\begin{equation*}
\int_{B_r}\big(W(v_\ast)+|\nabla v_\ast|^2\big)\,\mathrm{d}x\leq \liminf_{j\to \infty}\int_{B_r}\big(W(v_j)+|\nabla v_j|^2\big)\,\mathrm{d}x\leq\liminf_{j\to \infty} \big(\varphi(\rho_j,a_\ell)-\gamma\big)= \varphi(\rho_*,a_\ell)-\gamma\,.
\end{equation*}
Letting $r\to+\infty$ in the last inequality contradicts \eqref{eq:capacity_tilde_u}.
\end{proof}

We are now in the position to prove the $\Gamma$-liminf inequality.
\begin{proposition}\label{prop:Gamma_liminf}
There exists $\Omega'\in\mathscr{F}$ with $\mathbb{P}(\Omega')=1$ such that for every $\omega\in \Omega'$ and every $(u_\eps)_{\eps>0}\subset L^{1}(U)$, $u\in L^1(U)$ with $u_\eps\to u$ in $L^{1}(U)$, we have
\begin{equation}\label{liminf_inequality_to_show}
\liminf_{\eps\downarrow 0}\,\mathcal{F}_{\eps}^{\omega}(u_\eps)\geq \mathcal{F}^\omega_0(u)\,.
\end{equation}
\end{proposition}
\begin{proof}
Let $\Omega'$ be the intersection of the full-probability sets on which Theorem \ref{thm:ergodic_thm}, Remark \ref{rem:ergodic for domains} (for $h\equiv1$ and for the countably many weights $\varphi(\cdot,a_\ell)$, $\chi_{(0,1/L)}\varphi(\cdot,a_\ell)$, $\chi_{(L,\infty)}(\rho)\rho^{n-1}$, with $\ell\in\{1,\dots,k\}$ and $L\in\N$, all of which are $\xi^\omega$-integrable by \ref{H4} and Remark \ref{rem:why_this_rho_scaling_enough}), Corollary \ref{thm:thinned_ergodic_thm}, Lemma \ref{lem:thinned_conditional_intensities}, Lemma \ref{lem_recovering_capacity}, and Proposition \ref{prop:compactness} hold, and on which $\int_{\R^+}\rho^{n-1}\,\mathrm d\xi^\omega(\rho)<+\infty$. From now on, we fix $\omega\in\Omega'$ and omit it from the notation.

We may assume that $\liminf_{\eps\downarrow 0}\mathcal{F}_\eps(u_\eps)<+\infty$ and, up to a subsequence, that the lower limit is a limit, so that
\begin{equation}\label{eq:mu_eps_equibounded_mass}
\sup_{\eps>0}\mathcal{F}_\eps(u_\eps)<+\infty\,.
\end{equation}
Then Proposition \ref{prop:compactness} gives $u\in BV(U;\mathcal{K}_W)$, and up to a further subsequence $u_\eps\to u$ $\mathcal L^n$-a.e.\ in $U$. Replacing $u_\eps$ with $\tilde u_\eps:=\min\{\max\{u_\eps,0\},a_k\}$ preserves the constraint $u_\eps=0$ a.e.\ in $U\cap D_\eps$, does not increase the energy, and $\|\tilde u_\eps-u\|_{L^1(U)}\leq\|u_\eps-u\|_{L^1(U)}$; hence we may assume that
\begin{equation}\label{eq:approximating_sequence_bdd}
0\leq u_\eps \leq a_k \quad \mathcal L^n\text{-a.e.\ in } U\,, \quad \text{for every }\eps>0\,.
\end{equation}
We introduce the Radon measures
\begin{equation*}
\mu_{\eps}(K):= \frac{1}{\delta_\eps}\int_{K}W(u_\eps)\,\mathrm{d}x+\delta_\eps\int_K |\nabla u_\eps|^2\,\mathrm{d}x\,,\quad K\in\mathscr{B}(U)\,.
\end{equation*}
By \eqref{eq:mu_eps_equibounded_mass}, up to a further subsequence, $\mu_\eps\overset{*}{\rightharpoonup}\mu$ weakly$^*$ in the sense of Radon measures on $U$, and we decompose \[\mu=\mu_{\rm{a}}+\mu_s\,,\]
where $\mu_{\rm a}:=f_\mu\,\mathcal L^n$ with $f_\mu\in L^1(U)$ and $\mu_s\perp\mathcal L^n$. Moreover, for every $\ell=0,\dots,k$, we set $U_\ell:=\{u=a_\ell\}$.

We now estimate from below the measures $\mu_{\rm{a}}$ and $\mu_s$ separately.

\medskip
\begin{step}{1 (Surface part)} We prove that
\begin{equation}\label{eq:surface_lower_estimate}
\mu_s\geq \mu^{\rm{surf}}_u:=\sum_{0\leq \ell<m\leq k}\sigma_{\ell m}\,\mathcal{H}^{n-1}\llcorner\Sigma_{\ell m}(u)\,.
\end{equation}
Let $x_0\in \Sigma_{\ell m}(u)$ for some $0\leq\ell<m\leq k$ be such that $u$ has an approximate jump point at $x_0$, with normal $\nu:=\nu_u(x_0)$, and such that
\begin{equation}\label{eq:surface_liminf_blowup_1}
\frac{\mathrm d\mu_s}{\mathrm d\mathcal H^{n-1}\llcorner J_u}(x_0)=\lim_{r\downarrow 0}\frac{\mu(Q^\nu_r(x_0))}{r^{n-1}}\,;
\end{equation}
this holds for $\mathcal H^{n-1}$-a.e.\ $x_0\in\Sigma_{\ell m}(u)$ by the Besicovitch differentiation Theorem, and the rectifiability of $J_u$. It suffices to show that the right-hand side of \eqref{eq:surface_liminf_blowup_1} is at least $\sigma_{\ell m}$.

Since $\mu(\partial Q^\nu_r(x_0))=0$ for all but countably many $r>0$, we may restrict to such $r$, for which $\mu(Q^\nu_r(x_0))=\lim_{\eps\downarrow0}\mu_\eps(Q^\nu_r(x_0))$.

We define $u_{x_0,r}, u_{x_0}^{\pm}\colon Q^\nu_1(0)\to \R$ by
\begin{equation*}
u_{x_0,r}(x):=u(x_0+r x)\,,\qquad
u^{\pm}_{x_0}(x):=\begin{cases} a_\ell\,, & x\cdot\nu>0\,,\\
a_m\,, & x\cdot \nu<0\,, \end{cases}
\end{equation*}
where the roles of $a_\ell$ and $a_m$ are exchanged if needed, so that
\begin{equation}\label{eq:2_piecewise_const_blowup}
\lim_{r\downarrow 0}\int_{Q^{\nu}_1(0)}|u_{x_0,r}-u^{\pm}_{x_0}|\,\mathrm{d}x=0\,.
\end{equation}
By Proposition \ref{prop:standard_MM_trick}, for every $\eps>0$ and $r>0$,
\begin{align*}
\mu_\eps(Q^\nu_r(x_0))\geq 2\int_{Q^{\nu}_{r}(x_0)}\sqrt{W(u_\eps)}\,|\nabla u_\eps|\,\mathrm{d}x\geq \int_{Q_r^\nu(x_0)}|\nabla(d_\ell\circ u_\eps)|\,\mathrm{d}x\,.
\end{align*}
Since $d_\ell$ is locally Lipschitz, \eqref{eq:approximating_sequence_bdd} gives $d_\ell\circ u_\eps\to d_\ell\circ u$ in $L^1(U)$, and the lower semicontinuity of the total variation yields
\begin{equation}\label{eq:3_surface_liminf_blowup}
\frac{\mu(Q^\nu_r(x_0))}{r^{n-1}}\geq r^{1-n}\liminf_{\eps \downarrow 0}\int_{Q_r^\nu(x_0)}|\nabla(d_\ell\circ u_\eps)|\,\mathrm{d}x\geq r^{1-n}|D(d_\ell\circ u)|(Q_r^\nu(x_0))\,.
\end{equation}
A change of variables in the definition of the total variation gives
\begin{equation}\label{eq:scaling_of_total_variation}
|D(d_\ell\circ u)|(Q_r^\nu(x_0))=r^{n-1}|D(d_\ell\circ u_{x_0,r})|(Q_1^{\nu}(0))\,.
\end{equation}
Indeed, for every $g\in C^1_c(Q^\nu_{r}(x_0);\R^n)$ with $\|g\|_{L^\infty}\leq 1$, the function $g_{x_0,r}(x):=g(x_0+rx)$ belongs to $C^1_c(Q^\nu_1(0);\R^n)$, satisfies \[\|g_{x_0,r}\|_{L^\infty}\leq 1\,\quad \text{ and }\quad \mathrm{div}\,g_{x_0,r}(x)=r\,(\mathrm{div}\,g)(x_0+r x)\,,\]
so that
\[
\int_{Q^\nu_r(x_0)}(d_\ell\circ u)\,\mathrm{div}\,g\,\mathrm{d}y=r^{n-1}\int_{Q_1^\nu(0)}(d_\ell\circ u_{x_0,r})\,\mathrm{div}\,g_{x_0,r}\,\mathrm{d}x\,
\]
and \eqref{eq:scaling_of_total_variation} follows by taking the supremum over $g$. Using \eqref{eq:3_surface_liminf_blowup}, \eqref{eq:scaling_of_total_variation}, \eqref{eq:2_piecewise_const_blowup}, and again the lower semicontinuity of the total variation, we obtain
\[
\lim_{r\downarrow 0}\frac{\mu(Q^\nu_r(x_0))}{r^{n-1}}\geq \liminf_{r\downarrow 0}|D(d_\ell\circ u_{x_0,r})|(Q_1^\nu(0))\geq |D(d_\ell\circ u^{\pm}_{x_0})|(Q_1^\nu(0))=\sigma_{\ell m}\,,
\]
since $d_\ell(a_\ell)=0$ and $d_\ell(a_m)=\sigma_{\ell m}$, so that \[D(d_\ell\circ u^{\pm}_{x_0})=\pm\sigma_{\ell m}\,\nu\,\mathcal{H}^{n-1}\llcorner(\{x\cdot \nu=0\}\cap Q_1^{\nu}(0))\,.\] This proves \eqref{eq:surface_lower_estimate}.
\end{step}

\medskip
\begin{step}{2 (Bulk part)} We now prove that
\begin{equation}\label{eq:bulk_lower_estimate}
\mu_{\rm{a}} \geq\mu^{\rm{bulk}}_u:=\sum_{\ell=1}^k c_\ell\,\mathcal{L}^n\llcorner U_\ell\,,\quad \text{where }c_\ell:=\int_{\R^+}\varphi(\rho,a_\ell)\,\mathrm d\xi(\rho)\,.
\end{equation}
If, at the fixed realisation, $\xi(\R^+)=0$, then $c_\ell=0$ for every $\ell$ and there is nothing to prove; we thus assume $\xi(\R^+)>0$. Fix $\ell\in\{1,\dots,k\}$ and a point $x_0\in U_\ell$ such that
\begin{equation}\label{eq:x_0_Lebesgue_point}
\lim_{r\downarrow 0}\fint_{Q_r(x_0)}|u-a_\ell|\,\mathrm{d}x=0\,,\qquad f_\mu(x_0)=\lim_{r\downarrow 0}\frac{\mu(Q_r(x_0))}{r^n}\,;
\end{equation}
note that $\mathcal L^n$-a.e.\ $x_0\in U_\ell$ has these properties. It suffices to show that $f_\mu(x_0)\geq c_\ell$. As in Step 1, we consider only $r>0$ with $Q_r(x_0)\subset U$ and $\mu(\partial Q_r(x_0))=0$, so that \[\mu(Q_r(x_0))=\lim_{\eps\downarrow0}\mu_\eps(Q_r(x_0))\,.\]
For $L\in\N$, and recalling \eqref{eq:random_index_sets} and \eqref{eq:M_good_centers}--\eqref{eq:not_good_indices}, we set for brevity
\begin{equation*}
\mathcal{I}^r_{\eps}:=\mathcal{I}_{\eps}(Q_r(x_0))\,,\quad \mathcal{G}^r_{\eps, L}:=\mathcal{G}_{\eps,L}(Q_r(x_0))\,,\quad \mathcal{NG}^r_{\eps,L}:=	\mathcal{NG}_{\eps,L}(Q_r(x_0))\,,
\end{equation*}
and recall that by the definitions the balls $B_{\eps/L}(\eps x_i)$, $i\in\mathcal G^r_{\eps,L}$, are pairwise disjoint and contained in $Q_r(x_0)$.

\smallskip
Arguing exactly as in the proof of Lemma \ref{lem_recovering_capacity}(iv), with $U$ replaced by $Q_r(x_0)$ therein, we have
\begin{equation}\label{eq:card_good_without_M}
\limsup_{\eps\downarrow0}\frac{\eps^n\#\mathcal{NG}^r_{\eps,L}}{r^n}\leq \xi(\R^+)-\xi_{2/L}(\R^+)+\int_L^\infty\rho^{n-1}\,\mathrm d\xi(\rho)=:\tau_L\,,
\end{equation}
and
\begin{equation}\label{eq:liminf_card_good_without_M}
\liminf_{\eps\downarrow0}\frac{\eps^n\#\mathcal G^r_{\eps,L}}{r^n}\geq\xi(\R^+)-\tau_L\,,
\end{equation}
where we note that $\tau_L\to0$ as $L\to\infty$ by Lemma \ref{lem:thinned_conditional_intensities} and \ref{H4}. We fix $L_0\in\N$, depending on $\omega$ only, such that $\tau_L\leq\frac12\xi(\R^+)$ for every $L\geq L_0$. Moreover, by Remark \ref{rem:limit_theorems_for_subsets} there is $C>0$ such that for every $K\in\N$, \[\varphi(\rho,a_\ell)\leq C(1+K^{n-1})+2C\chi_{(K,\infty)}(\rho)\rho^{n-1}\,,\] which together with \eqref{eq:card_good_without_M} and Remark \ref{rem:ergodic for domains} yields
\begin{equation}\label{eq:NG_capacity_small}
\limsup_{\eps\downarrow0}\frac{\eps^n}{r^n}\sum_{i\in\mathcal{NG}^r_{\eps,L}}\varphi(\rho_i,a_\ell)\leq C(1+K^{n-1})\tau_L+2C\int_K^\infty\rho^{n-1}\,\mathrm d\xi(\rho)=:\tau'_{L,K}\,,
\end{equation}
where also
\begin{equation}\label{eq:tau_prime_to_0}
\lim_{K\to\infty}\lim_{L\to \infty}\tau'_{L,K}=0\,.
\end{equation}
Let us set for brevity  \[\sigma_1(r):=\fint_{Q_r(x_0)}|u-a_\ell|\,\mathrm{d}x\,,\] so that $\sigma_1(r)\to0$ as $r\downarrow0$. By definition of the set $\mathcal{G}^r_{\eps,L}$, we have
\begin{align}\label{eq:collective_L_1_norm_in_good_balls}
\begin{split}
\sum_{i\in \mathcal{G}^r_{\eps,L}}\int_{B_{\eps/L}(\eps x_i)}|u_\eps-a_\ell|\,\mathrm{d}x&\leq \int_{Q_r(x_0)}|u_\eps-u|\,\mathrm{d}x+\int_{Q_r(x_0)}|u-a_\ell|\,\mathrm{d}x\\
&\leq \|u_\eps-u\|_{L^1(U)}+r^n\sigma_1(r)\,.
\end{split}
\end{align}
For $\theta\in(0,1)$, let $\mathcal{G}^{r,\theta}_{\eps,L}$ be the set of indices $i\in\mathcal{G}^{r}_{\eps,L}$ such that
\begin{equation}\label{eq:theta_index_set}
\int_{B_{\eps/L}(\eps x_i)}|u_\eps-a_\ell|\,\mathrm{d}x\leq \frac{\|u_\eps-u\|_{L^1(U)}+r^n\sigma_1(r)}{\theta\, \# \mathcal{G}^{r}_{\eps,L}}\,.
\end{equation}
By \eqref{eq:collective_L_1_norm_in_good_balls} and Markov's Inequality,
\begin{equation}\label{eq:theta_cardinality}
\#(\mathcal{G}^{r}_{\eps,L}\setminus \mathcal{G}^{r,\theta}_{\eps,L})\leq \theta\, \#\mathcal{G}^{r}_{\eps,L}\,.
\end{equation}
Let
\begin{equation*}
R_{\eps,L}:=\frac{\eps}{L\alpha_\eps}\,,
\end{equation*}
and for $i\in \mathcal{G}^{r,\theta}_{\eps,L}$ define $\hat u^i_\eps\in H^1(B_{R_{\eps,L}})$ by $\hat u^i_{\eps}(x):=u_\eps(\eps x_i+\alpha_\eps x)$\,, hence
\begin{equation}\label{eq:u_eps_i_omega_capc_admiss}
\hat u^i_{\eps}=0 \ \ \text{a.e.\ in } B_{\rho_i}\,.
\end{equation}
Moreover, by \eqref{eq:W_distance}, \eqref{eq:approximating_sequence_bdd}, a change of variables, and \eqref{eq:theta_index_set},
\begin{equation}\label{eq:eps_limit_of_claim}
\begin{split}
\fint_{B_{R_{\eps,L}}}d_\ell\circ \hat u_\eps^i\,\mathrm{d}x&\leq 2\|\sqrt{W}\|_{L^\infty(0,a_k)}\fint_{B_{\eps/L}(\eps x_i)}|u_\eps-a_\ell|\,\mathrm{d}x\\
&\leq \frac{2\|\sqrt{W}\|_{L^\infty(0,a_k)}L^n}{\beta_n\theta}\,\frac{\|u_\eps-u\|_{L^1(U)}+r^n\sigma_1(r)}{\eps^n\#\mathcal G^r_{\eps,L}}
\end{split}
\end{equation}
for every $i\in\mathcal{G}^{r,\theta}_{\eps,L}$. By \eqref{eq:liminf_card_good_without_M}, for $L\geq L_0$, 
\begin{equation}\label{eq:card_to_0}
\limsup_{\eps\downarrow 0}\frac{\|u_\eps-u\|_{L^1(U)}+r^n\sigma_1(r)}{\eps^n\#\mathcal G^r_{\eps,L}}\leq 2\frac{\sigma_1(r)}{\xi(\R^+)}\,.
\end{equation}
In view of \eqref{eq:eps_limit_of_claim} and \eqref{eq:card_to_0}, fixing $L\geq L_0$, $\theta\in(0,1)$, and $\eta>0$ there exists $r_0=r_0(L,\theta,\eta)>0$ such that for every $r\in(0,r_0)$ there exists $\eps_0=\eps_0(L,\theta,\eta,r)>0$ with
\begin{equation}\label{eq:small_L1_oscillation}
\fint_{B_{R_{\eps,L}}}d_\ell\circ\hat u^i_{\eps}\,\mathrm{d}x\leq \eta\qquad\text{for every } i\in\mathcal G^{r,\theta}_{\eps,L}\text{ and }\eps\in(0,\eps_0)\,.
\end{equation}
Let $r\in(0,r_0)$, and let $\sigma_L$ be the function given by Lemma \ref{lem:capacitary lower bound} with $s=1/L$, $S=L$, and $R_\eps=R_{\eps,L}$. For $i\in\mathcal G^{r,\theta}_{\eps,L}$ with $\rho_i\geq1/L$ we have $\rho_i\in[1/L,L]$; by \eqref{eq:u_eps_i_omega_capc_admiss} and \eqref{eq:small_L1_oscillation}, Lemma \ref{lem:capacitary lower bound} applies to $\hat u^i_\eps$ and gives
\begin{equation}\label{eq:capacity_lower_bound_app}
\mu_\eps\big(B_{\eps/L}(\eps x_i)\big)=\eps^n\int_{B_{R_{\eps,L}}}\big(W(\hat u^i_{\eps})+|\nabla \hat u^i_{\eps}|^2\big)\,\mathrm dx\geq \eps^n\big(\varphi(\rho_i,a_\ell)-\sigma_L(\eps,\eta)\big)\,.
\end{equation}
Summing over these indices, and using the disjointness of the balls, \eqref{eq:theta_cardinality}, the monotonicity of $\varphi(\cdot,a_\ell)$, and \eqref{eq:capacity_lower_bound_app}, we get
\begin{align*}
\frac{\mu_\eps(Q_{r}(x_0))}{r^n}
&\geq \frac{\eps^n}{r^n}\sum_{i\in \mathcal{I}_{\eps}^{r}}\varphi(\rho_i,a_\ell)-\frac{\eps^n}{r^n}\sum_{i\in \mathcal{NG}_{\eps,L}^{r}}\varphi(\rho_i,a_\ell)-\theta\,\varphi(L,a_\ell)\frac{\eps^n\#\mathcal{I}^r_\eps}{r^n}\\
&\quad-\frac{\eps^n}{r^n}\sum_{i\in \mathcal{I}_{\eps}^{r}}\chi_{(0,1/L)}(\rho_i)\varphi(\rho_i,a_\ell)-\sigma_L(\eps,\eta)\frac{\eps^n\#\mathcal{I}^r_\eps}{r^n}\,.
\end{align*}
Letting $\eps\downarrow0$, and using Remark \ref{rem:ergodic for domains}, the definition of $c_\ell$ in \eqref{eq:bulk_lower_estimate}, and \eqref{eq:NG_capacity_small}, we obtain
\[
\frac{\mu(Q_{r}(x_0))}{r^n}\geq c_\ell-\tau'_{L,K}-\theta\,\varphi(L,a_\ell)\,\xi(\R^+)-\int_{0}^{1/L}\varphi(\rho,a_\ell)\,\mathrm d\xi(\rho)-\xi(\R^+)\limsup_{\eps\downarrow0}\sigma_L(\eps,\eta)
\]
for every $r\in(0,r_0)$ outside a countable set and every $K\in\N$. We now let successively $r\downarrow0$, $\eta\downarrow0$ (using \eqref{eq:G_eps_def}), $\theta\downarrow0$, $L\to\infty$ and $K\to\infty$ (using \eqref{eq:tau_prime_to_0}), and conclude by \eqref{eq:x_0_Lebesgue_point} that $f_\mu(x_0)\geq c_\ell$, which proves \eqref{eq:bulk_lower_estimate}.
\end{step}

\medskip
\begin{step}{3 (Conclusion)} By the lower semicontinuity of the total mass under weak$^*$-convergence on the open set $U$, and by Steps 1 and 2, we have
\[
\liminf_{\eps\downarrow0}\mathcal F_\eps(u_\eps)=\liminf_{\eps\downarrow0}\mu_\eps(U)\geq\mu(U)\geq\mu^{\rm surf}_u(U)+\mu^{\rm bulk}_u(U)=\mathcal F_0(u)\,,
\]
which is precisely \eqref{liminf_inequality_to_show}.
\end{step}
\end{proof}

\section{\texorpdfstring{$\Gamma$}{Γ}-limsup inequality}\label{sec:Gamma_limsup}
In this section we establish the upper bound in Theorem \ref{main_thm}, namely we prove the following:
\begin{proposition}\label{prop:Gamma_limsup}
There exists $\Omega'\in\mathscr{F}$ with $\mathbb{P}(\Omega')=1$ such that for every $\omega\in \Omega'$ the following holds. For every $u\in L^1(U)$ there exists $(u^\omega_\eps)_{\eps>0}\subset L^{1}(U)$ with $u^\omega_\eps\rightarrow u$ strongly in $L^{1}(U)$ and
\begin{equation*}
\limsup_{\eps\downarrow 0}\,\mathcal{F}_{\eps}^{\omega}(u^\omega_\eps)\leq \mathcal{F}^\omega_0(u)\,.
\end{equation*}
\end{proposition}

In Subsection \ref{subsec:droplet_free_limsup} we recall the construction of recovery sequences in the droplet-free case \cite{Baldo}, in the scalar setting considered here. In Subsections \ref{subsec:limsup_good_bad_droplets}--\ref{subsec:prob_limsup} we modify it in order to accommodate the randomly distributed droplets. Throughout, $\omega$ belongs to the intersection $\Omega'$ of the full-probability sets on which the conclusions of Section \ref{sec: probabilistic_building_blocks} hold, on which $\int_{\R^+}\rho^{n-1}\,\mathrm d\xi^\omega(\rho)<+\infty$, and on which \eqref{eq:2nd_ergodic_thm} holds for the countably many bounded weights $h_{L,R,\ell}$ introduced in \eqref{eq:h_rho}; we omit the dependence on $\omega$.

\subsection{The recovery sequence in the droplet-free case}\label{subsec:droplet_free_limsup}
In this subsection we recall the recovery sequences for the Modica--Mortola functional without droplets constructed in \cite{Baldo}, together with the properties needed in the sequel. We fix $u\in L^1(U)$ with $\mathcal{F}_0(u)<+\infty$, so that $u\in BV(U;\mathcal{K}_W)$ by \eqref{eq:limit_functionals}. By a standard density and continuity argument, we may further assume that for every $\ell\in \{0,\dots,k\}$ the set
\begin{equation*}
U_{\ell}:=\{x\in U\colon u(x)=a_\ell\}
\end{equation*}
is an open polyhedral set that meets $\partial U$ transversally, \textit{i.e.},
\begin{equation*}
\mathcal{H}^{n-1}(\partial U_{\ell}\cap\partial U)=0\,,
\end{equation*}
so that $U\setminus\bigcup_\ell U_\ell=J_u$. In particular, $\mathcal L^n(\partial U_\ell)=0$ for every $\ell$, and
\begin{equation*}
J_u=\bigcup_{0\leq \ell< m\leq k}\Sigma_{\ell m}(u)
\end{equation*}
consists of finitely many polyhedral pieces, so that $\mathcal L^n((J_u)_s)\leq Cs$ for $s\in(0,1)$.

Let $\gamma>0$ be fixed, and define
\begin{equation*}
\mathcal{E}_{\gamma,\mathrm{surf}}(u):=\sum_{0\leq \ell<m\leq k}(\sigma_{\ell m}+\gamma)\,\mathcal{H}^{n-1}(\Sigma_{\ell m}(u))\,.
\end{equation*}
By \cite[Section 3, Proof of (2.9)]{Baldo} there exists $(v_\eps)_{\eps>0}\subset W^{1,\infty}(U)$ such that $v_\eps\rightarrow u$ strongly in $L^1(U)$ and
\begin{equation}\label{eq:1_recovery_sequence}\limsup_{\eps\downarrow 0}\,\Big(\frac{1}{\delta_\eps}\int_{U}W(v_\eps)\,\mathrm{d}x+\delta_\eps\int_U |\nabla v_\eps|^2\,\mathrm{d}x\Big)\leq \mathcal{E}_{\gamma,\mathrm{surf}}(u)\,.
\end{equation}
Moreover, in view of \cite[Lemmata 3.2 and 3.3]{Baldo}, the sequence $(v_\varepsilon)_{\varepsilon>0}$ further satisfies
\begin{equation}\label{eq:properties_v_Baldo}
\mathrm{(i)}\ \ v_\eps= u \ \text{ in } U\setminus (J_u)_{c\delta_\eps}\,,\qquad
\mathrm{(ii)}\ \ \sup_{\eps>0}\,\big(\|v_\eps\|_{L^\infty(U)}+\delta_\eps\|\nabla v_\eps\|_{L^\infty(U)}\big)\leq C\,,
\end{equation}
with $c, C>0$ depending only on $u$, $W$ and $\gamma$. Thus, for every $\eta\in(0,1)$ and every $\eps>0$ with $c\delta_\eps<\eta$,
\begin{equation}\label{eq:v_eps_and_u_almost_coincide}
v_\eps= u \ \text{ in } U\setminus (J_u)_{\eta}\,.
\end{equation}
We now modify $(v_\eps)$ in order to obtain functions satisfying the constraint in $U\cap D_\eps$, cf.\ \eqref{eq:droplet_set}.

\subsection{Good and bad droplets relative to the jump set}\label{subsec:limsup_good_bad_droplets}
The recovery sequence $(v_\eps)$ of Subsection \ref{subsec:droplet_free_limsup} has to be modified in a neighbourhood of every droplet. Around the very good droplets far from the jump set of $u$, where $v_\eps$ is constant, we shall insert a rescaled capacitary profile; around all the other droplets we shall use a suitable cut-off function. In this subsection we introduce the corresponding sets of indices and prove the estimates needed for this construction.

Let $L\in \N$ and $\eta\in (0,1)$. Recalling \eqref{eq:M_good_centers}--\eqref{def:not_very_good_indices}, we further distinguish the very good droplets which are close to $J_u$. We set
\begin{equation*}
\mathcal{MG}_{\eps,\eta, L}:=\big\{i\in \mathcal{VG}_{\eps,L}\colon B_{\eps/L}(\eps x_i)\cap (J_u)_{\eta}\neq\emptyset\big\}\,,\qquad
\mathcal{VG}_{\eps,\eta,L}:=\mathcal{VG}_{\eps,L}\setminus \mathcal{MG}_{\eps,\eta, L}\,,
\end{equation*}
and
\begin{equation}\label{eq:rest_of_balls}
\mathcal{R}_{\eps,\eta,L}:=\mathcal I_\eps(U)\setminus \mathcal{VG}_{\eps,\eta,L}=\mathcal{R}_{\eps,L}\cup\mathcal{MG}_{\eps,\eta,L}\,.
\end{equation}
We call
\begin{equation}\label{eq:bad_droplets}
B_{\eps,\eta,L}:=\bigcup_{i\in\mathcal{R}_{\eps,\eta,L}} B_{\alpha_\eps\rho_i}(\eps x_i)
\end{equation}
the \emph{bad droplet set}, and
\begin{equation}\label{eq:safety_layer_of_bad_droplets}
S_{\eps,\eta,L}:=\bigcup_{i\in\mathcal{R}_{\eps,\eta,L}} B_{\alpha_\eps(\rho_i+1)}(\eps x_i)
\end{equation}
its \emph{safety layer}. By \eqref{def:very_good_indices}, for every $i\in\mathcal{VG}_{\eps,\eta,L}$ the ball $B_{\eps/L}(\eps x_i)$ does not intersect $S_{\eps,\eta,L}$, nor the balls $B_{\eps/L}(\eps x_j)$, $j\in\mathcal{VG}_{\eps,\eta,L}\setminus\{i\}$.

The balls $B_{\eps/L}(\eps x_i)$, $i \in \mathcal{MG}_{\eps,\eta,L}$, are pairwise disjoint and contained in $(J_u)_{\frac{2\eps}{L}+\eta}$; hence
\begin{equation*}
\beta_n\Big(\frac\eps L\Big)^n\#\mathcal{MG}_{\eps,\eta,L}\leq C\Big(\frac{2\eps}{L}+\eta\Big)\,,
\end{equation*}
so that
\begin{equation}\label{eq:cardinality_of_eta_jump}
\lim_{\eta\downarrow0}\limsup_{\eps\downarrow0} \eps^n\#\mathcal{MG}_{\eps,\eta,L}=0 \  \text{for every } L\in \N\,.
\end{equation}
In the next lemma we show that the droplets which are not very good, or which are close to $J_u$, are asymptotically negligible, and we construct the cut-off function used around them.

\begin{lemma}\label{lem:mildly_good_no_capacity_contribution}
The following statements hold.
\begin{itemize}
\item[$(i)$] We have
\begin{equation*}
\lim_{L\to\infty}\limsup_{\eta\downarrow0}\limsup_{\eps\downarrow0}\eps^n\#\mathcal{R}_{\eps,\eta,L}=0\,, \qquad \lim_{L\to\infty}\limsup_{\eta\downarrow0}\limsup_{\eps\downarrow0}\eps^n\sum_{i\in \mathcal{R}_{\eps,\eta,L}}\rho_i^{n-1}=0\,.
\end{equation*}
\item[$(ii)$] There exists a Lipschitz function $f_\varepsilon\colon \R^n\to [0,1]$ such that
\begin{equation}\label{eq:properties_of_cut-off}
f_\varepsilon= 0 \ \text{ in } B_{\eps,\eta,L}\,, \qquad f_\varepsilon= 1 \ \text{ in } \R^n\setminus S_{\eps,\eta,L}\,,\qquad \|\nabla f_\varepsilon\|_{L^{\infty}}\leq \frac{1}{\alpha_\varepsilon}\,.
\end{equation}
\end{itemize}
\end{lemma}

\begin{proof}
Regarding (i), by \eqref{eq:rest_of_balls}, $\#\mathcal R_{\eps,\eta,L}\leq\#\mathcal R_{\eps,L}+\#\mathcal{MG}_{\eps,\eta,L}$; the first statement thus follows from Lemma \ref{lem_recovering_capacity}(iv) and \eqref{eq:cardinality_of_eta_jump}. The second statement follows from the first and Lemma \ref{lem_recovering_capacity}(ii).

Regarding (ii), by \eqref{eq:bad_droplets} and \eqref{eq:safety_layer_of_bad_droplets}, we have
\begin{equation}\label{eq:distance_lower_bound}
B_{\eps,\eta,L}\subset S_{\eps,\eta,L}\,,\qquad \dist(B_{\eps,\eta,L},\R^n\setminus S_{\eps,\eta,L})\geq \alpha_\varepsilon\,.
\end{equation}
Setting for notational brevity $d_B(\cdot):=\dist(\cdot, B_{\eps,\eta,L})$ and $d_{S^c}(\cdot):=\dist(\cdot, \R^n\setminus S_{\eps,\eta,L})$, we define
\begin{equation*}
f_\varepsilon:=\frac{d_B}{d_B+d_{S^c}}\,.
\end{equation*}
Clearly $f_\eps$ takes values in $[0,1]$ and satisfies the first two properties in \eqref{eq:properties_of_cut-off}. For the third one, by \eqref{eq:distance_lower_bound}, we have the pointwise bound
\[d_B+d_{S^c}\geq\dist(B_{\eps,\eta,L},\R^n\setminus S_{\eps,\eta,L})\geq \alpha_\eps\,.\]
Moreover, since $d_B$ and $d_{S^c}$ are $1$-Lipschitz, we get
\begin{equation*}
|\nabla f_\eps|=\frac{|d_{S^c}\nabla d_B-d_B\nabla d_{S^c}|}{(d_B+d_{S^c})^2}\leq \frac{1}{d_B+d_{S^c}}\leq \frac{1}{\alpha_\eps}\,. \qedhere
\end{equation*}
\end{proof}

\subsection{Proof of Proposition \ref{prop:Gamma_limsup}}\label{subsec:prob_limsup}
We now combine the previous results. In Step 1 we modify the droplet-free recovery sequence $(v_\eps)$ around the droplets and show that the resulting functions are admissible and converge to $u$, and in Step 2 we estimate their corresponding energy.

\smallskip
\begin{step}{1 (Construction)}
Let $\gamma>0$, $L\in\N$, $\eta\in(0,1)$, and let $\eps>0$ be so small that $c\delta_\eps<\eta$ and $\alpha_\eps(L+1)<\eps/L$. For every $i\in \mathcal{VG}_{\eps,\eta,L}$, the ball $B_{\eps/L}(\eps x_i)$ is contained in $U$ and does not intersect $(J_u)_\eta$; hence there exists a unique $\ell_i\in\{0,\dots,k\}$ with
\[B_{\eps/L}(\eps x_i)\subset U_{\ell_i}\setminus (J_u)_\eta\,,
\]
and $v_\eps=a_{\ell_i}$ in $B_{\eps/L}(\eps x_i)$ by \eqref{eq:v_eps_and_u_almost_coincide}.

Let $R_{\eps,L}:=\frac{\eps}{L\alpha_\eps}$ and let $\zeta_{i}\in H^1_{\rm loc}(\R^n)$ be such that $0\leq \zeta_i\leq a_{\ell_i}$, $\zeta_{i}= 0$ in $B_{\rho_i}$, $\zeta_{i}= a_{\ell_i}$ in $\R^n\setminus B_{R_{\eps,L}}$, and
\begin{equation}\label{eq:zeta_corrector}
 \int_{B_{R_{\eps,L}}}\big(W(\zeta_{i})+|\nabla \zeta_{i}|^2\big)\,\mathrm{d}x=\mathrm{Cap}_{W}\big(B_{\rho_i}, B_{R_{\eps,L}};a_{\ell_i}\big)\,.
\end{equation}
Notice that if $\ell_i=0$ then $\zeta_i\equiv0$. Using Lemma \ref{lem:mildly_good_no_capacity_contribution}(ii), we define
\begin{equation}\label{eq:modification_in_very_good_ones}
u_{\eps,\eta,L}(x):= \begin{cases}
\zeta_{i}\big(\alpha_{\eps}^{-1}(x-\eps x_i)\big)\,, & x\in B_{\eps/L}(\eps x_i)\,,\ i\in \mathcal{VG}_{\eps,\eta,L}\,,\\
f_\varepsilon(x)\,v_\eps(x)\,, & \text{otherwise in }U\,.
\end{cases}
\end{equation}
By the definition of $\zeta_i$, the trace of the first expression on $\partial B_{\eps/L}(\eps x_i)$ equals $a_{\ell_i}$; the same holds for the second one, because $v_\eps=a_{\ell_i}$ in a neighbourhood of $B_{\eps/L}(\eps x_i)$ and $f_\eps=1$ on $B_{\eps/L}(\eps x_i)$, the open set $S_{\eps,\eta,L}$ being disjoint from $B_{\eps/L}(\eps x_i)$; hence $u_{\eps,\eta,L}\in H^1(U)$. Moreover, by definition it is immediate to see that
\begin{equation*}
u_{\eps,\eta,L}=0\ \text{ a.e.\ in } U\cap D_\eps\,.
\end{equation*}
By \eqref{eq:modification_in_very_good_ones}, a change of variables, \eqref{eq:properties_v_Baldo}(ii), the Poincar\'e inequality in $B_{R_{\eps,L}}$ for $\zeta_i-a_{\ell_i}$ (which vanishes outside $B_{R_{\eps,L}}$) and \eqref{eq:zeta_corrector}, we obtain
\begin{align}\label{eq:L2_new_recovery}
\|u_{\eps,\eta,L}-v_\eps\|^2_{L^2(U)}&\leq\sum_{i\in \mathcal{VG}_{\eps,\eta,L}}\alpha_\eps^n\int_{B_{R_{\eps,L}}}|\zeta_{i}-a_{\ell_i}|^2\,\mathrm{d}x+C\,\mathcal L^n(S_{\eps,\eta,L})\notag\\
&\lesssim \alpha_\eps^nR^2_{\eps,L}\sum_{i\in \mathcal{VG}_{\eps,\eta,L}}\mathrm{Cap}_{W}(B_{\rho_i},B_{R_{\eps,L}};a_{\ell_i})+C\alpha_{\eps}^n\sum_{i\in \mathcal{R}_{\eps,\eta,L}}(\rho_{i}+1)^n\notag\\
&\lesssim L^{-2}\eps^{\frac{n-2}{n-1}}\sum_{\ell=1}^k\eps^n\sum_{\substack{i\in \mathcal{VG}_{\eps,\eta,L}\\ \ell_i=\ell}}\mathrm{Cap}_{W}(B_{\rho_i},B_{R_{\eps,L}};a_{\ell})\notag\\
&\quad+C\Big(\eps^n\sum_{i\in \mathcal{R}_{\eps,\eta,L}}(\rho_i+1)^{n-1}\Big)^{\frac{n}{n-1}}\,.
\end{align}
Therefore, by using Lemma \ref{eq:auxiliary_reconstruction_of_capacity} with $V=U_\ell$, and Lemma \ref{lem:mildly_good_no_capacity_contribution}(i), estimate \eqref{eq:L2_new_recovery} implies 
\begin{equation}\label{eq:new_recovery_converges}
\lim_{L\to\infty}\limsup_{\eta\downarrow0}\limsup_{\eps\downarrow0}\,\|u_{\eps,\eta,L}-u\|_{L^1(U)}=0\,.
\end{equation}
\end{step}

\medskip
\begin{step}{2 (Energy estimate)}
For notational brevity, let us set  $e_\eps(v):=\delta_\eps^{-1}W(v)+\delta_\eps|\nabla v|^2$. By \eqref{eq:modification_in_very_good_ones}, we split
\begin{align*}
\mathcal F_\eps(u_{\eps,\eta,L})&=\sum_{i\in\mathcal{VG}_{\eps,\eta,L}}\int_{B_{\eps/L}(\eps x_i)}e_\eps(u_{\eps,\eta,L})\,\mathrm dx+\int_{U\cap S_{\eps,\eta,L}}e_\eps(f_\eps v_\eps)\,\mathrm dx\\
&\qquad +\int_{U\setminus(S_{\eps,\eta,L}\cup\bigcup_{i\in\mathcal{VG}_{\eps,\eta,L}}B_{\eps/L}(\eps x_i))}e_\eps(v_\eps)\,\mathrm dx\,.
\end{align*}
We notice that the last term is bounded from above by $\int_U e_\eps(v_\eps)\,\mathrm dx$. For the first term, a change of variables and \eqref{eq:zeta_corrector} give
\[
\int_{B_{\eps/L}(\eps x_i)}e_\eps(u_{\eps,\eta,L})\,\mathrm dx=\eps^n\int_{B_{R_{\eps,L}}}\big(W(\zeta_i)+|\nabla\zeta_i|^2\big)\,\mathrm dx=\eps^n\,\mathrm{Cap}_{W}\big(B_{\rho_i}, B_{R_{\eps,L}};a_{\ell_i}\big)\,,
\]
which vanishes if $\ell_i=0$; hence, by Lemma \ref{eq:auxiliary_reconstruction_of_capacity} with $V=U_\ell$,
\begin{equation}\label{eq:1_bulk_blow_up_limsup}
\limsup_{\eps\downarrow0}\sum_{i\in\mathcal{VG}_{\eps,\eta,L}}\int_{B_{\eps/L}(\eps x_i)}e_\eps(u_{\eps,\eta,L})\,\mathrm dx\leq\sum_{\ell=1}^k c_\ell\,\mathcal L^n(U_\ell)\,.
\end{equation}
For the second term, we note that by \eqref{eq:properties_of_cut-off}, we have $e_\eps(f_\eps v_\eps)=0$ a.e. in $B_{\eps,\eta,L}$. In $S_{\eps,\eta,L}\setminus B_{\eps,\eta,L}$, by \eqref{eq:properties_v_Baldo}(ii) and \eqref{eq:properties_of_cut-off}, we have
\[
e_\eps(f_\eps v_\eps)\leq\frac{\|W\|_{L^\infty((0,C))}}{\delta_\eps}+2\delta_\eps\big(|\nabla v_\eps|^2+|v_\eps|^2|\nabla f_\eps|^2\big)\leq\frac{C}{\delta_\eps}\,.
\]
Moreover, $S_{\eps,\eta,L}\setminus B_{\eps,\eta,L}$ is contained in the union of the annuli $B_{\alpha_\eps(\rho_i+1)}(\eps x_i)\setminus B_{\alpha_\eps\rho_i}(\eps x_i)$, for $i\in\mathcal R_{\eps,\eta,L}$, with measure at most  $n\beta_n\alpha_\eps^n(\rho_i+1)^{n-1}$. Hence, we deduce
\begin{equation}\label{eq:2_bulk_blow_up_limsup}
\int_{U\cap S_{\eps,\eta,L}}e_\eps(f_\eps v_\eps)\,\mathrm dx\leq C\eps^n\sum_{i\in\mathcal R_{\eps,\eta,L}}(\rho_i+1)^{n-1}\leq C\Big(\eps^n\sum_{i\in\mathcal R_{\eps,\eta,L}}\rho_i^{n-1}+\eps^n\#\mathcal R_{\eps,\eta,L}\Big)\,.
\end{equation}
Gathering \eqref{eq:1_recovery_sequence}, \eqref{eq:1_bulk_blow_up_limsup}, \eqref{eq:2_bulk_blow_up_limsup} and Lemma \ref{lem:mildly_good_no_capacity_contribution}(i), we obtain
\begin{equation}\label{eq:limsup_eps_M_eta}
\lim_{L\to\infty}\limsup_{\eta\downarrow0}\limsup_{\eps\downarrow0}\mathcal F_\eps(u_{\eps,\eta,L})\leq\mathcal{E}_{\gamma,\mathrm{surf}}(u)+\sum_{\ell=1}^kc_\ell\,\mathcal L^n(U_\ell)\leq \mathcal F_0(u)+\gamma\,\mathcal H^{n-1}(J_u)\,.
\end{equation}
By \eqref{eq:new_recovery_converges}, \eqref{eq:limsup_eps_M_eta}, a standard diagonal argument in the parameters $(\gamma,L,\eta)$ gives the claim.
\end{step}

\appendix
\section{The \texorpdfstring{$W$}{W}-capacity of general sets}
\label{app:general_W_capacity}

In this appendix we extend the notion of $W$-capacity introduced in Definition \ref{def:W-capacity} and in \eqref{eq:relative_scalar_W_capacity} for balls to arbitrary subsets of $\R^n$, and we show that the resulting set function is a Choquet capacity. Throughout, $W$ satisfies \ref{W1}--\ref{W2} and $\ell\in\{1,\dots,k\}$ is fixed.

Since for general sets the constraint in the definition of the $W$-capacity has to be understood pointwise, we first recall some standard facts from the theory of Sobolev capacities, for which we refer to \cite{Adams_Hedberg}. For $E\subset\R^n$ we denote by
\begin{equation}\label{eq:Cap_2}
\mathrm{Cap}_2(E):=\inf\Big\{\int_{\R^n}\big(|\nabla\psi|^2+\psi^2\big)\,\mathrm dx\colon \psi\in H^1(\R^n),\ \psi\geq1\ \text{a.e.\ in a neighbourhood of }E\Big\}
\end{equation}
the $2$-capacity of $E$. Since the competitors in the definition of the $W$-capacity belong to $H^1_{\rm loc}(\R^n)$, the constraints have to be imposed on their quasi-continuous representatives, and the relevant exceptional sets are those of zero $2$-capacity. Locally, these coincide with the null sets of the relative $2$-capacity in any ball, as well as, for $n\geq3$, with those of the homogeneous $2$-capacity; we use the nonhomogeneous capacity \eqref{eq:Cap_2}, which is meaningful in every dimension $n\geq2$ and does not require the choice of a reference domain.

A property holds \emph{quasi everywhere} (q.e.) if it holds outside a set of zero $2$-capacity. A function $v\colon\R^n\to\R$ is \emph{quasi-continuous} if for every $\eta>0$ there exists an open set $G\subset\R^n$ with $\mathrm{Cap}_2(G)<\eta$ such that the restriction of $v$ to $\R^n\setminus G$ is continuous. Every $v\in H^1_{\rm loc}(\R^n)$ has a quasi-continuous representative, which is unique up to sets of zero $2$-capacity and which we denote by $\widetilde v$.

\begin{definition}[$W$-capacity of general sets]\label{def:general_W_capacity}
Let $V\subset\R^n$ be either a bounded open set or $V=\R^n$, and let $E\subset V$. We define the $W$-capacity of $E$ in $V$ at the potential well $a_\ell$ as
\begin{equation}\label{eq:general_W_capacity}
\mathrm{Cap}_W(E,V;a_\ell):=\inf_{v\in\mathcal A_W(E,V;a_\ell)}\mathcal E_W(v)\,,\qquad \mathcal E_W(v):=\int_{\R^n}\big(W(v)+|\nabla v|^2\big)\,\mathrm dx\,,
\end{equation}
where, if $V$ is bounded,
\begin{equation}\label{eq:general_admissible_bounded}
\begin{split}
\mathcal A_W(E,V;a_\ell):=\Big\{v\in H^1_{\rm loc}(\R^n)\colon\ &\nabla v\in L^2(\R^n;\R^n),\ 0\leq v\leq a_\ell\ \text{a.e.},\\
&\widetilde v=0\ \text{q.e.\ on }E,\ \widetilde v=a_\ell\ \text{q.e.\ on }\R^n\setminus V\Big\}\,,
\end{split}
\end{equation}
while, if $V=\R^n$,
\begin{equation}\label{eq:general_admissible_whole}
\begin{split}
\mathcal A_W(E,\R^n;a_\ell):=\Big\{v\in H^1_{\rm loc}(\R^n)\colon\ &\nabla v\in L^2(\R^n;\R^n),\ 0\leq v\leq a_\ell\ \text{a.e.},\\
&\widetilde v=0\ \text{q.e.\ on }E,\ d_\ell\circ v\in L^{1^*}(\R^n)\Big\}\,.
\end{split}
\end{equation}
\end{definition}

\begin{remark}[Consistency with the case of balls]\label{rem:general_cap_balls}
\normalfont
The constraint $0\leq v\leq a_\ell$ in \eqref{eq:general_admissible_bounded}--\eqref{eq:general_admissible_whole} does not affect the value of the infimum, since the truncation \eqref{eq:v-trunc} preserves all the other constraints and does not increase the energy. Moreover, for globally defined Sobolev functions, vanishing a.e.\ in a ball is equivalent to vanishing q.e.\ on its closure, and the same holds for the constant exterior condition outside a ball. Therefore, for $E=B_r$ and $V=B_R$, with $0<r<R<+\infty$, \eqref{eq:general_W_capacity} coincides with \eqref{eq:relative_scalar_W_capacity}, while for $E=B_\rho$ and $V=\R^n$ it coincides with \eqref{eq:cap_r_a}--\eqref{eq:admiss_competitors_n_geq_3}; in particular, $\mathrm{Cap}_W(B_\rho,\R^n;a_\ell)=\varphi(\rho,a_\ell)$, cf.\ \eqref{def:phi}.
\end{remark}

The next lemma shows that the $W$-capacity of a compact set can be approximated by the capacities of its open neighbourhoods. This property will be used to prove the continuity of $\mathrm{Cap}_W$ along decreasing sequences of compact sets.

\begin{lemma}[Outer approximation on compact sets]\label{lem:W_capacity_outer_compact}
Let $V$ be as in Definition \ref{def:general_W_capacity}, and let $K\Subset V$ be compact. Then
\begin{equation}\label{eq:outer_approximation}
\mathrm{Cap}_W(K,V;a_\ell)=\inf\big\{\mathrm{Cap}_W(O,V;a_\ell)\colon O\ \text{open},\ K\subset O\Subset V\big\}\,.
\end{equation}
\end{lemma}

\begin{proof}
The inequality ``$\leq$'' in \eqref{eq:outer_approximation} follows by inclusion of the admissible classes. To prove the reverse inequality, let $v\in\mathcal A_W(K,V;a_\ell)$ with $\mathcal E_W(v)<+\infty$; such competitors exist since $K\Subset V$, as one may take a smooth function vanishing in a neighbourhood of $K$ and equal to $a_\ell$ outside a relatively compact neighbourhood of $K$ in $V$.

Let us now choose bounded open sets $V_0,V_1$ with $K\Subset V_0\Subset V_1\Subset V$, and $\theta\in C^\infty_c(V_1)$ with $0\leq\theta\leq1$ and $\theta=1$ in a neighbourhood of $\overline V_0$.

By quasi-continuity and since $\widetilde v=0$ q.e.\ on $K$, there exist open sets $G_j\subset\R^n$ with $\mathrm{Cap}_2(G_j)\to0$ such that $\widetilde v$ is continuous on $\R^n\setminus G_j$ and $\widetilde v=0$ on $K\setminus G_j$. Moreover, we can find $\zeta_j\in H^1(\R^n)$ such that
\begin{equation}\label{eq:capacitary_cutoffs}
0\leq\zeta_j\leq1\,,\qquad \mathrm{supp}\,\zeta_j\subset\overline V_1\,,\qquad \widetilde\zeta_j=1\ \text{q.e.\ on }G_j\cap V_0\,,\qquad \lim_{j\to\infty}\|\zeta_j\|_{H^1(\R^n)}=0\,,
\end{equation}
where $\zeta_j$ can be obtained by multiplying test functions for $\mathrm{Cap}_2(G_j)$ by $\theta$ defined above.

Let $\eta_j\downarrow0$ and set $F_j:=\{x\in\overline V_0\setminus G_j\colon \widetilde v(x)\geq\eta_j\}$. Since $\widetilde v$ is continuous on $\overline V_0\setminus G_j$, the set $F_j$ is compact; moreover, $F_j\cap K=\emptyset$, so that $O_j:=V_0\setminus F_j$ is an open neighbourhood of $K$ with $O_j\Subset V$. We define
\[
v_j:=\big(v-\eta_j\theta-a_\ell\zeta_j\big)^+\,.
\]
On $O_j\setminus G_j$ we have $\widetilde v<\eta_j$ and $\theta=1$, while on $O_j\cap G_j$ we have $\widetilde\zeta_j=1$ and $\widetilde v\leq a_\ell$ q.e.; hence $\widetilde v_j=0$ q.e.\ on $O_j$. Moreover, $0\leq v_j\leq v\leq a_\ell$ and $v_j=v$ a.e.\ outside $V_1$, so that the exterior condition is preserved; if $V=\R^n$, also the condition $d_\ell\circ v_j\in L^{1^*}(\R^n)$ is preserved, since $v_j=v$ outside the bounded set $V_1$ and $d_\ell\circ v_j$ is bounded. Therefore $v_j\in\mathcal A_W(O_j,V;a_\ell)$.

Since $\eta_j\theta+a_\ell\zeta_j\to0$ in $H^1(\R^n)$ by \eqref{eq:capacitary_cutoffs}, $v_j\to v$ strongly in $H^1(V_1)$, and $v_j=v$ outside $V_1$; thus the Dirichlet energies converge. Moreover, the continuity of $W$, the bounds $0\leq v_j,v\leq a_\ell$, and the convergence in measure on $V_1$ give $\int_{V_1}W(v_j)\,\mathrm dx\to\int_{V_1}W(v)\,\mathrm dx$. Consequently, $\mathcal E_W(v_j)\to\mathcal E_W(v)$, and
\[
\inf\big\{\mathrm{Cap}_W(O,V;a_\ell)\colon O\ \text{open},\ K\subset O\Subset V\big\}\leq\liminf_{j\to\infty}\mathrm{Cap}_W(O_j,V;a_\ell)\leq\mathcal E_W(v)\,.
\]
Taking the infimum over $v$ proves \eqref{eq:outer_approximation}.
\end{proof}

We are now in a position to show that $\mathrm{Cap}_W$ is a Choquet capacity (cf.\ \cite{Adams_Hedberg, Landkov}).

\begin{proposition}\label{prop:W_capacity_Choq}
Let $\ell\in \{1,\dots,k\}$ and $V$ be as in Definition \ref{def:general_W_capacity}. Then $\mathrm{Cap}_W(\emptyset,V;a_\ell)=0$, and for every compact set $K\Subset V$ it holds that $\mathrm{Cap}_W(K,V;a_\ell)<+\infty$. Moreover, the following properties hold true:
\begin{enumerate}[label=\normalfont{(C\arabic*)}]
\item\label{C1} if $A_1\subset A_2\subset V$, then $\mathrm{Cap}_W(A_1,V;a_\ell)\leq\mathrm{Cap}_W(A_2,V;a_\ell)$;
\item\label{C2} if $A\subset V\subset V'$, with $V'$ as in Definition \ref{def:general_W_capacity}, then $\mathrm{Cap}_W(A,V';a_\ell)\leq\mathrm{Cap}_W(A,V;a_\ell)$;
\item\label{C3} if $A_j\subset A_{j+1}\subset V$ for every $j\in\N$, then
\[
\lim_{j\to\infty}\mathrm{Cap}_W(A_j,V;a_\ell)=\mathrm{Cap}_W\Big(\bigcup_{j\in\N}A_j,V;a_\ell\Big)\,;
\]
\item\label{C4} if $A\subset\bigcup_{i\in\N}A_i\subset V$, then $\mathrm{Cap}_W(A,V;a_\ell)\leq\sum_{i\in\N}\mathrm{Cap}_W(A_i,V;a_\ell)$;
\item\label{C5} if $(K_j)_{j\in\N}$ is a decreasing sequence of compact subsets of $V$, then
\[
\lim_{j\to\infty}\mathrm{Cap}_W(K_j,V;a_\ell)=\mathrm{Cap}_W\Big(\bigcap_{j\in\N}K_j,V;a_\ell\Big)\,.
\]
\end{enumerate}
In particular, the set function $E\mapsto\mathrm{Cap}_W(E,V;a_\ell)$ is a Choquet capacity.
\end{proposition}

\begin{proof}
The constant function $v\equiv a_\ell$ belongs to $\mathcal A_W(\emptyset,V;a_\ell)$ and has zero energy, so that $\mathrm{Cap}_W(\emptyset,V;a_\ell)=0$. The finiteness on compact sets $K\Subset V$ follows by choosing, as in the proof of Lemma \ref{lem:W_capacity_outer_compact}, a smooth competitor vanishing in a neighbourhood of $K$ and equal to $a_\ell$ outside a relatively compact neighbourhood of $K$ in $V$.

Properties \ref{C1} and \ref{C2} follow by inclusion of the admissible classes; in \ref{C2}, if $V$ is bounded and $V'=\R^n$, it suffices to observe that a bounded competitor equal to $a_\ell$ outside $V$ satisfies $d_\ell\circ v\in L^{1^*}(\R^n)$.

\smallskip
\noindent\emph{Proof of \ref{C3}.} Set $A:=\bigcup_jA_j$ and $\Lambda:=\lim_{j}\mathrm{Cap}_W(A_j,V;a_\ell)$, which exists by \ref{C1} and satisfies $\Lambda\leq\mathrm{Cap}_W(A,V;a_\ell)$. We may assume $\Lambda<+\infty$. For every $j\in\N$ let $v_j\in\mathcal A_W(A_j,V;a_\ell)$ be such that
\[\mathcal E_W(v_j)\leq\mathrm{Cap}_W(A_j,V;a_\ell)+1/j\,.\] Since $0\leq v_j\leq a_\ell$ and $(\nabla v_j)$ is bounded in $L^2(\R^n;\R^n)$, by a diagonal argument there exists $v\in H^1_{\rm loc}(\R^n)$ with $\nabla v\in L^2(\R^n;\R^n)$ and $0\leq v\leq a_\ell$ such that, up to a subsequence, $v_j\rightharpoonup v$ weakly in $H^1_{\rm loc}(\R^n)$ and $v_j\to v$ a.e.\ in $\R^n$. For every fixed $m\in\N$, we have $\widetilde v_j=0$ q.e.\ on $A_m$ for every $j\geq m$; since prescribing quasi-everywhere values on a fixed set defines a convex and strongly closed, hence weakly closed, subset of $H^1_{\rm loc}(\R^n)$, we deduce $\widetilde v=0$ q.e.\ on $A_m$, and thus, taking the countable union of the exceptional sets, $\widetilde v=0$ q.e.\ on $A$. If $V$ is bounded, the same argument gives $\widetilde v=a_\ell$ q.e.\ on $\R^n\setminus V$. If $V=\R^n$, arguing as in the proof of Proposition \ref{rem:cap_pot}, \textit{i.e.}, by the homogeneous Sobolev Inequality, the chain rule and \eqref{eq:MM_bound}, we get
\[
\|d_\ell\circ v_j\|_{L^{1^*}(\R^n)}\leq C_n\,\|\nabla(d_\ell\circ v_j)\|_{L^1(\R^n)}\leq C_n\,\mathcal E_W(v_j)\,,
\]
which is uniformly bounded; hence Fatou's Lemma gives $d_\ell\circ v\in L^{1^*}(\R^n)$. In both cases we have $v\in\mathcal A_W(A,V;a_\ell)$, and by the weak lower semicontinuity of $\mathcal{E}_W$,
\[
\mathrm{Cap}_W(A,V;a_\ell)\leq\mathcal E_W(v)\leq\liminf_{j\to\infty}\mathcal E_W(v_j)\leq\Lambda\,.
\]

\smallskip
\noindent\emph{Proof of \ref{C4}.} We first consider two sets $A_1,A_2\subset V$ with finite capacity. Given $\eta>0$, let $v_i\in\mathcal A_W(A_i,V;a_\ell)$ with $\mathcal E_W(v_i)\leq\mathrm{Cap}_W(A_i,V;a_\ell)+\eta$, $i=1,2$, and set $w:=\min\{v_1,v_2\}$. Then $\widetilde w=0$ q.e.\ on $A_1\cup A_2$ and the exterior condition is preserved; if $V=\R^n$, also the condition at infinity is preserved, since $d_\ell$ is nonincreasing on $[0,a_\ell]$ and thus $d_\ell(w)=\max\{d_\ell(v_1),d_\ell(v_2)\}$. Hence $w\in\mathcal A_W(A_1\cup A_2,V;a_\ell)$ and, since $\nabla w=\nabla v_1$ a.e.\ on $\{v_1\leq v_2\}$ and $\nabla w=\nabla v_2$ a.e.\ on $\{v_1>v_2\}$, we obtain
\[
\mathrm{Cap}_W(A_1\cup A_2,V;a_\ell)\leq\mathcal E_W(w)\leq\mathcal E_W(v_1)+\mathcal E_W(v_2)\leq\mathrm{Cap}_W(A_1,V;a_\ell)+\mathrm{Cap}_W(A_2,V;a_\ell)+2\eta\,.
\]
Letting $\eta\downarrow0$ gives finite subadditivity. For a countable family $(A_i)_{i\in\N}$, applying \ref{C3} to the sets $E_j:=\bigcup_{i=1}^jA_i$ and using finite subadditivity, we obtain
\[
\mathrm{Cap}_W\Big(\bigcup_{i\in\N}A_i,V;a_\ell\Big)=\lim_{j\to\infty}\mathrm{Cap}_W(E_j,V;a_\ell)\leq\sum_{i\in\N}\mathrm{Cap}_W(A_i,V;a_\ell)\,,
\]
which, together with \ref{C1}, proves \ref{C4}.

\smallskip
\noindent\emph{Proof of \ref{C5}.} Set $K:=\bigcap_jK_j$. By \ref{C1}, $\mathrm{Cap}_W(K,V;a_\ell)\leq\lim_j\mathrm{Cap}_W(K_j,V;a_\ell)$. Conversely, given $\eta>0$, by Lemma \ref{lem:W_capacity_outer_compact} there exists an open set $O$ with $K\subset O\Subset V$ and \[\mathrm{Cap}_W(O,V;a_\ell)\leq\mathrm{Cap}_W(K,V;a_\ell)+\eta\,.\] Since $(K_j)$ is a decreasing sequence of compact sets with intersection $K$, there exists $j_0\in\N$ such that $K_j\subset O$ for every $j\geq j_0$, so that, by \ref{C1},
\[
\mathrm{Cap}_W(K_j,V;a_\ell)\leq\mathrm{Cap}_W(O,V;a_\ell)\leq\mathrm{Cap}_W(K,V;a_\ell)+\eta\qquad\text{for every }j\geq j_0\,.
\]
Letting first $j\to\infty$ and then $\eta\downarrow0$ proves \ref{C5}.
\end{proof}

\section*{Acknowledgements}
K.Z. was funded by the Deutsche Forschungsgemeinschaft (DFG, German
Research Foundation) – CRC 1720 – 539309657 and also acknowledges previous support by the Hausdorff Center for Mathematics (HCM) under Germany’s Excellence Strategy EXC-2047/1-390685813.

C.Z. was also supported by the Deutsche Forschungsgemeinschaft (DFG, German Research Foundation)
under Germany’s Excellence Strategy EXC 2044/2 – 390685587, Mathematics Münster: Dynamics–Geometry–Structure.

\section*{Declaration}

\subsection*{Conflict of interest} The authors declare no conflict of interest.

\subsection*{Use of AI tools}
All results, ideas and proofs in this paper were conceived and developed by the authors. In the final stage of the preparation of the manuscript, the authors used the large language model Claude Opus 5.5 (Anthropic) as an editorial assistant: for proofreading and language editing, for checking the consistency of notation, cross-references and bibliographic data, and for writing the computer script that generates Figure~\ref{fig:domain}. The figure is a plot of a simulated droplet configuration obtained by running this script; no generative image model was used. 

\typeout{References}

\end{document}